\documentclass[a4paper,11pt]{article}

\usepackage{amsmath,amssymb,amscd}
\usepackage{amsthm}
\usepackage{mathrsfs}
\usepackage{latexsym}
\usepackage{cases}

\usepackage{graphicx}
\usepackage{subfig}
\usepackage{float}

\usepackage{epstopdf}
\usepackage{epsfig}

\usepackage[
left=2cm,
right=2cm,
top=1.8cm,
bottom=1.8cm
]{geometry}

\usepackage{setspace}
\usepackage{indentfirst}
\usepackage{titlesec}

\usepackage[titletoc,title]{appendix}
\usepackage{cite}
\usepackage{pifont}
\usepackage{xcolor}

\usepackage{hyperref}

\theoremstyle{plain}

\newtheorem{theorem}{Theorem}[section]
\newtheorem{lemma}{Lemma}[section]

\newtheorem{remark}{Remark}[section]

\theoremstyle{definition}

\newtheorem{proposition}{Proposition}[section]

\numberwithin{equation}{section}

\allowdisplaybreaks

\begin{document}

	\title{ Nonlinear stability of composite inflow boundary layer, rarefaction
		wave and viscous shock in a chemotactic hyperbolic-parabolic system
		\footnotetext{
			\hspace{-0.75cm} $^{a}$  School of Mathematics and Statistics, Yunnan University, Kunming 650500, P.R. China.
			(Email: jjliu@ynu.edu.cn)
			\newline \hspace{-0.75cm} $^{b}$ Department of Applied Mathematics, The Hong Kong Polytechnic University, Hung Hom, Hong
			Kong, P.R. China. (Email: mawza@polyu.edu.hk)
			\newline $^{c}$
			School of Mathematics, Guangxi University, Nanning 530004, P.R. China. (Email: yanghedie150@163.com)
			\newline $^{d}$
			School of Mathematics and Statistics, Northwestern Polytechnical University, Xi'an 710129, P.R. China. (Email: yaolei1056@hotmail.com)
			\newline  $^{*}$ Corresponding author. }}
	
	\author{ Jinjing Liu$^{a}$, \ \ \ Zhi-An Wang$^{b,*}$,\ \ \ Hedie Yang$^{c}$, \ \ \ Lei Yao$^{d}$ }
	
	\date{}
	\maketitle	
	\vspace{-0.65cm}

	\noindent{\bf Abstract:}
	We investigate the nonlinear stability of composite wave patterns for an initial-boundary value problem with moving boundary arising from a chemotaxis model. We first define an inflow boundary layer as a smooth profile connecting the prescribed boundary state to a compatible interior state and travels with the boundary. This moving boundary tracks a fixed chemical concentration level. Relative to that level, the profile describes the  transition in cell density and in the negative logarithmic gradient of the signal concentration. When an inflow boundary layer forms, we classify the possible asymptotic wave patterns according to the prescribed boundary state and the location of the reachable far-field state. We focus on the superposition of an inflow boundary layer, a 1-rarefaction wave, and a 2-viscous shock. Motivated by the $a$-contraction method, we construct a new product weight that combines contributions from the inflow boundary layer and the rarefaction wave into an interaction term multiplied by the small shock amplitude. We prove that, for sufficiently small wave strengths and initial perturbations,   the solution converges to this superposition up to a time-dependent shift of the shock.

	\vspace{0.1cm}
	
	
	\vspace{0.1cm}
	

	\tableofcontents

	\section{Introduction}
This paper is concerned with the following moving boundary value problem for a hyperbolic-parabolic system
\begin{equation}\label{1.1}
		\left\{
		\begin{aligned}
			&q_{t}-n_{x}= 0,&& \sigma t<x<\infty,\\[1mm]
			&n_{t}-(nq)_{x}= n_{xx},&& \sigma t<x<\infty,\\[1mm]
			&(q,n)|_{t=0}=(q_0,n_0)(x)\to(q_+,n_+), \ \ \  {\text{as}} \ \ x\to +\infty,\\[1mm]
			&(q,n)|_{x=\sigma t}=(q_-,n_-),
		\end{aligned}
		\right.
	\end{equation}
where $q_\pm$ and $n_\pm$ are positive constants, $\sigma<0$ is the boundary (left) moving velocity. The first two equations of \eqref{1.1} are obtained from the PDE-ODE chemotaxis system
\begin{equation}\label{nc1}
		\begin{cases}
			n_t=\bigl(n_x-n(\ln c)_x\bigr)_x,\\
			c_t=-nc.
		\end{cases}
	\end{equation}
by the Cole-Hopf type transformation (cf. \cite{mpw,ckkv})
	$$q=-(\ln c)_x.$$
The model \eqref{nc1} was proposed in \cite{Levine1} to describe  the dynamics and interaction between signaling molecules vascular endothelial
growth factor (VEGF) and vascular endothelial cells during the initiation of tumor angiogenesis, where $n$ denotes the density of vascular endothelial cells and $c$ the concentration of vascular endothelial growth factor. During the initiation of tumor angiogenesis,   the spreading front of vascular endothelial cells changes with respect to time, and hence considering a moving boundary value problem is rather relevant. Moreover, a moving concentration level provides a biologically meaningful reference for describing cell migration. In a model of aerotactic bacteria, Hillesdon-Pedley-Kessler \cite{hpk} tracked the position at which oxygen fell to a threshold concentration as it was consumed by the cells. In experiments on Dictyostelium discoideum, Cochet-Escartin et al. \cite{cdh} observed that, after an initial transient, an outward-moving ring of cells followed an approximately constant oxygen concentration.

However, it is difficult to study the moving boundary value problem \eqref{1.1} directly. Our strategy is to review \eqref{1.1} as an initial-boundary value problem in the Lagrangian coordinates $(t,x)$. Then we set $m=1/q$ and define the Eulerian coordinates $\tilde{x}$  by
	\begin{equation}\label{trans}
		x
		=\int_0^{\tilde{x}}m(t,y)\,dy-\int_0^t(mn)(\tau,0) d\tau
		=\int_0^{\tilde{x}}m(t,y) dy-(m_-n_-)t,
	\end{equation}
to reformulate \eqref{1.1} in the Eulerian coordinates $(t,\tilde{x})$ for $\tilde{x} \in (0,\infty)$ as
	\begin{equation}\label{1.2}
		\left\{
		\begin{aligned}
			&m_{t}+(mn)_{\tilde{x}}= 0, && 0<\tilde{x}<\infty\\[1mm]
			&(mn)_{t}+\left( mn^2-\dfrac{n}{m}\right) _{\tilde{x}}
			=\left( \dfrac{n_{\tilde{x}}}{m}\right) _{\tilde{x}},&& 0<\tilde{x}<\infty\\[1mm]
			&	(m,n)|_{t=0}=(m_0,n_0)(\tilde{x})\to(m_+,n_+), \ \ \  {\text{as}} \ \ \tilde{x}\to +\infty,\\[1mm]
			&(m,n)|_{\tilde{x}=0}=(m_-,n_-),
		\end{aligned}
		\right.
	\end{equation}
	where $m_0=1/q_0$ and $m_\pm=1/q_\pm$. We assume that $m_0(\tilde{x})>0$, which yileds that $m(t,\tilde{x})>0$ for all $t>0$.
Under the transformation \eqref{trans}, the fixed Eulerian boundary $\tilde{x}=0$ corresponds to the moving boundary $x=\sigma t$ with $\sigma=-m_-n_-$, as given in \eqref{1.1}

For the model \eqref{1.1}, since $c_t=-nc$ and $q=-(\ln c)_x$, the prescribed boundary state $(q_-,n_-)$ and the choice $\sigma=-n_-/q_-$ yield
	\begin{equation}\label{nc2}
		\frac{d}{dt}\ln c(t,\sigma t)=-n_- -\sigma q_-=0.
	\end{equation}
	Thus, $c(t,\sigma t)=c(0,0)$, which means we can always trace the same signal concentration over time along the moving boundary $x=\sigma t$. This is well consistent with the experimental observations in \cite{hpk, cdh} as mentioned above. Then a natural question arises: as seen from this boundary, how do the cell density and the logarithmic signal gradient evolve from the boundary inward toward the interior?
	Mathematically, this question arises when the state attained by an interior wave pattern at the boundary differs from the prescribed state $U_-=(q_-,n_-)$. Motivated by Matsumura  \cite{m1}, we seek a smooth profile connecting $U_-$ at the boundary to an interior state. In the auxiliary Eulerian coordinate $\tilde{x}$, the boundary is fixed at $\tilde{x}=0$, and this transition is described by a stationary solution of the inflow problem. In the Lagrangian coordinate $x$, the same profile moves with the boundary at velocity $\sigma$. In this paper, this transition is referred to as the inflow boundary layer: it describes how the cell density and negative logarithmic gradients of signal concentration smoothly transition from their boundary values to the adjacent interior state when viewed from the moving boundary toward the interior of the domain.
For the concerned hyperbolic-parabolic system \eqref{1.1}, we study a composite wave consisting of an inflow boundary layer, a 1-rarefaction wave, and a 2-viscous shock. Its stability determines whether the  transition in cell density and signal gradient persists near the moving boundary under small perturbations in the presence of these two interior waves.
	
	The nonlinear stability of solutions for the compressible viscous systems based on
	the  Riemann wave patterns of the corresponding inviscid systems
	is a very important problem and has been studied extensively, cf.  \cite{bhrz,hxy,lg,lh,lpy,ly,l,lz1,km,kv1,mz1,mn,mm,mn2,mn3}.
	For example,  Matsumura-Nishihara \cite{mn}  established  the time-asymptotic stability  of viscous shock waves for the isentropic Navier-Stokes equation for small
	initial perturbations with integral zero.  Their result   was later extended by Kawashima-Matsumura   \cite{km} to the nonisentropic case.  For  results concerning the stability  of large-amplitude  shock waves, we   refer to \cite{hlz1,lg,mz1,vy}. In \cite{mn2,mn3}, the authors investigated the stability  of rarefaction waves, and we refer to \cite{hxy}  for the stability of contact discontinuities. Recently, the method of $a$-contraction with shifts was
	developed in \cite{kv0,lev}  to study the stability of extremal shocks for inviscid
	systems of conservation laws.  It is also a  robust tool to deal with the stability analysis for superposition of waves.
	Kang-Vasseur-Wang \cite{kvw1} established the stability of composite waves formed by the superposition of a viscous shock wave and a rarefaction wave. We also refer to \cite{kvw2} for the stability of more general composite patterns consisting of a viscous shock wave, a viscous contact wave, and a rarefaction wave. This method  has also been applied to the stability analysis of multidimensional planar waves \cite{kvw0,ww1,kl}.
	For hyperbolic-parabolic systems arising from chemotaxis, Li-Wang \cite{ltw} established nonlinear stability for traveling waves of arbitrary amplitude in a hyperbolic-parabolic model of repulsive chemotaxis.  Li-Li-Wang \cite{llw} studied traveling waves for the one-dimensional Keller-Segel system with logarithmic sensitivity.
	
	Boundary conditions play an essential role in determining the
	large-time asymptotic profiles of solutions on the half-line. For compressible Navier-Stokes equations, stability results include shifted viscous shocks
	\cite{mm}, boundary layers and their superpositions with
	rarefaction waves \cite{mn4}, and composite waves consisting
	of a boundary layer and a viscous shock \cite{hms}.
	More recently, Han et al. \cite{hkkko} established the asymptotic
	stability of a superposition of a degenerate boundary layer,
	a 1-rarefaction wave and a viscous 2-shock. Boundary effects also influence the asymptotic behavior of
	chemotaxis systems. Mei-Peng-Wang \cite{mpw} proved
	convergence to traveling waves on the half-line under suitable
	boundary conditions. Li-Wang
	\cite{lw2} showed that a nonzero boundary flux selects the
	asymptotic traveling-wave profile and propagation speed.
	Carrillo-Li-Wang \cite{clw} established the existence
	and nonlinear stability of boundary spike-layer steady states
	for a singular Keller-Segel system.
	
	It is worth noting that Hou-Wang-Zhao \cite{hwz} established the occurrence of boundary
	layers in a transformed chemotaxis system on a bounded interval with
	Dirichlet boundary conditions as the chemical diffusion coefficient
	tends to zero. Peng-Wang-Zhao-Zhu \cite{pwzz}
	treated  time-dependent boundary data.
	Hou-Liu-Wang-Wang \cite{hlww} further investigated
	the structure and stability of boundary layers. In these works, the boundary layers arise in the limit of vanishing chemical diffusion. In the present problem, the term inflow boundary layer refers to a profile that remains attached to the  boundary. This profile connects the prescribed boundary state to a compatible interior state and forms part of the large-time asymptotic wave pattern.
	
	The inflow boundary layer for the system \eqref{1.1} has not yet been rigorously established. We first present a definition and prove its existence and uniqueness. Then, based on the $a$-contraction theory with shifts, we introduce a new product weight
	to investigate the asymptotic stability of a composite wave consisting of an inflow boundary layer, a 1-rarefaction wave, and a 2-viscous shock wave. The inflow boundary layer connects
	the prescribed boundary state to a compatible interior state,
	while the rarefaction wave and viscous shock  connect the intermediate
	states to the far-field state.

	\subsection{Inflow boundary layer}	
	
	Noting that $m=\frac{1}{q}$, we rewrite \eqref{1.2} as
	\begin{equation}\label{1.2-1}
		\left\{
		\begin{aligned}
			&\left( \frac{1}{q}\right)_{t}+\left( \frac{n}{q}\right)_{\tilde{x}}= 0,\\[2mm]
			&\left( \frac{n}{q}\right)_{t}+\left( \dfrac{n^2}{q}-nq\right) _{\tilde{x}}
			= \left( qn_{\tilde{x}}\right) _{\tilde{x}}.
		\end{aligned}
		\right.
	\end{equation}
	The corresponding inviscid system of \eqref{1.2-1} has two distinct eigenvalues
	$$
	\overline{\lambda}_1(q,n)=\frac{2n-q^2-q\sqrt{q^2+4n}}{2}, \ \ \ \ \  \overline{\lambda}_2(q,n)=\frac{2n-q^2+q\sqrt{q^2+4n}}{2}>0.
	$$
	When the interior wave pattern cannot satisfy the prescribed  boundary condition, an  inflow boundary layer is needed to connect the boundary state to a compatible interior state. This profile is stationary in Eulerian coordinates.
	The inflow boundary layer  $U_1^{BL}(\tilde{x})$ for \eqref{1.2} is defined by the solution of the problem
	\begin{equation}\label{1.12}
		\begin{cases}
			\left( \dfrac{n_1^{BL}}{q_1^{BL}}\right) _{\tilde{x}} = 0,\\[4mm]
			\left( \dfrac{\left(n_1^{BL}\right)^2}{q_1^{BL}}-n_1^{BL}q_1^{BL}\right) _{\tilde{x}} =\left(\left(n_1^{BL}\right)_{\tilde{x}}q_1^{BL}\right)_{\tilde{x}}, \\[4mm]
			U_1^{BL}(0)=U_-,\quad U_1^{BL}(+\infty)=U_+,
		\end{cases}
	\end{equation}	
	where $U_1^{BL}(\tilde{x}):=(q_1^{BL}(\tilde{x}),n_1^{BL}(\tilde{x}))$, $U_-:=(q_-,n_-)$ and $U_+:=(q_+,n_+)$.
	
\begin{figure}[htbp]
		\centering
		\includegraphics[width=0.5\linewidth]{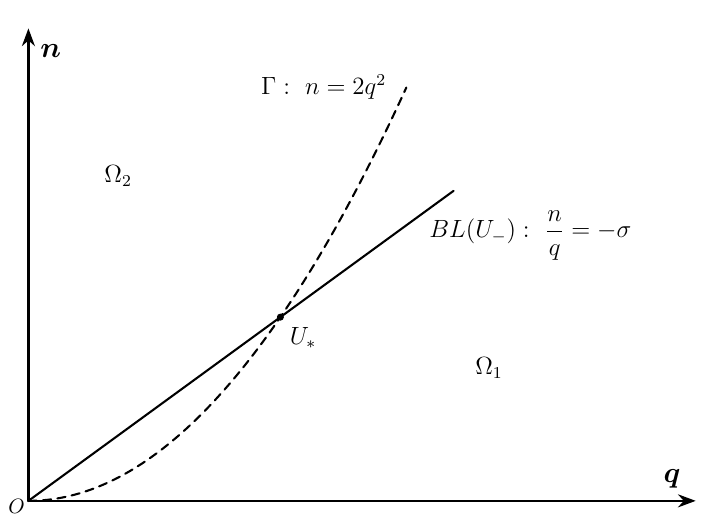}
		\caption{}
		\label{fi:1}
	\end{figure}

	Let us investigate the existence and uniqueness of $U_1^{BL}(\tilde{x})$. 	Using a curve $\Gamma:n=2q^2$ to divide the domain $\Omega=\{(q,n)|q>0,n>0\}$ into 2 regions (see Figure \ref{fi:1}):
	\begin{equation*}
		\begin{aligned}
			\Omega_{1}=\{(q,n)\in \Omega|n<2q^2\},\ \ \
			\Omega_{2}=\{(q,n)\in \Omega|n>2q^2\},
		\end{aligned}
	\end{equation*}
	then we have
	\begin{equation}\label{1.10}
		\begin{aligned}
			&(q,n)\in \Omega_{1} \Rightarrow \overline{\lambda} _{1}(q,n)<0<\overline{\lambda} _{2}(q,n),\\
			&(q,n)\in \Gamma \Rightarrow 0=\overline{\lambda}_{1}(q,n)<\overline{\lambda}_{2}(q,n),\\
			&(q,n) \in \Omega_{2} \Rightarrow 0<\overline{\lambda}_{1}(q,n)<\overline{\lambda}_{2}(q,n).
		\end{aligned}
	\end{equation}	
	The first equation of \eqref{1.12}  implies
	\begin{equation}\label{1.13}
		\frac{n_1^{BL}(\tilde{x})}{q_1^{BL}(\tilde{x})}=\frac{n_+}{q_+}=\frac{n_-}{q_-},\quad \tilde{x}>0,
	\end{equation}
	and hence we define $BL$-line through $(q_{-}, n_{-}) \in \Omega$ by
	\begin{equation}\label{1.14}
		BL(U_-)=\Bigl\{ U=(q,n)\in\Omega \,\Big|\, n=-\sigma q,\ \sigma=-\frac{n_-}{q_-}<0\Bigr\},
	\end{equation}
	which always intersects the $\Gamma$ at the  point  $U_{*}=(q_{*},n_{*})$.
	Integrating the second equation of \eqref{1.12} with the help of \eqref{1.13}, we have
	\begin{equation}\label{1.15}
		\begin{cases}
			\dfrac{dn_1^{BL}}{d\tilde{x}}=-\frac{(n_1^{BL}-n_+)(n_1^{BL}-\tilde{n})}
			{n_1^{BL}}=:\dfrac{1}{n_1^{BL}}B(n_1^{BL}), \\[3mm]
			n_1^{BL}(0)=n_-,\quad n_1^{BL}(+\infty)=n_+,
		\end{cases}
	\end{equation}
	where $\tilde{n}=2n_*-n_+$.

	\begin{lemma}\label{la:1.1}
		Suppose $U_+\neq U_{-} > 0$,  $U_+\in BL(U_-)$
		and set $\tilde{n}=2n_*-n_+$.
		Then for \eqref{1.15}, the following holds.
		
		(1) If $U_{-} \in \Omega_{1} $ and $n_*<n_+<n_-$, then there exists a unique inflow boundary  layer  of \eqref{1.15} and positive constants $C$ and $\delta$ such that
		\begin{equation*}\label{1.16}
			\dfrac{dn_1^{BL}}{d\tilde{x}}< 0,\quad \tilde{x}>0,\quad \text{and}\quad |U_1^{BL}(\tilde{x})-U_{+}| \le C\delta\exp(-C \tilde{x}),\ \tilde{x}\to+\infty.
		\end{equation*}
		
		(2) If $U_{-} \in \Omega_{1}\cup \Gamma$ and $n_-<n_+$, then there exists a unique inflow boundary layer  of \eqref{1.15} and positive constants $C$ and $\delta$ such that
		\begin{equation*}\label{1.17}
			\dfrac{dn_1^{BL}}{d\tilde{x}}> 0,\quad \tilde{x}>0,\quad \text{and}\quad |U_1^{BL}(\tilde{x})-U_{+}| \le C\delta\exp(-C \tilde{x}),\ \tilde{x}\to+\infty.
		\end{equation*}
		
		(3) If $U_{-} \in \Omega_{1}$ and $n_{+} = n_{*}$, then there exists a unique degenerate inflow boundary layer  of \eqref{1.15} and a positive constant $C$  such that
		\begin{equation*}\label{1.18}
			\dfrac{dn_1^{BL}}{d\tilde{x}}< 0,\quad \tilde{x}>0,\quad \text{and}\quad |U_1^{BL}(\tilde{x})-U_{+}| \le \frac{C}{\tilde{x}},\ \tilde{x}\to+\infty.
		\end{equation*}
		
		(4) If $U_{+} \in \Omega_{2} $, then there exists no inflow boundary layer.
		
		(5) If $U_{-} \in \Omega_{2} $ and $n_{-} \le \tilde{n}\le n_*\le n_+$, then there exists no inflow boundary layer.

		(6) If $U_{-} \in \Omega_{2}$ and $ \tilde{n}< n_{-} <n_*<n_+$, then there exists a unique inflow boundary layer  of \eqref{1.15} and positive constants $C$ and $\delta$ such that
		\begin{equation*}\label{1.19}
			\dfrac{dn_1^{BL}}{d\tilde{x}}> 0,\quad \tilde{x}>0,\quad \text{and}\quad |U_1^{BL}(\tilde{x})-U_{+}| \le C\delta\exp(-C \tilde{x}),\ \tilde{x}\to+\infty.
		\end{equation*}

	\end{lemma}
	The proof of this lemma is given in Appendix \ref{aa}.

	For  \eqref{1.1},  the inflow boundary layer  can be defined by a traveling wave with the same propagation speed as the moving boundary. When $U_-\neq U_+$, $U_-\in\Omega_{1}$ and $U_+ \in BL(U_-)$ with $n_+\geq n_*$,  there exists an inflow boundary layer  $U_2^{BL}(\xi)=(q_2^{BL},n_2^{BL})(\xi), \ \xi=x-\sigma t$,  satisfying
	\begin{equation}\label{1.018}
		\left\{
		\begin{aligned}
			&-\sigma(q_2^{BL})_{\xi}-\left(n^{BL}_2\right)_{\xi}=0,\\
			&	-\sigma(n_2^{BL})_{\xi}-\left(n_2^{BL}q_2^{BL}\right)_{\xi}=(n_2^{BL})_{\xi\xi},\\[2mm]
			&(q_2^{BL},n_2^{BL})(0)=(q_-,n_-), \ \ (q_2^{BL},  n_2^{BL})(+\infty)=(q_+,n_+).
		\end{aligned}	\right.
	\end{equation}
	For \eqref{1.018}, the existence and uniqueness  of  $U_2^{BL}(\xi)$  are similar to those of  Lemma \ref{la:1.1}, and we omit the discussions.
	
	\subsection{Rarefaction wave and viscous shock wave}\label{se:1.3}

	The corresponding inviscid system in \eqref{1.1} reads
	\begin{equation}\label{1.30}
		\begin{cases}
			q_t - n_x = 0, \\
			n_t - (nq)_x = 0.
		\end{cases}
	\end{equation}
It is  strictly hyperbolic for $n>0$, with two distinct eigenvalues	
	\begin{equation*}\label{1.31}
		\lambda_1=\frac{-q-\sqrt{q^2+4n}}{2},\qquad
		\lambda_2=\frac{-q+\sqrt{q^2+4n}}{2},
	\end{equation*}
	and the  right eigenvectors
	\begin{equation*}\label{1.32}
		r_1=(1,-\lambda_{1})^{\top},\quad r_2=(1,-\lambda_{2})^{\top}.
	\end{equation*}
On the whole space, we 	take the initial data of \eqref{1.30} as
	\begin{equation}\label{1.33}
		(q,n)(t=0,x) =
		\begin{cases}
			(q_-,n_-), &  x<0,\\
			(q_+,n_+), &  x>0,
		\end{cases}
	\end{equation}
	and solve this Riemann problem.
Seeking the self-similar solution of \eqref{1.30}, \eqref{1.33},	we can obtain the 1-rarefaction wave $(q_1^r,n_1^r)(\frac{x}{t}):=U_1^r(\frac{x}{t})$,
	\begin{equation}\label{1.34}
		R_1(U_-): \ \begin{cases}
			\lambda_1= \dfrac{-q-\sqrt{q^2+4n}}{2},\\[4mm]
			\displaystyle	n = n_- - \int_{q_-}^{q} \lambda_1(s,n(s)) ds,\ n < n_- ,
		\end{cases}
	\end{equation}
	and 2-rarefaction wave $(q_2^r,n_2^r)(\frac{x}{t}):=U_2^r(\frac{x}{t})$,
	\begin{equation}\label{1.35}
		R_2(U_-): \	\begin{cases}
			\lambda_2  = \dfrac{-q+\sqrt{q^2+4n}}{2},\\[4mm]
			\displaystyle	n = n_- - \int_{q_-}^{q} \lambda_2(s,n(s)) ds,\ n >n_- .
		\end{cases}
	\end{equation}	
	
On the other hand, 	the shock waves satisfy the Rankine-Hugoniot conditions
	\begin{equation*}
	\begin{cases}
		-\tilde{s}(q_+-q_-)-(n_+-n_-)=0,\\
		-\tilde{s}(n_+-n_-)-(n_+q_+-n_-q_-)=0,
	\end{cases}
\end{equation*}
where $\tilde{s}$ is the shock velocity.
	From this, we get
\begin{equation*}	
	\tilde{s}=\dfrac{-q_-\pm\sqrt{(q_-)^2+4n_+}}{2}.
\end{equation*}	
Together with the Lax entropy condition, we obtain 	the  2-shock wave $(q^{s_2},n^{s_2})(t,x)$:
	\begin{equation*}\label{1.56}
		S_2(U_-):
		\begin{cases}
			\tilde{s}=\dfrac{-q_-+\sqrt{(q_-)^2+4n_+}}{2}>0,\\
			n = n_- - \tilde{s}(q-q_-),\ n<n_-.
		\end{cases}
	\end{equation*}
	Then the 2-viscous shock wave $U^{VS}(\tilde{\zeta})=:(q^{VS},n^{VS})(\tilde{\zeta})\ (\tilde{\zeta}=x-\tilde{s} t)$ of \eqref{1.1} on the whole space satisfies
	\begin{equation}\label{1.057}
		\left\{\begin{aligned}
			&-\tilde{s}(q^{VS})_{\tilde{\zeta}}-(n^{VS})_{\tilde{\zeta}}=0,\\[2mm]
			&-\tilde{s}(n^{VS})_{\tilde{\zeta}}-(n^{VS}q^{VS})_{\tilde{\zeta}}
			=(n^{VS})_{\tilde{\zeta}\tilde{\zeta}},\\[2mm]
			&U^{VS}(-\infty)=U_-,\qquad
			U^{VS}(+\infty)=U_+.
		\end{aligned}\right.
	\end{equation}
	\eqref{1.057} has a unique solution $U^{VS}(\tilde{\zeta})$ up to a shift and
	the proof  can be found in \cite{ckkv}, here we omit the details.

	\subsection{Classification of asymptotic behavior}	
	
\begin{figure}[h]
		\centering
		\includegraphics[width=0.48\linewidth]{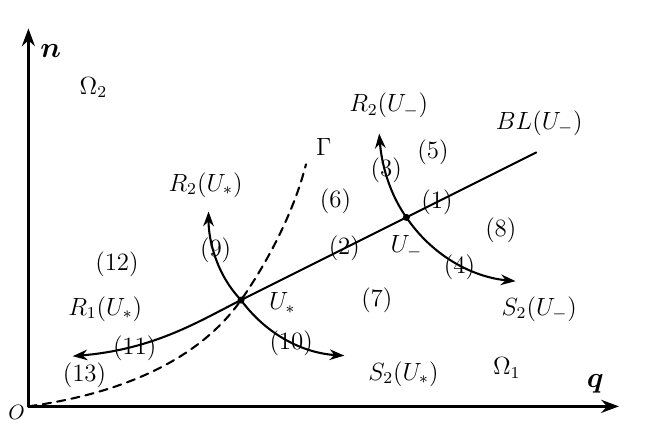}%
		\hfill
		\includegraphics[width=0.48\linewidth]{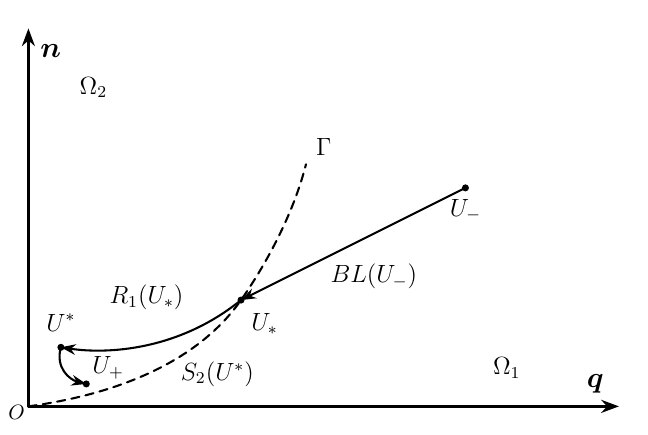}
		\caption{(Left) Illustration of cases (1)-(13) for the initial-boundary value problem  \eqref{1.1} when $U_{-} \in \Omega_{1}$.
			(Right) The asymptotic pattern of solutions for  case (13).}
		\label{fi:2}
	\end{figure}

	Motivated by \cite{m1},	for $U_- \in \Omega_{1} $,  according to the location of $U_+$, we list thirteen wave
	patterns for the initial-boundary value problem \eqref{1.1} (see Figure \ref{fi:2}). In each case, the corresponding region consists of the far-field states $U_+$ that can be reached from $U_-$ by the indicated wave connections.

	(1) $U_+ \in BL(U_-),n_* < n_- < n_+$: The asymptotic state is expected to be
	\begin{equation*}\label{1.79}
		U_2^{BL}(x-\sigma t ;U_-,U_+),
	\end{equation*}
	where $U_2^{BL}(x-\sigma t ;U_-,U_+)$ is  the inflow boundary layer   connecting $U_-$ and $U_+$.
	
	(2) $U_+ \in BL(U_-),\,  n_*\le  n_+ < n_- $: The asymptotic state is expected to be
	\begin{equation*}\label{1.80}
		U_2^{BL}(x-\sigma t ;U_-,U_+),
	\end{equation*}
	where  if $U_+ = U_*$, then the inflow boundary layer $	U_2^{BL}(x-\sigma t ;U_-,U_+)$ is degenerate.
	
	(3) $U_+ \in R_2(U_-)$: The asymptotic state is expected to be
	\begin{equation*}\label{1.81}
		U_2^{r}\bigl(\frac{x}{t}; U_-, U_+\bigr).
	\end{equation*}

	(4) $U_+ \in S_2(U_-)$: The asymptotic state is expected to be
	\begin{equation*}\label{1.82}
		U^{VS}\bigl(x-s t +\alpha; U_{-}, U_{+}\bigr),
	\end{equation*}
	where  $\alpha$  is a shift.

	(5) $U_{+} \in Region(5)$: There exists a unique $U_1=(q_1,n_1) \in BL(U_{-})\,(n_1>n_{-})$ such that $U_{+} \in R_{2}(U_1)$ and the asymptotic state is expected to be
	\begin{equation*}\label{1.83}
		U_2^{BL}\left(x-\sigma t ; U_{-}, U_1\right)+U_2^{r}\left(\frac{x}{t} ; U_1, U_{+}\right)-U_1.
	\end{equation*}
	
	(6)  $U_{+} \in Region(6)$: There exists a unique $U_1 \in BL(U_{-})\,(n_*<n_1<n_{-})$ such that $U_{+} \in R_{2}(U_1)$ and the asymptotic state is expected to be
	\begin{equation*}\label{1.84}
		U_2^{BL}\left(x-\sigma t ; U_{-}, U_1\right)+U_2^{r}\left(\frac{x}{t} ; U_1, U_{+}\right)-U_1.
	\end{equation*}
	
	(7) $U_{+} \in Region(7)$: There exists a unique $U_1 \in BL(U_{-})\,(n_*<n_1<n_{-})$ such that $U_{+} \in S_{2}(U_1)$ and the asymptotic state is expected to be
	\begin{equation*}\label{1.85}
		U_2^{BL}\left(x-\sigma t  ; U_{-}, U_1\right)+U^{VS}\left(x-s t+\alpha ; U_1, U_{+}\right)-U_1.
	\end{equation*}
	
	(8) $U_{+}\in Region(8)$: There exists a unique $U_1 \in BL(U_{-})\,(n_1>n_{-})$ such that $U_{+} \in S_{2}(U_1)$ and the asymptotic state is expected to be
	\begin{equation*}\label{1.86}
		U_2^{BL}\left(x-\sigma t  ; U_{-}, U_1\right)+U^{VS}\left(x-s t+\alpha ; U_1, U_{+}\right)-U_1.
	\end{equation*}
	
	(9) $U_{+} \in R_{2}(U_{*})$: The asymptotic state is expected to be
	\begin{equation*}\label{1.87}
		U_2^{BL}\left(x-\sigma t ; U_{-}, U_{*}\right)+U_2^{r}\left(\frac{x}{t}; U_{*}, U_{+}\right)-U_{*}.
	\end{equation*}
	
	(10) $U_{+} \in S_{2}(U_{*})$: The asymptotic state is expected to be
	\begin{equation*}\label{1.88}
		U_2^{BL}\left(x-\sigma t ; U_{-}, U_{*}\right)+U^{VS}\left(x-s t+\alpha  ; U_{*}, U_{+}\right)-U_{*}.
	\end{equation*}
	
	(11) $U_{+} \in R_{1}(U_{*})$: The asymptotic state is expected to be
	\begin{equation*}\label{1.89}
		U_2^{BL}\left(x-\sigma t ; U_{-}, U_{*}\right)+U_1^{r}\left(\frac{x}{t}; U_{*}, U_{+}\right)-U_{*}.
	\end{equation*}
	
	(12) $U_{+} \in Region(12)$: There exists a unique $U_1 \in R_{1}(U_{*})$ such that $U_{+} \in R_{2}(U_1)$ and the asymptotic state is expected to be
	\begin{equation*}\label{1.90}
		U_2^{BL}\left(x-\sigma t ; U_{-}, U_{*}\right)+\left(U_1^{r}\left(\frac{x}{t}; U_{*}, U_1\right)-U_{*}\right)+\left(U_2^{r}\left(\frac{x}{t}; U_1, U_{+}\right)-U_1\right).
	\end{equation*}
	
	(13) $U_{+}\in Region(13)$: There exists a unique $U^*=(q^*,n^*)\in R_{1}(U_{*})$  such that $U_{+} \in S_{2}(U^*)$ and the asymptotic state is expected to be
	\begin{equation*}\label{1.91}
		U_2^{BL}\left(x-\sigma t ; U_{-}, U_{*}\right)+\left(U_1^{r}\left(\frac{x}{t}; U_{*}, U^*\right)-U_{*}\right)+\left(U^{VS}\left(x-s t+\alpha  ; U^*, U_{+}\right)-U^*\right).
	\end{equation*}

	Similarly, for $U_-\in\Omega_2$, the expected wave patterns can  be classified by the location of reachable far-field states $U_+$.

	This paper focuses on the time-asymptotic stability when the solution has the asymptotic pattern
	described in case (13):
	the left state $U_{-}$ is connected to $U_{*} \in BL(U_{-}) \cap \Gamma$ via the inflow boundary layer,
	$U_{*}$ is connected to $U^{*} \in R_{1}(U_{*})$ via the 1-rarefaction wave,
	and $U^{*}$ is connected to $U_{+} \in S_{2}(U^{*})$ via the  2-viscous shock wave.

	As the boundary $x=\sigma t$ moves
	along time, it is convenient to introduce $\xi=x-\sigma t$ to fix the boundary
	at $\xi=0$. Then, the initial-boundary value problem \eqref{1.1}  can be written in terms of $(t,\xi)$  as
	\begin{equation}\label{1.9}
		\left\{
		\begin{aligned}
			&q_{t}-\sigma q_{\xi}-n_{\xi}= 0, \\
			&n_{t}-\sigma n_{\xi}-(nq)_{\xi}= n_{\xi\xi},
		\end{aligned}
		\right. \ \ \ \ \ t>0, \ \xi>0,
	\end{equation}
	and
	\begin{equation}\label{1.09}
		\left\{
		\begin{aligned}	
			&(q,n)(0,\xi)=(q_0,n_0)(\xi)\to (q_+,n_+)\ \ \  {\text{as}} \ \ \xi\to +\infty,\\	
			&(q,n)(t,0)=(q_-,n_-).
		\end{aligned}
		\right.
	\end{equation}

	\subsection{Main result}

	We now state the main result of this paper as follows.
	
	\begin{theorem}\label{th:1.1}
		For any $U_- \in \Omega_{1}$, there exist positive constants $\delta_0$ and $\varepsilon_0$ small enough such that for any constant states $U_*$, $U^*$ and $U_+$ with $U_*\in BL(U_-)\cap\Gamma$, $U^* \in R_1(U_*)$ and $U_+\in S_2(U^*)$ satisfying
		\begin{equation}\label{1.92}
			|U_--U_*|+ |U_*-U^*|+|U^*-U_+|<\delta_0,
		\end{equation}
		there exists $\beta > 0$ large enough (depending only on the shock strength $|U^* - U_+|$) such that the following holds. If the initial data $U_0=(q_0,n_0)$ satisfy
		\begin{equation}\label{1.93}
			\|U_0-\overline{U}(0,\cdot)\|_{H^1(\mathbb{R}_+)}<\varepsilon_0,
		\end{equation}
		and the compatibility condition	$(q_0(0),n_0(0))=(q_-,n_-)$,
		where $\overline{U}$ is defined in \eqref{3.1},
		then the initial-boundary value problem \eqref{1.1}  admits a unique global-in-time solution $U(t,x)=(q,n)(t,x)$. Moreover, there exists a Lipschitz continuous shift function $t\mapsto X(t)$ such that
		\begin{align*}
			&q(t,x)-\big(q^{BL}(x-\sigma t)+\tilde{q}^R(t,x)+q^S(x-s
			t-X(t)-\beta)-q_*-q^*\big)\in C([0,+\infty);H^1(\sigma t,+\infty)),\\
			&n(t,x)-\big(n^{BL}(x-\sigma t)+\tilde{n}^R(t,x)+n^S(x-s
			t-X(t)-\beta)-n_*-n^*\big)\in C([0,+\infty);H^1(\sigma t,+\infty)),\\
			&n_{xx}(t,x)-\big(n^{BL}(x-\sigma t)+\tilde{n}^R(t,x)+n^S(x-s
			t-X(t)-\beta)\big)_{xx}\in L^2(0,+\infty;L^2(\sigma t,+\infty)),
		\end{align*}
		where $(\tilde{q}^R,\tilde{n}^R)(t,x)$ is the smooth approximation of the $1$-rarefaction wave defined in \eqref{1.48}.
		
		Finally, the solution asymptotically converges to the superposition of waves:
		\begin{multline}\label{1.94}
			\sup_{x\in(\sigma t,+\infty)}
			\left|
			(q,n)(t,x)-
			\left(
			q^{BL}(x-\sigma t)+q^r\left(\frac{x}{t}\right)+q^S(x-s
			t-X(t)-\beta)-q_*-q^*,
			\right.\right.\\
			\left.\left.
			n^{BL}(x-\sigma t)+n^r\left(\frac{x}{t}\right)+n^S(x-s
			t-X(t)-\beta)-n_*-n^*
			\right)
			\right|\to 0
		\end{multline}
		as $t\to+\infty$, and the speed of the shift tends to zero
		\begin{equation}\label{1.95}
			\lim_{t\to+\infty}|\dot{X}(t)|=0.
		\end{equation}
	\end{theorem}
	
	\begin{remark}	
		Our main result has a direct interpretation in terms of the underlying chemotaxis model. Since $c(t,x)|_{x=\sigma t}=c(0,0)$ by \eqref{nc2}, the moving boundary tracks a fixed concentration level of the chemical signal. Theorem \ref{th:1.1} shows that, as $t\to+\infty$, the cell density and the negative logarithmic gradient of the signal concentration near the moving boundary approach the inflow boundary layer  $n^{BL}(\xi)$ and $q^{BL}(\xi)$, respectively. Thus, the  transition described by the inflow boundary layer persists near this concentration level even a 1-rarefaction wave and a 2-viscous shock propagate in the interior.
		
	\end{remark}
	
	\begin{remark}
		We consider the 2-shock wave $(q^{s_2},n^{s_2})(x-s t-\beta)$ sufficiently far away from the boundary by choosing constant $\beta$ large, where $\beta$ depends only on the shock strength and is independent of $\varepsilon_0$.
	\end{remark}
	
	\begin{remark}
		Theorem \ref{th:1.1} shows the large-time behavior towards the superposition of inflow boundary layer, 1-rarefaction wave and 2-viscous shock, where the viscous shock is shifted by a  shift $X(t)$. In addition, the decay estimate $\displaystyle\lim_{t\to+\infty}|\dot X(t)|=0$ implies
		$$
		\lim_{t\to+\infty}\frac{X(t)}{t}=0.
		$$
		Thus, the  shifted wave $(q^{S},n^{S})(x-s t-X(t)-\beta)$ time-asymptotically converges to the family of shock waves, $(q^{S},n^{S})(x-s t-h)$ for $h\in\mathbb R$, although we do not know the final location of the asymptotic profile.
	\end{remark}
	
	Below we given some comments on the analysis of this paper. We first give a precise definition of an inflow boundary layer
	to the system \eqref{1.1}. The location of the prescribed boundary state
	determines the admissible wave configurations.
	We focus on a composite wave consisting of an inflow boundary layer,
	a 1-rarefaction wave, and a 2-viscous shock.
	The analysis of this configuration requires control of both
	the interactions among  three profiles and the boundary
	terms arising in the energy estimates.
	
	Han et al. \cite{hkkko}  studied the same three-wave configuration for the barotropic Navier-Stokes equations. In their setting, both $v^{BL}$ and $u^{BL}$ increase toward the transonic state. In Lemma \ref{la:1.3}, both $q^{BL}$ and $n^{BL}$ decrease toward $U_*$. The first-order estimates also differ. They used the effective velocity $h=u-(\ln v)_\xi$ to estimate $\partial_\xi(v-\bar v)$, the  derivative of the specific-volume perturbation. In our system, diffusion acts only on the density $n$. Since the density equation contains $q_\xi$ through the flux $-nq$, we can use this equation to estimate $\partial_\xi(q-\bar q)$ in $L^2$ over space and time (Lemma \ref{la:5.3}).
	In \cite{hkkko}, the analysis of stability depend on $a$-contraction method that a relative entropy weight determined by the viscous shock alone.  For the chemotaxis flux $-nq$,  the $a$-contraction method around a viscous shock can not be applied directly to our energy
	estimates. Although the weight $a$ yields favorable estimates near the shock, it does not provide sufficient control of the terms associated with the inflow boundary layer and the rarefaction wave.
	We thus introduce the product weight
	\begin{equation*}
		a(t,\xi) = 1+\frac{n^*-n^S\left(\xi -(s-\sigma)t -X(t)-\beta\right)}{\sqrt{\delta_S}},\quad
		b(t,\xi) = \frac{n^{BL}(\xi)+n^R(t,\xi)-n_*}{n_*},
	\end{equation*}
	while preserving the favorable shock terms, see \eqref{3.5} below.  The associated weighted relative entropy is
	\begin{align}\label{1.048}
		\widetilde E(t)
		=
		\int_{\mathbb R_+}
		ab\,\eta(U|\overline U)\,d\xi,
	\end{align}
	where $\eta(U|\overline U)$ is defined in \eqref{4.11}.
	The purpose of this choice is to retain the effect provided by
	the shock weight $a$, while incorporating a correction adapted to
	the inflow boundary layer and the rarefaction wave.
	Indeed, since
	$
	a_\xi=-\frac{n_\xi^S}{\sqrt{\delta_S}},
	$
	the terms generated by \(a_\xi\) are localized near the shock.
	In contrast, the composite density
	$$
	\overline n
	=
	n^{BL}+n^R+n^S-n_*-n^*
	$$
	contains gradients associated with the inflow boundary layer and the
	rarefaction wave. With the weight $a$ alone, the relative entropy
	identity contains
	\begin{equation}\label{1.038}
		\int_{\mathbb R_+}
		\left(
		-a_\xi+a\frac{\overline n_\xi}{\overline n}
		\right)
		(n-\overline n)(q-\overline q)\,d\xi.
	\end{equation}
	The components involve  $	\int_{\mathbb R_+}a\frac{n^{BL}_{\xi}}{\overline{n}}\left(n-\overline n\right)(q-\overline q)d\xi $ and $	\int_{\mathbb R_+}a\frac{n^{R}_{\xi}}{\overline{n}}\left(n-\overline n\right)(q-\overline q)d\xi$, which have no
	definite sign and are not generally located in the region where
	the shock weight provides effective control.
	
	The product weight modifies \eqref{1.038} to
	$$
	\int_{\mathbb R_+}
	\left(
	-(ab)_\xi+ab\frac{\overline n_\xi}{\overline n}
	\right)
	(n-\overline n)(q-\overline q)\,d\xi.
	$$
	The definition of $b$ yields
	$$
	\overline n=n_*b+(n^S-n^*),
	\qquad
	\overline n_\xi=n_*b_\xi+n_\xi^S.
	$$
	Then we have
	\begin{equation*}\label{eq:product-weight-cancellation}
		b\frac{\overline n_\xi}{\overline n}-b_\xi
		=
		\frac{b n_\xi^S-(n^S-n^*)b_\xi}{\overline n}.
	\end{equation*}
	Consequently,
	\begin{align}\label{1.045}
		&\int_{\mathbb R_+}
		\left(
		-(ab)_\xi+ab\frac{\overline n_\xi}{\overline n}
		\right)
		(n-\overline n)(q-\overline q)d\xi
		\nonumber\\
		&\quad=
		\int_{\mathbb R_+}
		\left(
		-b a_\xi+ab\frac{n_\xi^S}{\overline n}
		\right)
		(n-\overline n)(q-\overline q)d\xi
		-
		\int_{\mathbb R_+}
		a\frac{(n^S-n^*)b_\xi}{\overline n}
		(n-\overline n)(q-\overline q)d\xi.
	\end{align}
	The first integral on the right-hand side of
	\eqref{1.045} is concentrated near the shock
	and can be treated together with the remaining shock terms.
	In the second integral of \eqref{1.045},  $b_\xi$ is
	multiplied by the shock deviation \(n^S-n^*\). Thus, the terms involving the spatial derivatives of the inflow boundary layer and rarefaction wave acquire an additional factor
	proportional to the shock amplitude.
	More precisely, suppose that \(a\), \(b\), and \(\overline n\) have
	uniform positive lower and upper bounds and that
	$$
	\|n^S-n^*\|_{L^\infty}\le C\delta_S.
	$$
	Then
	\begin{align}\label{1.046}
		\left|
		\int_{\mathbb R_+}
		a\frac{(n^S-n^*)b_\xi}{\overline n}
		(n-\overline n)(q-\overline q)\,d\xi
		\right|
		\le
		C\delta_S
		\int_{\mathbb R_+}
		|b_\xi|
		\left(
		|n-\overline n|^2+|q-\overline q|^2
		\right)\,d\xi.
	\end{align}
	The remaining energy estimates $G_3,G_4,G_5$ provide control of the weighted
	quadratic integral on the right-hand side of \eqref{1.046}. Thus this interaction term
	can be absorbed for sufficiently small \(\delta_S\), see Lemma \ref{la:4.7}.
	
	Compared with the weighted energy using only the shock weight
	\begin{align}\label{1.047}
		E(t)
		=
		\int_{\mathbb R_+}
		a\,\eta(U\mid\overline U)d\xi,
	\end{align}
	due to  $0<\frac{n^*}{n_*}
	\le b
	\le\frac{n_-}{n_*}$, we have
	$$
	\frac{n^*}{n_*}E(t)\le\widetilde E(t)\le \frac{n_-}{n_*}E(t),
	$$
	which implies the modified energy \eqref{1.048} remains equivalent to the
	energy \eqref{1.047}.
	In addition,
	the product weight also preserves the positivity of the diffusion
	contribution.

	\section{Preliminaries}
	In this section, we provide several properties of waves and some  estimates which will be useful in the rest of
	the paper.
	
	\subsection{Properties of inflow boundary layer}
	When $U_{-} \in \Omega_{1}$ and $U(+\infty)=U_{*}=(q_*,n_*) \in BL(U_{-})\cap\Gamma$,  there exists a unique inflow boundary layer  $U^{BL}(\xi)=(q^{BL},n^{BL})(\xi)$ for $\eqref{1.9}$ satisfying
	\begin{equation}\label{1.28}
		\begin{cases}
			-\sigma q^{BL}_{\xi}-n^{BL}_{\xi}=0,\\[2mm]
			-\sigma n^{BL}_{\xi}-\left(n^{BL}q^{BL}\right)_{\xi}=n^{BL}_{\xi\xi},\\[2mm]
			(q^{BL},n^{BL})(0)=(q_-,n_-), \ \ \ (q^{BL},n^{BL})(+\infty)=(q_*,n_*).
		\end{cases}
	\end{equation}

	\begin{lemma}\label{la:1.3}
		For the	inflow boundary layer $U^{BL}=(q^{BL}(\xi), n^{BL}(\xi))$ of $\eqref{1.28}$, it holds that
		\begin{equation*}\label{1.29}
			\begin{aligned}
				&	n_{\xi}^{BL},\, q_{\xi}^{BL}<0,
				\\
				&\left|\left(q^{BL}(\xi), n^{BL}(\xi)\right)-\left(q_{*}, n_{*}\right)\right| \leq \frac{C \delta_{BL}}{1+\delta_{BL}\xi},
				\\
				&	\left|\left(q_{\xi}^{BL}, n_{\xi}^{BL}\right)\right| \leq \frac{C \delta_{BL}^{2}}{\left(1+\delta_{BL}\xi\right)^{2}},
				\\&	\left|\left(q_{\xi\xi}^{BL}, n_{\xi\xi}^{BL}\right)\right| \leq \frac{C \delta_{BL}}{1+\delta_{BL}\xi}\left|\left(q_{\xi}^{BL}, n_{\xi}^{BL}\right)\right|,
				\ \ \ \ \
				\left|\left(q_{\xi\xi}^{BL}, n_{\xi\xi}^{BL}\right)\right| \leq \frac{C \delta_{BL}^{3}}{\left(1+\delta_{BL}\xi\right)^{3}},
			\end{aligned}
		\end{equation*}
		where $\delta_{BL}=|n_{-}-n_{*}|$.
	\end{lemma}
	The proof of this lemma is given in Appendix \ref{ab}.	
	\subsection{ Approximate rarefaction wave.}
	Next, we consider a smooth approximation of the 1-rarefaction wave connecting $U_*$ and $U^*$ with $n_*>n^*$.
	Consider the Riemann problem of Burgers equation
	\begin{equation}\label{1.039}
		\begin{cases}
			w_t + w w_x = 0,\\
			w(0,x)=
			\begin{cases}
				w_*, & x<0,\\
				w^*, & x>0,
			\end{cases}
		\end{cases}
	\end{equation}
	for $w_*< w^*$.	It is  known that \eqref{1.039} has a rarefaction wave solution $w^r(t,x)=w^r\big(\tfrac{x}{t}\big)$, which takes the  form
	\begin{equation}\label{1.40}
		w^r(t,x)=w^r\left(\frac{x}{t}\right)=
		\begin{cases}
			w_*, & \dfrac{x}{t}\le w_*,\\
			\dfrac{x}{t}, & w_*\le \dfrac{x}{t}\le w^*,\\[4pt]
			w^*, & \dfrac{x}{t}\ge w^*.
		\end{cases}
	\end{equation}
	As in \cite{mn2}, we can get a smooth approximate solution of the 1-rarefaction wave
	by using the smooth solution to the Burgers equation:	
	\begin{equation}\label{1.39}
		\begin{cases}
			w_t + w w_x = 0,\\
			w(0,x)= \dfrac{w^* + w_*}{2} + \dfrac{w^* - w_*}{2}\tanh x.
		\end{cases}
	\end{equation}
	The solution $w(t, x)$ of \eqref{1.39} has the
	following properties.

	\begin{lemma}[\cite{mn2}]\label{la:1.4}
		Let $w^*>w_*$ and $\tilde w = w^*-w_*$.	The Cauchy problem \eqref{1.39}  has a unique smooth global solution $w(t,x)$ such that
		\begin{equation*}\label{1.43}
			\hspace{-8.6cm}	(1) \	w_* < w(t,x) < w^*,\  w_x>0, \ for \ x\in \mathbb{R}, \ t\geq 0.
		\end{equation*}
		$(2)$ The following estimates hold for all $t> 0$ and $p \in [1,+\infty]$:
		\begin{equation*}\label{1.44}
			\begin{aligned}
				&\|w_x(t,\cdot)\|_{L^p(\mathbb{R})} \le C \min\big(\tilde w,\, \tilde w^{1/p} t^{-1+1/p}\big),\\
				&	\|w_{xx}(t,\cdot)\|_{L^p(\mathbb{R})} \le C \min\big(\tilde w,\, t^{-1}\big).
			\end{aligned}
		\end{equation*}
		$(3)$ If $ w^*<0$,  then it holds that for any $ x\ge 0$ and $t\ge 0$,
		\begin{equation*}\label{1.46}
			\begin{aligned}
				&	|w(t,x)-w^*| \le \tilde w e^{-2\big(|x|+|w^*|t\big)},
				\\
				&	|w_x(t,x)| \le C\tilde w e^{-2\big(|x|+|w^*|t\big)}.
			\end{aligned}
		\end{equation*}
		$(4)$ It holds that for any $x\le w_*t$ and $t\ge 0$,
		\begin{equation*}
			\label{1.45}\begin{aligned}
				&	|w(t,x)-w_*| \le \tilde w e^{ -2|x-w_*t|},\\
				&	|w_x(t,x)| \le C\tilde w e^{-2|x-w_*t|}.
			\end{aligned}
		\end{equation*}
		\begin{equation*}\label{1.47}
			\hspace{-10.6cm}	(5) \ 	\lim_{t\to+\infty}\sup_{x\in\mathbb{R}} \left|w(t,x)-w^r\left( \frac{x}{t}\right) \right| = 0.
		\end{equation*}
	\end{lemma}

	We construct the smooth approximate 1-rarefaction wave $(\tilde{q}^R, \tilde{n}^R)$ of the 1-rarefaction wave 	$(q^r,n^r)(\frac{x}{t})$
	by
	\begin{equation}\label{1.48}
		\begin{cases}
			w_*=2\lambda_1(q_*,n_*) - \lambda_1(q^*,n^*),\quad w^*=\lambda_1(q^*,n^*),\\
			w(t,x)=\lambda_{1}(\tilde{q}^R, \tilde{n}^R)(t,x),\\
			\Sigma(\tilde{q}^R, \tilde{n}^R)=\Sigma(q_*,n_*)=\Sigma(q^*,n^*),
		\end{cases}
	\end{equation}
	where $	\Sigma(\tilde{q}^R,\tilde{n}^R)=\tilde{n}^R- \int_{}^{\tilde{q}^R} \frac{s+\sqrt{s^2+4n(s)}}{2}  ds$ is the 1-Riemann invariant.
	$(\tilde{q}^R, \tilde{n}^R)$ satisfies
	\begin{equation}
		\begin{cases}
			\tilde{q}^R_t-\tilde{n}^R_{x }= 0,\\\tilde{n}^R_t-\bigl(\tilde{n}^R \tilde{q}^R\bigr)_{x} = 0,
		\end{cases}
	\end{equation}
	and has the following properties.
	\begin{lemma}
		\label{la:1.5}
		Let $\delta_R=|n_*-n^*|$.	The smooth approximate 1-rarefaction wave $(\tilde{q}^R,\tilde{n}^R)(t,x)$ satisfies:
		
		\vspace{0.15cm}
		
		\noindent$(1)$ $\tilde{n}^R_x = -\dfrac{\sqrt{(\tilde{q}^R)^2+4\tilde{n}^R}}{2}w_x < 0$ and $\tilde{q}^R_x = \dfrac{2}{\tilde{q}^R+\sqrt{(\tilde{q}^R)^2+4\tilde{n}^R}}\tilde{n}^R_x< 0,\ \forall x\in\mathbb{R}\text{ and } t\ge 0$.
		
		\vspace{0.15cm}
		
		\noindent$(2)$ For  $t \ge 0$ and $p\in[1,+\infty]$, it holds that
		\begin{equation*}
			\begin{aligned}
				\|(\tilde{q}^R_x,\tilde{n}^R_x)\|_{L^p(\mathbb{R})} &\le C \min\left( \delta_R,\delta_R^{1/p}(1+t)^{-1+1/p}\right) ,\\
				\|(\tilde{q}^R_{xx},\tilde{n}^R_{xx})\|_{L^p(\mathbb{R})} &\le C \min\left( \delta_R,(1+t)^{-1}\right) .
			\end{aligned}
		\end{equation*}
		
		\noindent	$(3) $ For  $x\ge 0, t\ge 0$, it holds that
		\begin{equation*}
			\begin{aligned}
				|(\tilde{q}^R,\tilde{n}^R)(t,x)-(q^*,n^*)| &\le C\delta_R e^{-2\left(|x|+|\lambda_1(q^*,n^*)|t\right)},\\
				|(\tilde{q}^R_x,\tilde{n}^R_x)(t,x)| &\le C\delta_R e^{-2\left(|x|+|\lambda_1(q^*,n^*)|t\right)}.
			\end{aligned}
		\end{equation*}
		\noindent$(4)$ $\displaystyle\lim_{t\to+\infty}\sup_{x\ge \sigma t} \big|(\widetilde{q}^R,\widetilde{n}^R)(t,x)-(q^r,n^r)\left(\frac{x}{t}\right)\big| = 0.$

	\end{lemma}

	Then, based on the change of variable \((t,x)\to (t,\xi = x-\sigma t)\), we define a smooth approximate 1-rarefaction wave 	$U^R(t, \xi)$ as
	\begin{equation}\label{1.49}
		U^R(t, \xi) = (q^R, n^R)(t, \xi) := (\tilde{q}^R, \tilde{n}^R)(t, \xi + \sigma t).
	\end{equation}
	$U^R(t,\xi)$ thus has the following properties.
	\begin{lemma}\label{la:1.7}
		The smooth approximate 1-rarefaction wave $(q^{R}, n^{R})(t,\xi )$ satisfies
		\begin{equation}\label{1.60}
			\begin{cases}
				q^{R}_t-\sigma q^{R}_{\xi}-n^{R}_{\xi }= 0,\\[2mm]
				n^{R}_t-\sigma n^{R}_{\xi}-\left( n^{R} q^{R}\right)_{\xi } = 0,\\[2mm]
				(q^{R}, n^{R})(t, 0)=(q_{*}, n_{*}), \ \ \
				(q^{R}, n^{R})(t, +\infty)=(q^{*}, n^{*}).
			\end{cases}
		\end{equation}
		Moreover, for  $p \in[1, +\infty]$ and $t\ge 0$, it holds that
		\begin{equation}\label{1.62}
			\left\{
			\begin{aligned}
				&q_{\xi}^{R}, n_{\xi}^{R}<0,\quad |q_{\xi}^{R}|\leq C |n_{\xi}^{R}|\leq C\delta_{R},\\[3mm]
				&\left\|(q_{\xi}^{R}, n_{\xi}^{R})\right\|_{L^{p}(\mathbb{R}_{+})}\leq \frac{C\delta_{R}^{1/p}}{(1+t)^{1-1/p}},\\[3mm]
				&
				\left\|(q_{\xi\xi}^{R}, n_{\xi\xi}^{R})\right\|_{L^{p}(\mathbb{R}_{+})}\leq C\min\left( \delta_{R},\frac{1}{1+t}\right) ,\\[3mm]
				&\left|(q^{R}-q^{*}, n^{R}-n^{*})(t,\xi)\right|+\left|(q_{\xi}^{R}, n_{\xi}^{R})(t,\xi)\right|
				\leq C\delta_{R}e^{-C\big(|\xi+\sigma t|+t\big)},\ \xi\geq -\sigma t,
			\end{aligned}
			\right.
		\end{equation}
		and
		\begin{equation}\label{1.53}
			\lim_{t\to+\infty}\sup_{\xi\in\mathbb{R}_{+}}
			\left|
			(q^{R}, n^{R})(t,\xi)-
			(q^{r}, n^{r})\left(\frac{\xi+\sigma t}{t}\right)
			\right|=0.
		\end{equation}
	\end{lemma}
	\subsection{ Properties of viscous shock wave}\label{se:2.1.3}
	
	There exists a unique 2-viscous shock wave \(U^S=(q^S,n^S)(\zeta)\) with \(\zeta=x-s t=\xi-(s-\sigma)t\) for \eqref{1.9} to connect constant states $U^{*}=(q^*,n^*)$  and $U_+=(q_+,n_+)$, $n_*>n_+$, which  satisfies
	\begin{equation}\label{1.76}
		\begin{cases}
			-s q^S_{\zeta}-n^S_{\zeta}=0,\\[2mm]
			-s n^S_{\zeta}-\bigl(n^Sq^S\bigr)_{\zeta}=n^S_{\zeta\zeta},\\[2mm]
			(q^S,n^S)(-\infty)=(q^*,n^*),\ \ \
			(q^S,n^S)(+\infty)=(q_+,n_+),
		\end{cases}
	\end{equation}
	where
	\begin{equation*}
		s=\frac{-q^*+\sqrt{(q^*)^2+4n_+}}{2}>0.
	\end{equation*}

	\begin{lemma}\label{la:1.8}
		For	the	2-viscous shock wave $U^{S}=(q^{S}, n^{S})(\zeta)$ of \eqref{1.76}, it holds that
		\begin{equation*}\label{1.78}
			\begin{aligned}
				& n_{\zeta}^{S}<0,\ q_{\zeta}^{S}>0,\\[2mm]
				& |q^{S}(\zeta)-q^{*}|,|n^{S}(\zeta)-n^{*}|\leq C\delta_{S} e^{-C \delta_{S}|\zeta|}, \ \ \ \text{if }  \zeta  < 0,\\[2mm]
				& |q^{S}(\zeta)-q_{+}|,|n^{S}(\zeta)-n_{+}|\leq C \delta_{S} e^{-C \delta_{S}|\zeta|},\ \  \text{if } \zeta >0,\\[2mm]
				&\left| (q_{\zeta}^{S}, n_{\zeta}^{S}) \right| \leq C \delta_{S}^2e^{-C \delta_{S}|\zeta|} ,\quad|(q_{\zeta\zeta}^{S},n_{\zeta\zeta}^{S})|\leq C\delta_{S}\left| (q_{\zeta}^{S}, n_{\zeta}^{S}) \right|,
			\end{aligned}
		\end{equation*}
		where	$\delta_{S}=|n^*-n_+|$.
	\end{lemma}
	The proof of this lemma can be found in \cite{ckkv}, here we omit the details.

	\subsection{Estimates on the relative quantities}
	We recall several estimates on the relative quantities and refer to \cite{ckkv,kv0,lev,hkkko} for the details. For a differentiable function $F:\mathbb R\to\mathbb R$, we define its relative quantity as
	\begin{equation}\label{2.1}
		F(v|u):= F(v)-F(u)-F'(u)(v-u).
	\end{equation}
	In particular, when $F$ is convex, then the relative quantity is nonnegative.
	For
	\begin{equation}\label{2.2}
		\Pi(n):= n\ln n -n,\quad n>0,
	\end{equation}
	one can deduce that
	\begin{equation}\label{2.3}
		\Pi(n_2|n_3)= \Pi(n_2)-\Pi(n_3)-\Pi'(n_3)(n_2-n_3), \ \ \ \forall n_2,n_3>0.
	\end{equation}
	\begin{lemma}[\cite{ckkv}]\label{la:2.1}
		For a given constant $n_->0$, there exist positive constants $\delta_*$ and $C$ such that if
		\begin{equation*}\label{2.4}
			0<\delta_1<\delta_*,\quad \left|\frac{n_2}{n_3}-1\right|<\delta_1,\quad \frac{n_-}{2}<n_3<2n_-,
		\end{equation*}
		then
		\begin{equation*}\label{2.5}
			\Pi(n_2|n_3)\ge \frac{n_3}{2}\left( \left(\frac{n_2}{n_3}-1\right)^2-\frac13\left(\frac{n_2}{n_3}-1\right)^3\right) ,
		\end{equation*}
		and
		\begin{equation*}\label{2.6}
			\Pi(n_2|n_3)\le \frac{n_3}{2}\left( \left(\frac{n_2}{n_3}-1\right)^2-\frac13\left(\frac{n_2}{n_3}-1\right)^3\right) +C\delta_1\left|\frac{n_2}{n_3}-1\right|^3.
		\end{equation*}
	\end{lemma}

	\subsection{Poincar\'{e} type inequality}

	\begin{lemma}[\cite{hkkko}]\label{la:2.2}
		For any $c<d$ and function $f:[c, d] \rightarrow \mathbb{R}$ satisfying $\int_c^d(y-c)(d-$ $y)\left|f^{\prime}(y)\right|^2 d y<\infty$,
		
		\begin{equation*}
			\int_c^d\left|f(y)-\frac{1}{d-c} \int_c^d f(y) d y\right|^2 d y \leq \frac{1}{2} \int_c^d(y-c)(d-y)\left|f^{\prime}(y)\right|^2 dy.
		\end{equation*}
	\end{lemma}

	\section{A priori estimate for  Theorem 1.1 }\label{3}
	In this section, we state an a priori estimate for the $H^1$-perturbation between the solution and the superposition wave. The composite wave $\overline{U}=(\overline{q},\overline{n})$ is constructed as a superposition of the inflow boundary layer, the approximate 1-rarefaction wave  and the 2-viscous shock wave, which satisfy \eqref{1.28},  \eqref{1.60} and \eqref{1.76}, respectively. The 2-viscous shock wave
	is shifted by the function $X(t)$   defined in \eqref{3.3}, and constant shift $\beta$.
	\begin{equation}\label{3.1}
		\overline{U}(t,\xi)=
		\begin{pmatrix}
			\overline{q}(t,\xi)\\
			\overline{n}(t,\xi)
		\end{pmatrix}
		:=
		\begin{pmatrix}
			q^{BL}(\xi)+q^{R}(t,\xi)+q^{S}\big(\xi-(s-\sigma)t-X(t)-\beta\big)-q_{*}-q^{*}\\	n^{BL}(\xi)+n^{R}(t,\xi)+n^{S}\big(\xi-(s-\sigma)t-X(t)-\beta\big)-n_{*}-n^{*}
		\end{pmatrix}.
	\end{equation}
	For convenience of notation, we denote
	\begin{equation}\label{3.2}
		n^{BL}=n^{BL}(\xi),\quad n^{R}=n^{R}(t,\xi),\quad n^{S}=n^{S}\big(\xi-(s-\sigma)t-X(t)-\beta\big).
	\end{equation}
	
	\subsection{Construction of shift}
	The shift $X(t)$ is defined by
	\begin{equation}\label{3.3}
		\begin{cases}
			\dot{X}(t)=\dfrac{M}{\delta_S} \left(
			\displaystyle\int_{\mathbb{R}_+} \sqrt{\delta_S}\, ab a_{\xi}
			\frac{n - \overline{n}}{\overline{n}} \, d\xi
			+
			\int_{\mathbb{R}_+} \sqrt{\delta_S}\, ab a_{\xi}
			\frac{\varphi(n)}{s} \, d\xi
			\right),\\[2mm]
			X(0)=0,
		\end{cases}
	\end{equation}
	where
	\begin{equation}\label{3.4}
		\varphi(n)=\frac{1}{s}\left(\Pi(n|\overline{n}) + \left(1+\frac{\sqrt{\delta_S}}{\overline{n}}a\right)(n-\overline{n})\right),\Pi(n|\overline{n})=n\ln \frac{n}{\overline{n}}-\left(n-\overline{n}\right),
	\end{equation}
	and $M$ is a constant which will be determined in the proof of Lemma \ref{la:4.5}. The weight functions $a$ and $b$ are  explicitly defined as
	\begin{equation}\label{3.5}
		a(t,\xi) = 1+\frac{n^*-n^S\left(\xi -(s-\sigma)t -X(t)-\beta\right)}{\sqrt{\delta_S}},\quad
		b(t,\xi)= \frac{n^{BL}(\xi)+n^R(t,\xi)-n_*}{n_*},
	\end{equation}
	which yields
	\begin{equation}\label{3.6}
		\begin{aligned}
			&1 \leq a \leq 1+\sqrt{\delta_{S}},\quad a_{\xi}=-\frac{n_{\xi}^{S}}{\sqrt{\delta_{S}}}>0 ,\\[2mm]
			& 1-\frac{\delta_{R}}{n_*}\leq b\leq 1+\frac{\delta_{BL}}{n_*},\quad b_{\xi}=\frac{n^{BL}_{\xi}+n^{R}_{\xi}}{n_*}<0.
		\end{aligned}
	\end{equation}
	The existence of the function $X(t)$ follows from the results below.
	\begin{lemma}[\cite{ckkv}]\label{la:3.1}
		Let $p > 1$ and $T > 0$. Suppose that a function $F : [0,T] \times \mathbb{R} \to \mathbb{R}$ satisfies
		\[
		\sup_{x\in\mathbb{R}} |F(t,x)| \leq f_1(t)
		\quad \text{and} \quad
		\sup_{\substack{x,z\in\mathbb{R},\\ x\neq z}} \left| \frac{F(t,x)-F(t,z)}{x-z} \right| \leq f_2(t)
		\quad \text{for } t\in[0,T]
		\]
		for some functions $f_1(t) \in L^1(0,T)$ and $f_2(t) \in L^p(0,T)$. Then for any $x_0 \in \mathbb{R}$, there exists a unique absolutely continuous function $X : [0,T] \to \mathbb{R}$ satisfying
		\begin{equation}\label{3.07}
			\left\{\begin{aligned}
				&	\dot X(t) = F(t,X(t)) & \text{for a.e. } t\in[0,T],\\
				&X(0) = x_0.
			\end{aligned}\right.
		\end{equation}
	\end{lemma}
	
	\begin{proposition}\label{pr:3.1}
		For any $c_1,c_2>0$, there exists a constant $C>0$ such that for any $T>0$, and any function $n\in L^\infty((0,T)\times\mathbb{R})$ with
		\begin{equation}\label{3.7}
			c_1 \leq n(t,x) \leq c_2,\quad (t,x)\in[0,T]\times\mathbb{R},
		\end{equation}
		\eqref{3.3} has a unique Lipschitz continuous solution $X$, and $\left|X(t)\right|\le C\left\|n-\overline{n}\right\|_{L^{\infty}}t$, $t\in[0,T]$.	
	\end{proposition}
	\begin{proof}
		Applying   Lemma \ref{3.1}, we let
		\begin{equation}
			F(t,X(t))= \frac{M}{\delta_S} \left(
			\int_{\mathbb{R}_+} \sqrt{\delta_S}\, ab a_{\xi}
			\frac{n - \overline{n}}{\overline{n}} \, d\xi
			+
			\int_{\mathbb{R}_+} \sqrt{\delta_S}\, ab a_{\xi}
			\frac{\varphi(n)}{s} \, d\xi
			\right)
		\end{equation}and $ x_0=0$.
		Since $a$ and $b$ are bounded and $M$ is a constant, there exists a constant $C>0$ such that
		\begin{equation}\label{3.010}
			\begin{aligned}
				&	\sup_{X(t)\in\mathbb{R}} |F(t,X(t))|\leq\frac{C}{\sqrt{\delta_{S}}}\left\|n-\overline{n} \right\|_{L^{\infty}}\int_{\mathbb{R}_+}a_{\xi}d\xi\leq C \left\|n-\overline{n} \right\|_{L^{\infty}},\\
			\end{aligned}
		\end{equation}
		and
		\begin{equation}
			\begin{aligned}
				\sup_{X(t)\in\mathbb R} \left|\partial_X F(t,X(t))\right|& \leq \frac{C}{\delta_{S}^{\frac{3}{2}}}\int_{\mathbb{R}_{+}}\left|n^{S}_{\xi}\right|^2\left|n-\overline{n}\right|d\xi+\frac{C}{\delta_{S}}\int_{\mathbb{R}_{+}}\left|n^{S}_{\xi\xi}\right|\left|n-\overline{n}\right|d\xi\\
				&\quad+\frac{C}{\delta_{S}}\int_{\mathbb{R}_{+}}\left|n^{S}_{\xi}\right|^2d\xi+\frac{C}{\delta_{S}}\int_{\mathbb{R}_{+}}\left|n^{S}_{\xi}\right|^2\left|n-\overline{n}\right|d\xi\\
				&\leq C\delta_{S}^2+C\delta_{S}\left\|n-\overline{n} \right\|_{L^{\infty}}.				
			\end{aligned}
		\end{equation}
		Due to the boundedness  of $\overline{n}$ and \eqref{3.7}, we derive that $	\sup_{X(t)\in\mathbb{R}} |F(t,X(t)),	\partial_X F(t,X(t))|\leq C$.	
		Thus there is a  unique Lipschitz continuous solution $X$ of \eqref{3.07} on $[0,T]$.
		Moreover, since $\left|\dot{X}(t)\right|\le C\left\|n-\overline{n} \right\|_{L^{\infty}}$ by \eqref{3.010}, we can obtain $\left|X(t)\right|\le C\left\|n-\overline{n}\right\|_{L^{\infty}}t$, $t\in[0,T]$.  This proposition can be proved.
	\end{proof}
	\subsection{A priori estimate}
	The proof of Theorem \ref{th:1.1} consists of the local existence of solutions and the a priori estimates. The proof of local existence  is
	similar to \cite{ckkv,hkkko},  we therefore focus on
	the following a
	priori estimate.	
	\begin{proposition}[A priori estimate]\label{pr:3.2}
		For any $U_- \in \Omega_{1}$, there exist positive constants $C$, $\delta_0$ and $\varepsilon_1$ such that for any constant states $U_*$, $U^*$ and $U_+$ with $U_{*} \in BL(U_{-}) \cap \Gamma$, $U^* \in R_1(U_*)$ and $U_+ \in S_2(U^*)$ satisfying $\delta_{B L}+\delta_R+\delta_S < \delta_0$, there exists $\beta > 0$ large enough (depending only on the shock strength $\delta_S$) such that the following holds. Suppose that $(q,n)$ is the solution to \eqref{1.9} on $[0, T]$ for some $T>0$ and $(\overline{q}, \overline{n})$ is the superposition defined in \eqref{3.1}.  Also, let $X(t)$ be the shift given in \eqref{3.3}, where $a$ and $b$ are the weight functions defined in \eqref{3.5}. Assume that
		\begin{equation}\label{3.9}
			q-\overline{q} \in C\left([0, T] ; H^{1}\left(\mathbb{R}_{+}\right)\right),\ n-\overline{n} \in C\left([0, T] ; H^{1}\left(\mathbb{R}_{+}\right)\right) \cap L^{2}\left(0, T ; H^{2}\left(\mathbb{R}_{+}\right)\right),
		\end{equation}
		and
		\begin{equation}\label{3.10}
			\| (q-\overline{q}, n-\overline{n})\| _{L^{\infty}\left(0, T ; H^{1}\left(\mathbb{R}_{+}\right)\right)} \leq \varepsilon_{1}.
		\end{equation}
		Then, for all $0 \leq t \leq T$, it holds that
		\begin{equation}\label{3.11}
			\begin{aligned}
				&\sup_{0 \leq t \leq T}\|U-\overline{U}\|_{H^1(\mathbb{R}_+)}^{2}+\int_{0}^{t}\big(\delta_{S}|\dot{X}|^{2}+G_2+G_3+G_4+G_5+G_6 \big)ds+\int_{0}^{t}(q-\overline{q})_{\xi}^2\Big|_{\xi=0}ds\\
				&\quad+\int_{0}^{t}\int_{\mathbb{R}_+}\left(n-\overline{n}\right)_{\xi}^2d\xi ds
				+\int_{0}^{t}\int_{\mathbb{R}_+}\left(q-\overline{q}\right)_{\xi}^2d\xi ds+\int_{0}^{t}\int_{\mathbb{R}_+}\left(n-\overline{n}\right)_{\xi\xi}^2d\xi ds\\
				&\leq C\|U(0,\cdot)-\overline{U}(0,\cdot)\|_{H^1(\mathbb{R}_+)}^{2}  +C\delta_{0}^{\frac{1}{6}},
			\end{aligned}
		\end{equation}	
		where $C$ is a positive constant independent of $T$ and
		\begin{equation}
			\begin{aligned}
				G_{2}&:=\frac{s}{2}\int_{\mathbb{R}_+} b a_{\xi}\big(q-\overline{q}+\varphi(n)\big)^2 d\xi,
				&	G_3 &:= -\int_{\mathbb{R}_+} a \frac{n^R q_{\xi}^R}{n_*} \Pi(n|\overline{n}) \,d\xi, \\
				G_4 &:= -\int_{\mathbb{R}_+} a \frac{(n^Rq^R)_{\xi}}{2n_*} (q-\overline{q})^2 d\xi, &
				G_5 &:= \int_{\mathbb{R}_+} \frac{a}{n_*} n_{\xi}^{BL} \left( \frac{\sigma(q-\overline{q})^2}{2} + (\sigma+q)\Pi(n|\overline{n}) \right) d\xi,\\
				G_6&:=\int_{\mathbb{R}_+} |n^S_{\xi}| \left(\frac{n-\overline{n}}{\overline{n}}\right)^2 d\xi	.\\
			\end{aligned}
		\end{equation}
	\end{proposition}
	\section{$L^2$-perturbation estimate}\label{4}
	Now we begin to prove the a priori estimate. Throughout the proof, we write  $L^{p}:=L^{p}(\mathbb{R}_{+})$, $H^1:=H^1(\mathbb{R}_+)$ and $H^{2}:=H^{2}(\mathbb{R}_{+})$. In this section, we are going to prove the following Lemma \ref{la:4.1}.
	
	\begin{lemma}\label{la:4.1}
		Under the assumptions of Proposition \ref{pr:3.2}, for any
		$t\in [0,T]$, it holds that
		\begin{equation}\label{4.1}
			\begin{aligned}
				&\sup_{0 \leq t \leq T}\|U-\overline{U}\|_{L^{2}}^{2}+\int_{0}^{t}\big(\delta_{S}|\dot{X}|^{2}+G_2+G_3+G_4+G_5+G_6 \big)ds+\int_{0}^{t}\int_{\mathbb{R}_+}  (n-\overline{n})_\xi^2 d\xi ds\\
				&\leq C\|U(0,\cdot)-\overline{U}(0,\cdot)\|_{L^{2}}^{2} +C\varepsilon_1^2\int_{0}^{t}\left\|\left(n-\overline{n}\right)_{\xi\xi}\right\|_{L^2}^2ds\, \\
				&\quad +C\delta_{S}^{\frac{1}{3}}\left(\delta_{BL}^{\frac{1}{3}}+\delta_{R}^{\frac{4}{3}}\right) +	C\delta_{B L}^{\frac{1}{3}} \delta_{R}^{\frac{4}{3}}+ C\varepsilon_{1}^{\frac{2}{3}}\delta_{R}^{\frac{1}{6}} +C\delta_{S}^{\frac{1}{3}}.
			\end{aligned}
		\end{equation}
	\end{lemma}
	
	Before  proving  Lemma \ref{la:4.1}, we give the wave interaction estimates.
	\begin{lemma}\label{la:4.2}
		Under the assumptions of Proposition \ref{pr:3.2}, there exists a positive constant $C$ such that the following estimates hold:
		\begin{equation*}\label{4.4}
			\begin{aligned}
				&(1)\int_{\mathbb{R}_{+}} \big(n_{\xi}^{BL}(q^{R}-q_{*})+q_{\xi}^{R}(n_{*}-n^{BL})\big) d\xi \leq C\left(\frac{\delta_{R}^{1/8}\ln(1+\delta_{BL}t)}{(1+t)^{7/8}}+\frac{\delta_{BL}\delta_{R}}{1+\delta_{BL}t}\right),\\[2mm]
				&(2)\int_{\mathbb{R}_{+}} \big(n_{\xi}^{BL}(q^{*}-q^{S})+q_{\xi}^{S}(n^{BL}-n_{*})\big) d\xi \leq C\left(\delta_{BL}\delta_{S}e^{-C\delta_{S} t}e^{-C\delta_{S}\beta}+\frac{\delta_{BL}\delta_{S}}{1+\delta_{BL}t}\right),\\[2mm]
				&(3)\int_{\mathbb{R}_{+}} \big(n_{\xi}^{R}(q^{*}-q^{S})+q_{\xi}^{S}(n^{R}-n^{*})\big) d\xi \leq C\left(\delta_{R}\delta_{S}e^{-C\delta_{S} t}e^{-C\delta_{S}\beta}+\delta_{R}\delta_{S}e^{-Ct}\right),\\[2mm]
				&(4)\int_{\mathbb{R}_{+}} \big(n_{\xi}^{R}(q_{*}-q^{BL})+q_{\xi}^{BL}(n^{R}-n_{*})\big) d\xi \leq C\left(\frac{\delta_{R}^{1/8}\ln(1+\delta_{BL}t)}{(1+t)^{7/8}}+\frac{\delta_{BL}\delta_{R}}{1+\delta_{BL}t}\right),\\[2mm]
				&(5)\int_{\mathbb{R}_{+}} \big(n_{\xi}^{S}(q_{*}-q^{BL})+q_{\xi}^{BL}(n^{S}-n^{*})\big) d\xi \leq C\left(\delta_{BL}\delta_{S}e^{-C\delta_{S} t}e^{-C\delta_{S}\beta}+\frac{\delta_{BL}\delta_{S}}{1+\delta_{BL}t}\right),\\[2mm]
				&(6)\int_{\mathbb{R}_{+}} \big(n_{\xi}^{S}(q^{*}-q^{R})+q_{\xi}^{R}(n^{S}-n^{*})\big) d\xi \leq C\left(\delta_{R}\delta_{S}e^{-C\delta_{S} t}e^{-C\delta_{S}\beta}+\delta_{R}\delta_{S}e^{-Ct}\right).
			\end{aligned}
		\end{equation*}
	\end{lemma}
	The proof of this lemma is given in Appendix \ref{ac}.

	\subsection{Relative entropy estimate}
	To prove Lemma \ref{la:4.1}, we use the weighted relative entropy method.  Denoting $U=(q,n)$ for \eqref{1.9},  we define the flux, diffusion matrix, and the entropy as
	\begin{equation}\label{4.5}
		\begin{aligned}
			A(U):=\begin{pmatrix}
				-n-\sigma q\\
				-nq-\sigma n
			\end{pmatrix},\quad
			M(U):=\begin{pmatrix}
				0 & 0 \\
				0 & n
			\end{pmatrix},
			\\
			\eta(U):=\frac{q^{2}}{2}+\Pi(n),\quad\Pi(n)=n\ln n-n.
		\end{aligned}
	\end{equation}
	Then  \eqref{1.9} can be rewritten as
	\begin{equation}\label{4.6}
		U_{t}+A(U)_{\xi}=\big(M(U)\partial_{\xi}\nabla \eta(U)\big)_{\xi}.
	\end{equation}
	Recall the definition \eqref{3.1} of the superposition:
	\begin{equation*}\label{4.7}
		\overline{U}(t,\xi):=U^{BL}(\xi)+U^{R}(t,\xi)+U^{S}\big(\xi-(s-\sigma)t-X(t)-\beta\big)-U_{*}-U^{*}.
	\end{equation*}
	Employing  \eqref{1.28}, \eqref{1.76} and \eqref{1.60}, we have
	\begin{equation}\label{4.8}
		\left\{\begin{aligned}
			&	\overline{q}_t-\sigma\overline{q}_\xi-\overline{n}_\xi =-\dot{X}q_\xi^S,\\
			&	\overline{n}_t-\sigma\overline{n}_\xi-\left(\overline{n}\,\overline{q}\right)_\xi =-\dot{X}n_\xi^S+\overline{n}_{\xi\xi}+S,
		\end{aligned}\right.
	\end{equation}
	where $S=S_{1}+S_{2}$ is given by
	\begin{equation}\label{4.9}
		\begin{aligned}
			S_{1}:=&-n^{BL}_{\xi}\left(q^{R}+q^{S}-q_{*}-q^{*}\right)-n^{R}_{\xi}\left(q^{BL}+q^{S}-q_{*}-q^{*}\right)-n^{S}_{\xi}\left(q^{BL}+q^{R}-q_{*}-q^{*}\right)\\
			&-q^{BL}_{\xi }\left(n^{R}+n^{S}-n_{*}-n^{*}\right)-q^{R}_{\xi }\left(n^{BL}+n^{S}-n_{*}-n^{*}\right)-q^{S}_{\xi }\left(n^{BL}+n^{R}-n_{*}-n^{*}\right),\\
		\end{aligned}
	\end{equation}
	and
	\begin{equation}
		\begin{aligned}	
			S_{2}:=&-n^{R}_{\xi\xi}.
		\end{aligned}
	\end{equation}
	Therefore, for the superposition of waves,   \eqref{4.8}   can also be expressed as
	\begin{equation}\label{4.10}
		\overline{U}_t + A(\overline{U})_\xi = \big(M(\overline{U})\partial_\xi \nabla\eta(\overline{U})\big)_\xi - \dot{X}U^{S}_\xi + \begin{pmatrix} 0 \\ S \end{pmatrix}.
	\end{equation}
	Define the relative entropy $\eta(U|\overline{U})$ and relative flux $A(U|\overline{U})$:
	\begin{equation}\label{4.11}
		\begin{aligned}
			&\eta(U|\overline{U}):=\eta(U)-\eta(\overline{U})-\nabla\eta(\overline{U})(U-\overline{U}),\\
			&A(U|\overline{U}):=A(U)-A(\overline{U})-\nabla A(\overline{U})(U-\overline{U}),
		\end{aligned}
	\end{equation}
	with the relative entropy flux $G(U;\overline{U})$:
	\begin{equation}\label{4.12}
		G(U;\overline{U}):=G(U)-G(\overline{U})-\nabla\eta(\overline{U})\big(A(U)-A(\overline{U})\big),
	\end{equation}
	where
	\begin{equation}\label{4.012}
		G(U)= -qn\ln n - \sigma\eta(U)
	\end{equation}
	is the entropy flux of $\eta$ such that $\partial_i G(U) = \sum_{k=1}^2 \partial_k \eta(U)\partial_i A_k(U),\ 1\le i\le 2.$

	By \eqref{4.6} and \eqref{4.10}, the relative quantities are  computed as
	\begin{equation}\label{4.13}
		\begin{aligned}
			&	\eta(U|\overline{U}) = \Pi(n|\overline{n}) + \frac{(q-\overline{q})^2}{2},\quad	\Pi(n|\overline{n}) = n \ln\left(\frac{n}{\overline{n}}\right) - (n - \overline{n}),\\
			& A(U|\overline{U}) = \begin{pmatrix} 0 \\ -\left(n-\overline{n}\right)\left(q-\overline{q}\right) \end{pmatrix},\quad
			G(U;\overline{U}) = -q\Pi\left(n|\overline{n}\right)-\left(n-\overline{n}\right)\left(q-\overline{q}\right)- \sigma\eta(U|\overline{U}).
		\end{aligned}
	\end{equation}
	According to the $a$-contraction method, we introduce a new weighted relative entropy adapted to the system \eqref{1.9}:
	\begin{equation}\label{4.14}
		\int_{\mathbb{R}_+} a(t,\xi)b(t,\xi)\eta\big(U(t,\xi)|\overline{U}(t,\xi)\big)d\xi.
	\end{equation}
	\begin{lemma}\label{la:4.3}
		Let $a$ and $b$ be the weight functions given in \eqref{3.5}. Assuming that $U$ is a solution to \eqref{4.6} and $\overline{U}$  satisfies \eqref{4.10},  then we can derive
		\begin{equation}\label{4.15}
			\begin{aligned}
				\frac{d}{dt}\int_{\mathbb{R}_+} a(t,\xi)\,b(t,\xi)\,\eta(U|\overline{U})d\xi
				= \dot{X}(t)Y  +\sum_{i=1}^{10}B_{i}-\sum_{i=1}^{5}G_i-D+B^{bd}
			\end{aligned}
		\end{equation}
		with
		\begin{align*}
			&B_1 := \frac{s}{2}\int_{\mathbb{R}_+} a_{\xi} b |\varphi(n)|^2 d\xi,
			\qquad\qquad B_2:= -\int_{\mathbb{R}_+} a_{\xi} b \overline{q}\,\Pi(n|\overline{n}) d\xi, \\
			&B_3 := \int_{\mathbb{R}_+} ab \frac{n_{\xi\xi}^S}{\overline{n}} \Pi(n|\overline{n}) d\xi,
			\qquad\qquad B_4 := \int_{\mathbb{R}_+} \left(a\frac{n_{\xi}^S}{\overline{n}}-a_{\xi}\right) b n \ln\frac{n}{\overline{n}} \left(\ln\frac{n}{\overline{n}}\right)_{\xi} d\xi, \\
			&B_5 := \int_{\mathbb{R}_+} ab \frac{n_{\xi}^{BL}+n_{\xi}^R}{\overline{n}} n \ln\frac{n}{\overline{n}} \left(\ln\frac{n}{\overline{n}}\right)_{\xi} d\xi,
			\qquad B_6 := \int_{\mathbb{R}_+} ab \frac{n_{\xi\xi}^R+n_{\xi\xi}^{BL}}{\overline{n}} \Pi(n|\overline{n}) d\xi, \\
			&B_7 := -\int_{\mathbb{R}_+} ab_{\xi} n \ln\frac{n}{\overline{n}} \left(\ln\frac{n}{\overline{n}}\right)_{\xi} d\xi,
			\qquad\quad B_8 := \int_{\mathbb{R}_+} a \frac{n_{\xi}^R+n_{\xi}^{BL}}{n_*} \frac{n^*-n^S}{\overline{n}} (n-\overline{n})(q-\overline{q}) d\xi, \\
			&B_9 := -\int_{\mathbb{R}_+} a \frac{n_{\xi}^R}{n_*}(q-q^R)\Pi(n|\overline{n}) d\xi,
			\qquad B_{10} := -\int_{\mathbb{R}_+} ab \frac{n-\overline{n}}{\overline{n}} S d\xi,	\\
			&G_1:=\int_{\mathbb{R}_+} b a_{\xi} s\, \Pi(n|\overline{n}) \,d\xi,\qquad\qquad\qquad G_{2}:=\frac{s}{2}\int_{\mathbb{R}_+} b a_{\xi}\big(q-\overline{q}+\varphi(n)\big)^2 d\xi,\\
			&G_3 := -\int_{\mathbb{R}_+} a \frac{n^R q_{\xi}^R}{n_*} \Pi(n|\overline{n}) \,d\xi, \qquad\qquad
			G_4 := -\int_{\mathbb{R}_+} a \frac{(n^Rq^R)_{\xi}}{2n_*} (q-\overline{q})^2 d\xi,\\
			& G_5 := \int_{\mathbb{R}_+} \frac{a n_{\xi}^{BL}}{n_*} \left( \frac{\sigma(q-\overline{q})^2}{2} + (\sigma+q)\Pi(n|\overline{n}) \right) d\xi,	\qquad D := \int_{\mathbb{R}_+} abn \left| \left( \ln\frac{n}{\overline{n}} \right)_{\xi} \right|^2 d\xi,
			\\
			&B^{bd} :=\left(abG(U;\overline{U})-abn\ln\frac{n}{\overline{n}}\left(\ln\frac{n}{\overline{n}}\right)_{\xi}\right)\Big|_{\xi=0},		
		\end{align*}
		and
		\begin{equation*}\label{4.17}
			Y := -\int_{\mathbb{R}_+} a_{\xi} b \frac{(q-\overline{q})^2}{2} d\xi
			-\int_{\mathbb{R}_+} a_{\xi} b \Pi(n|\overline{n}) d\xi
			+\int_{\mathbb{R}_+} ab (q-\overline{q}) q_{\xi}^{S} d\xi
			+\int_{\mathbb{R}_+} ab \frac{n-\overline{n}}{\overline{n}} n_{\xi}^{S} d\xi.
		\end{equation*}
	\end{lemma}
	\begin{proof}
		Differentiating the weighted relative entropy \eqref{4.14} and using \eqref{4.12}, we obtain
		\begin{equation}\label{4.18}
			\begin{aligned}
				&\frac{d}{dt}\int_{\mathbb{R}_+} a(t,\xi)\,b(t,\xi)\,\eta(U|\overline{U})\,d\xi\\
				&= (\sigma-s)\int_{\mathbb{R}_+} a_\xi b\eta(U|\overline{U})\,d\xi - \dot{X}(t)\int_{\mathbb{R}_+} a_\xi b\eta(U|\overline{U})\,d\xi + \int_{\mathbb{R}_+} a \frac{n_t^R}{n_*}\eta(U|\overline{U})\,d\xi \\
				&\quad + \int_{\mathbb{R}_+} ab \big(\nabla\eta(U)-\nabla\eta(\overline{U})\big) \left(-\partial_\xi\big(A(U)\big) + \partial_\xi\big(M(U)\partial_\xi\nabla\eta(U)\big)\right) d\xi \\
				&\quad - \int_{\mathbb{R}_+} ab \nabla^2\eta(\overline{U})(U-\overline{U}) \left(-\dot{X}(t)\partial_\xi U^S -\partial_\xi\big(A(\overline{U})\big) + \partial_\xi\big(M(\overline{U})\partial_\xi\nabla\eta(\overline{U})\big)+ \binom{0}{S}\right) d\xi\\
				&= (\sigma-s)\int_{\mathbb{R}_+} a_\xi b\eta(U|\overline{U})\,d\xi + \int_{\mathbb{R}_+} a \frac{n_t^R}{n_*}\eta(U|\overline{U})\,d\xi +\dot{X}(t)Y  +\sum_{i=1}^{6}I_{i},
			\end{aligned}
		\end{equation}
		where $I_1,...,I_6$ and $Y$ are
		\begin{align*}
			Y&:=-\int_{\mathbb{R}_+}a_{\xi}b\eta(U|\overline{U})d\xi+\int_{\mathbb{R}_+}ab\nabla^2\eta(\overline{U})\left(U-\overline{U}\right)\partial_{\xi}U^Sd\xi,\\
			I_1 &:= -\int_{\mathbb{R}_+} ab \partial_\xi G(U;\overline{U})d\xi,\\
			I_2 &:= -\int_{\mathbb{R}_+} ab \partial_\xi \nabla\eta(\overline{U}) A(U|\overline{U})d\xi,\\
			I_3 &:= \int_{\mathbb{R}_+} ab \big(\nabla\eta(U)-\nabla\eta(\overline{U})\big) \partial_\xi \Big(M(U)\partial_\xi\big(\nabla\eta(U)-\nabla\eta(\overline{U})\big)\Big)d\xi,\\	
			I_4 &:= \int_{\mathbb{R}_+} ab \big(\nabla\eta(U)-\nabla\eta(\overline{U})\big) \partial_\xi \Big(\big(M(U)-M(\overline{U})\big)\partial_\xi\nabla\eta(\overline{U})\Big)d\xi,\\
			I_5 &:= \int_{\mathbb{R}_+} ab (\nabla\eta)(U|\overline{U}) \partial_\xi \big(M(\overline{U})\partial_\xi\nabla\eta(\overline{U})\big)d\xi,\\
			I_6 &:= -\int_{\mathbb{R}_+} ab \nabla^2\eta(\overline{U})(U-\overline{U}) \begin{pmatrix} 0 \\ S \end{pmatrix} d\xi.
		\end{align*}
		Using  integration by parts, we have	
		\begin{align*}\label{4.20}
			I_1
			&= \left(abG(U;\overline{U})\right)\Big|_{\xi=0} - \int_{\mathbb{R}_+} a_\xi b q\,\Pi(n|\overline{n})\,d\xi - \int_{\mathbb{R}_+} ab_\xi q\,\Pi(n|\overline{n})\,d\xi
			-\int_{\mathbb{R}_+} a_\xi b (n-\overline{n})(q-\overline{q})\,d\xi \\
			& - \int_{\mathbb{R}_+} ab_\xi (n-\overline{n})(q-\overline{q})\,d\xi	
			-\int_{\mathbb{R}_+} \sigma\,a_\xi b\,\eta(U|\overline{U})\,d\xi - \sigma \int_{\mathbb{R}_+} ab_\xi \left( \frac{(q-\overline{q})^2}{2} + \Pi(n|\overline{n}) \right)d\xi.
		\end{align*}
		By \eqref{4.13}, one has
		\begin{equation*}\label{4.21}
			I_2 = \int_{\mathbb{R}_+} ab \frac{\overline{n}_\xi}{\overline{n}}(n-\overline{n})(q-\overline{q})\,d\xi.
		\end{equation*}
		We rewrite $I_3$ and $I_4$ as
		\begin{equation*}
			\begin{aligned}
				I_3
				&= -\int_{\mathbb{R}_+}( ab)_{\xi} n \ln\frac{n}{\overline{n}} \left(\ln\frac{n}{\overline{n}}\right)_{\xi} d\xi
				-\int_{\mathbb{R}_+} abn \left|\left(\ln\frac{n}{\overline{n}}\right)_{\xi}\right|^2 d\xi-\left(abn\ln\frac{n}{\overline{n}}\left(\ln\frac{n}{\overline{n}}\right)_{\xi }\right)\bigg|_{\xi=0},\\[2mm]
				I_4
				&= -\int_{\mathbb{R}_+}(ab)_{\xi} \frac{n-\overline{n}}{\overline{n}} \overline{n}_\xi \ln\frac{n}{\overline{n}} d\xi
				-\int_{\mathbb{R}_+} ab \frac{n-\overline{n}}{\overline{n}} \overline{n}_\xi \left(\ln\frac{n}{\overline{n}}\right)_{\xi}d\xi -\left(ab\ln\frac{n}{\overline{n}} \frac{n-\overline{n}}{\overline{n}}\overline{n}_{\xi }\right)\bigg|_{\xi=0}.
			\end{aligned}
		\end{equation*}
		Using \eqref{4.13} and
		\begin{equation*}\label{4.23}
			\nabla^2\eta(\overline{U})
			=
			\begin{pmatrix}
				1 & 0\\
				0 & \frac{1}{\overline{n}}
			\end{pmatrix},
		\end{equation*}
		we obtain
		\begin{equation*}\label{4.24}
			\begin{aligned}
				I_5=&\int_{\mathbb{R}_+} ab\,\overline{n}_{\xi\xi}\left(\ln n-\ln\overline{n}-\frac{n-\overline{n}}{\overline{n}}\right)d\xi\\
				=&\int_{\mathbb{R}_+} ab \frac{n^{BL}_{\xi\xi}}{\overline{n}} \Pi(n|\overline{n}) d\xi
				+\int_{\mathbb{R}_+} ab \frac{n^R_{\xi\xi}}{\overline{n}} \Pi(n|\overline{n}) d\xi
				+\int_{\mathbb{R}_+} ab \frac{n^S_{\xi\xi}}{\overline{n}} \Pi(n|\overline{n}) d\xi \\
				&+\int_{\mathbb{R}_+} (ab)_{\xi} \overline{n}_{\xi} \frac{n-\overline{n}}{\overline{n}} \ln\frac{n}{\overline{n}} d\xi
				+\int_{\mathbb{R}_+} ab\frac{\overline{n}_{\xi}}{\overline{n}} n \ln\frac{n}{\overline{n}}\left(\ln\frac{n}{\overline{n}}\right)_{\xi}d\xi\\
				&+\int_{\mathbb{R}_+} ab \overline{n}_{\xi} \left(\frac{n-\overline{n}}{\overline{n}}\right) \left(\ln\frac{n}{\overline{n}}\right)_{\xi} d\xi+\left(ab\,\overline{n}_{\xi}\frac{n-\overline{n}}{\overline{n}}\ln\frac{n}{\overline{n}}\right)\bigg|_{\xi=0},
			\end{aligned}
		\end{equation*}
		and
		\begin{equation*}
			I_6=-\int_{\mathbb{R}_+}ab\frac{n-\overline{n}}{\overline{n}}Sd\xi.
		\end{equation*}
		Furthermore, noticing the following identities:
		\begin{align*}
			&-\int_{\mathbb{R}_+} (ab)_{\xi}(n-\overline{n})(q-\overline{q})\,d\xi
			+\int_{\mathbb{R}_+} ab\frac{\overline{n}_{\xi}}{\overline{n}}(n-\overline{n})(q-\overline{q})\,d\xi \\
			=&-\int_{\mathbb{R}_+} a_{\xi}b(n-\overline{n})(q-\overline{q})\,d\xi
			+\int_{\mathbb{R}_+} (n-\overline{n})(q-\overline{q})ab\frac{n_{\xi}^{S}}{\overline{n}}\,d\xi \\
			&+\int_{\mathbb{R}_+} (n-\overline{n})(q-\overline{q})
			\left( ab\frac{n_{\xi}^{BL}+n_{\xi}^{R}}{\overline{n}}
			-a\frac{n_{\xi}^{BL}+n_{\xi}^{R}}{n_*} \right)d\xi\\
			=&\int_{\mathbb{R}_+} b\left(a\frac{n_{\xi}^{S}}{\overline{n}}-a_{\xi}\right)(n-\overline{n})(q-\overline{q})\,d\xi \\
			&+\int_{\mathbb{R}_+} a\frac{n_{\xi}^{BL}+n^{R}_{\xi}}{n_*}
			\left(\frac{n_* b}{\overline{n}}-1\right)(n-\overline{n})(q-\overline{q})\,d\xi \\
			=&\int_{\mathbb{R}_+} b\left(a\frac{n^{S}_{\xi}}{\overline{n}}-a_{\xi}\right)(n-\overline{n})(q-\overline{q})\,d\xi
			+\int_{\mathbb{R}_+} a\frac{n^{BL}_{\xi}+n^{R}_{\xi}}{n_*}
			\frac{n^*-n^S}{\overline{n}}(n-\overline{n})(q-\overline{q})\,d\xi,
		\end{align*}		
		and		
		\begin{align*}
			&\int_{\mathbb{R}_+} a\frac{n_t^R}{n_*} \eta(U|\overline{U})\,d\xi
			-\int_{\mathbb{R}_+} \sigma a\frac{n_{\xi}^R + n_{\xi}^{BL}}{n_*} \eta(U|\overline{U})\,d\xi
			-\int_{\mathbb{R}_+} ab_{\xi} q \Pi(n|\overline{n})\,d\xi \\
			=& \int_{\mathbb{R}_+} a\frac{n_t^R - \sigma n^{R}_{\xi}}{n_*} \eta(U|\overline{U})\,d\xi
			-\int_{\mathbb{R}_+} \sigma a\frac{n^{BL}_{\xi}}{n_*} \eta(U|\overline{U})\,d\xi \\
			&-\int_{\mathbb{R}_+} a\frac{n^{R}_{\xi}}{n_*} q \Pi(n|\overline{n})\,d\xi
			-\int_{\mathbb{R}_+} a\frac{n^{BL}_{\xi}}{n_*} q \Pi(n|\overline{n})\,d\xi\\
			=&\int_{\mathbb{R}_+} a\frac{(n^Rq^R)_{\xi}}{2n_*}(q-\overline{q})^2\,d\xi
			+\int_{\mathbb{R}_+} a\frac{n^R q_{\xi}^R}{n_*}\Pi(n|\overline{n})\,d\xi
			-\int_{\mathbb{R}_+} a\frac{n_{\xi}^R}{n_*}(q-q^R)\Pi(n|\overline{n})\,d\xi \\
			&-\int_{\mathbb{R}_+}\frac{a}{n_*}n_{\xi}^{BL}\frac{\sigma (q-\overline{q})^2}{2}\,d\xi
			-\int_{\mathbb{R}_+} a\frac{n_{\xi}^{BL}}{n_*}(\sigma+q)\Pi(n|\overline{n})\,d\xi,
		\end{align*}
		and
		\begin{equation*}
			\begin{aligned}
				&\int_{\mathbb{R}_+} ab \frac{\overline{n}_{\xi}}{\overline{n}} n\left(\ln\frac{n}{\overline{n}}\right)_{\xi} \ln\frac{n}{\overline{n}} \,d\xi -\int_{\mathbb{R}_+} (ab)_{\xi} n \ln\frac{n}{\overline{n}} \left(\ln\frac{n}{\overline{n}}\right)_{\xi} \,d\xi\\
				=&\int_{\mathbb{R}_+} n\ln\frac{n}{\overline{n}} \left(\ln\frac{n}{\overline{n}}\right)_{\xi} b\left(a\frac{n_{\xi}^S}{\overline{n}}-a_{\xi}\right) d\xi \\
				&+\int_{\mathbb{R}_+} ab \frac{n_{\xi}^{BL}+n_{\xi}^R}{\overline{n}} n\ln\frac{n}{\overline{n}} \left(\ln\frac{n}{\overline{n}}\right)_{\xi} d\xi
				-\int_{\mathbb{R}_+} ab_{\xi} n\ln\frac{n}{\overline{n}} \left(\ln\frac{n}{\overline{n}}\right)_{\xi} d\xi,
			\end{aligned}
		\end{equation*}
		and
		\begin{equation*}\label{4.28}
			\begin{aligned}
				&\int_{\mathbb{R}_+} b\left(a\frac{n_{\xi}^S}{\overline{n}}-a_{\xi}\right)(n-\overline{n})(q-\overline{q})\,d\xi
				-s\int_{\mathbb{R}_+} a_{\xi}b\frac{(q-\overline{q})^2}{2}\,d\xi -\int_{\mathbb{R}_+} b a_{\xi} q \Pi(n|\overline{n})\,d\xi \\
				=&\int_{\mathbb{R}_+} b\left(a\frac{-\sqrt{\delta_{S}}\,a_{\xi}}{\overline{n}}-a_{\xi}\right)(n-\overline{n})(q-\overline{q})\,d\xi
				-\int_{\mathbb{R}_+} b a_{\xi}(q-\overline{q})\Pi(n|\overline{n})\,d\xi \\
				&\quad -\int_{\mathbb{R}_+} b a_{\xi} \overline{q}\Pi(n|\overline{n})\,d\xi
				-s\int_{\mathbb{R}_+} a_{\xi}b\frac{(q-\overline{q})^2}{2}\,d\xi \\
				=&-s\int_{\mathbb{R}_+} b a_{\xi}(q-\overline{q})\frac{1}{s}\Big(\Pi(n|\overline{n})+\left(1+\frac{\sqrt{\delta_{S}}}{\overline{n}}a\right)(n-\overline{n})\Big)\,d\xi			\\
				&\quad
				-s\int_{\mathbb{R}_+} a_{\xi}b\frac{(q-\overline{q})^2}{2}\,d\xi
				-\int_{\mathbb{R}_+} b a_{\xi}\overline{q}\Pi(n|\overline{n})\,d\xi \\
				=&-\frac{s}{2}\int_{\mathbb{R}_+} b a_{\xi}\big(q-\overline{q}+\varphi(n)\big)^2 d\xi
				+\frac{s}{2}\int_{\mathbb{R}_+} b a_{\xi}\big|\varphi(n)\big|^2 d\xi
				-\int_{\mathbb{R}_+} b a_{\xi}\overline{q}\Pi(n|\overline{n})\,d\xi,
			\end{aligned}		
		\end{equation*}
		then we obtain \eqref{4.15}.
		In addition, for $\int_{\mathbb{R}_+} a\frac{n_{\xi}^{BL}}{n_*}(\sigma+q)\Pi(n|\overline{n})\,d\xi$ in $G_5$, noting that \\
		\begin{equation*}
			\begin{aligned}
				\sigma+q&=\sigma+q_*+q-q_*=-q_*+q-q_*\\
				&\leq-q_*+C(\varepsilon_{1}+\delta_{B L}+\delta_{R}+\delta_{S}),
			\end{aligned}
		\end{equation*}
		and the smallness of  $\delta_{B L}+\delta_{R}+ \delta_{S}$ and $\varepsilon_{1}$,  we observe $\sigma+q<0$. Therefore, $			\int_{\mathbb{R}_+} a\frac{n_{\xi}^{BL}}{n_*}(\sigma+q)\Pi(n|\overline{n})\,d\xi$ is a good term with $n^{BL}_{\xi}<0$.
		Thus,  Lemma \ref{la:4.3} is proved.
	\end{proof}
	We next estimate the boundary term $B^{\text{bd}}$.
	\begin{lemma}\label{la:4.4}
		Under the assumptions of Proposition \ref{pr:3.2},	there exist  positive constants $C$  and $\varepsilon_{1}$ such that
		\begin{equation}\label{4.29}
			\int_{0}^{t} \left|B^{\text{bd}}\right| ds \leq C\varepsilon_1^2\int_{0}^{t}\left\|\left(n-\overline{n}\right)_{\xi\xi}\right\|_{L^2}^2ds+C\delta_{S}^\frac{1}{3}  e^{-C \delta_{S} \beta}.
		\end{equation}
	\end{lemma}
	\begin{proof}
		Based on the calculation results about $G(U;\overline{U})$, $B^{bd}$ can be rewritten as
		\begin{equation*}
			B^{bd}=\sum_{i=1}^4B_{i}^{bd},
		\end{equation*}
		where
		\begin{equation*}\label{4.30}
			\begin{aligned}
				&B_{1}^{\text{bd}}:=-\left(abq\Pi\left(n|\overline{n}\right)\right)\Big|_{\xi=0},\quad B_{2}^{\text{bd}}:=-\left(ab\left(n-\overline{n}\right)\left(q-\overline{q}\right)\right)\Big|_{\xi=0},\\
				&	B_{3}^{\text{bd}}:=-\left(ab \sigma\eta(U|\overline{U})\right)\Big|_{\xi=0},\quad B_{4}^{\text{bd}}:=-\left(abn\left(\ln \frac{n}{\overline{n}}\right)_{\xi}\ln \frac{n}{\overline{n}} \right)\Big|_{\xi=0}.
			\end{aligned}
		\end{equation*}
		Using Lemma \ref{la:2.1},  $B_{1}^{\text{bd}}$ can be estimated  as
		\begin{equation}\label{4.31}
			\begin{aligned}
				\left|B_{1}^{\text{bd}}\right|\leq C\left(n-\overline{n}\right)^2\Big|_{\xi=0}.
			\end{aligned}
		\end{equation}
		When $\xi=0$, one has
		\begin{equation}\label{4.32}
			\overline{U}(t,0)=U_{-}+U^{S}\left(-\left(s-\sigma\right)t-X(t)-\beta\right)-U^{*}.
		\end{equation}
		By $\left|X(t)\right| \leq C \varepsilon_{1} t$, we obtain
		\begin{equation*}\label{4.34}
			-\left(s-\sigma\right)t-X(t)-\beta \leq-\frac{\left(s-\sigma\right)t}{2}-\beta<0.
		\end{equation*}	
		We can thereby get
		\begin{equation}\label{4.33}
			\left|n_{-}-\overline{n}(t,0)\right| \leq\left|n^{S}\left(-\left(s-\sigma \right)t-X(t)-\beta\right)-n^{*}\right| \leq C \delta_{S} e^{-C \delta_{S} t} e^{-C \delta_{S} \beta}.
		\end{equation}
		Substituting \eqref{4.33} into \eqref{4.31} yields
		\begin{equation}\label{4.35}
			\int_{0}^{t} \left|B_{1}^{\text{bd}}\right| \ ds \leq C\delta_{S}^2 e^{-C \delta_{S} \beta} \int_{0}^{t} e^{-C \delta_{S} s} ds \leq C \delta_{S} e^{-C \delta_{S} \beta}.
		\end{equation}
		For $B_{2}^{\text{bd}}$ and $B_{3}^{\text{bd}}$, it follows from
		\begin{equation*}\label{4.36}
			\left| q_{-} - \overline{q}(t,0) \right| = \left| q^{S}\left(-(s-\sigma)t - X(t) - \beta\right) - q^{*} \right| \leq C \delta_{S} e^{-C \delta_{S} t} e^{-C \delta_{S} \beta}
		\end{equation*}
		that
		\begin{equation}\label{4.37}
			\int_{0}^{t} \left|B_{2}^{\text{bd}} \right|ds ,\ \int_{0}^{t}\left|  B_{3}^{\text{bd}} \right| ds \leq C \delta_{S}  e^{-C \delta_{S} \beta}.
		\end{equation}
		For $B_{4}^{\text{bd}}$, we use \eqref{4.32}, Sobolev inequality  and\\
		\begin{equation*}\label{4.40}
			|\overline{n}_{\xi}(t,0)| \leq \big|n_{\xi}^{BL}(0) + n_{\xi}^{R}(t,0) + n_{\xi}^{S}\big(-(s-\sigma)t - X(t) - \beta\big)\big|
			\leq C (\delta_{BL}^{2} + \delta_{R} + \delta_{S}^{2})
		\end{equation*}
		to obtain
		\begin{equation}\label{4.38}
			\begin{aligned}
				\int_{0}^{t} \left|B_{4}^{\text{bd}}\right| ds  & \leq C\int_{0}^{t}\left|n_--\overline{n}(s,0)\right|\left\|(n-\overline{n})_{\xi}\right\|_{L^{\infty}}ds+C\int_{0}^{t}\left(\delta_{B L}^2+\delta_{R}+\delta_{S}^2\right)\delta_{S}^2 e^{-C \delta_{S} s} e^{-C \delta_{S} \beta}ds\\
				&\le C\int_{0}^{t} |n_--\overline{n}(s,0)|^{\frac{4}{3}}ds + C\int_{0}^{t} \|(n-\overline{n})_\xi\|_{L^2}^2 \|(n-\overline{n})_{\xi\xi}\|_{L^2}^2\,ds\\
				&\quad+C\int_{0}^{t}\left(\delta_{B L}^2+\delta_{R}+\delta_{S}^2\right)\delta_{S}^2 e^{-C \delta_{S} s} e^{-C \delta_{S} \beta}ds\\
				&\leq C\varepsilon_1^2\int_{0}^{t}\left\|\left(n-\overline{n}\right)_{\xi\xi}\right\|_{L^2}^2ds+C\delta_{S}^\frac{1}{3}  e^{-C \delta_{S} \beta}.
			\end{aligned}
		\end{equation}
		Combining  \eqref{4.35}, \eqref{4.37} and \eqref{4.38}, and using the smallness of $\delta_{B L}$, $\delta_{R}$ and $\delta_{S}$, we complete the proof of Lemma \ref{la:4.4}.
	\end{proof}
	\subsection{Leading order estimates}
	We decompose  $Y$ as
	\begin{equation}\label{4.41}
		\begin{aligned}
			Y&=-\sqrt{\delta_S}\int_{\mathbb{R}_+} ab \frac{n-\overline{n}}{\overline{n}} a_{\xi} d\xi
			-\int_{\mathbb{R}_+} a_{\xi} b \Pi(n|\overline{n}) d\xi
			-\frac12\int_{\mathbb{R}_+} a_{\xi} b \big|(q-\overline{q})+\varphi(n)\big|^2 d\xi\\
			&\quad+\int_{\mathbb{R}_+} a_{\xi} b (q-\overline{q})\varphi(n) d\xi
			+\frac12\int_{\mathbb{R}_+} a_{\xi} b \varphi^2(n) d\xi +\int_{\mathbb{R}_+} ab (q-\overline{q}) \frac{\sqrt{\delta_S}}{s} a_{\xi} d\xi\\
			&=-\sqrt{\delta_S}\int_{\mathbb{R}_+} ab \frac{n-\overline{n}}{\overline{n}} a_{\xi} d\xi- \sqrt{\delta_S}\int_{\mathbb{R}_+} ab a_{\xi} \frac{\varphi(n)}{s} d\xi	-\frac12\int_{\mathbb{R}_+} a_{\xi} b \varphi^2(n) d\xi\\
			&\quad- \int_{\mathbb{R}_+} a_{\xi} b \Pi(n|\overline{n}) d\xi-\frac12\int_{\mathbb{R}_+} a_{\xi} b \big((q-\overline{q})+\varphi(n)\big)^2 d\xi\\
			&\quad+ \int_{\mathbb{R}_+} a_{\xi} b \varphi(n)\big((q-\overline{q})+\varphi(n)\big) d\xi+\int_{\mathbb{R}_+} ab \frac{\sqrt{\delta_S}}{s} a_{\xi} \big((q-\overline{q})+\varphi(n)\big) d\xi\\
			&=:\sum_{i=1}^7Y_i.
		\end{aligned}
	\end{equation}
	Therefore, from the construction of $\dot{X}(t)$, we obtain
	\begin{equation}\label{4.43}
		\begin{aligned}
			\dot{X}(t)Y = -\frac{\delta_S}{M}\big|\dot{X}(t)\big|^2 + \dot{X}(t)\sum_{i=3}^7 Y_i.
		\end{aligned}
	\end{equation}
	\begin{lemma}\label{la:4.5}	
		Under the  assumptions of Proposition \ref{pr:3.2}, there exist  positive constants $C$ and $M$ such that
		\begin{equation}\label{4.44}
			\begin{aligned}
				-\frac{\delta_S}{2M}|\dot{X}|^2 + B_1+B_2+B_3 -G_1-\frac{3}{4}D\leq B_{11}+B_{12}-CG_6,
			\end{aligned}
		\end{equation}
		where \begin{equation}\label{4.45}
			\begin{aligned}
				&B_{11}:=C\int_{\mathbb{R}_+} a_\xi \left|\frac{n-\overline{n}}{\overline{n}}\right|^3 d\xi, \qquad G_6:=\int_{\mathbb{R}_+} |n^S_{\xi}| \left(\frac{n-\overline{n}}{\overline{n}}\right)^2 d\xi,\\
				&B_{12}:=C\int_{\mathbb{R}_+} a_\xi \Big(\big|n^{BL}-n_{*}+n^R-n^*\big|+\big|q^{BL}-q_{*}+q^R-q^*\big|\Big)
				\left(\frac{n-\overline{n}}{\overline{n}}\right)^2d\xi.
			\end{aligned}
		\end{equation}
	\end{lemma}
	\begin{proof}
		For each fixed $t$, we define the  variable $y=y(\xi)$ by
		\begin{equation*}\label{4.46}
			y:=\frac{n^{*}-n^{S}\big(\xi-(s-\sigma)t-X(t)-\beta\big)}{\delta_{S}},
		\end{equation*}
		which satisfies
		\begin{equation*}\label{4.47}
			\frac{dy}{d\xi}=-\frac{n_{\xi}^{S}\big(\xi-(s-\sigma)t-X(t)-\beta\big)}{\delta_{S}}=\frac{1}{\sqrt{\delta_{S}}}a_{\xi}>0,
		\end{equation*}
		and
		\begin{equation*}\label{4.48}
			y(0)=\frac{n^{*}-n^{S}\big(-(s-\sigma)t-X(t)-\beta\big)}{\delta_{S}}=:y_{0}>0,\quad \lim_{\xi\to+\infty}y(\xi)=1.
		\end{equation*}
		From Lemma \ref{la:1.8}, we have
		\begin{equation*}\label{4.49}
			y_{0}\leq Ce^{-C\delta_{S}\beta}.
		\end{equation*}
		Thus, by taking $\beta$ sufficiently large, we can determine that $y_0$ approaches $0$. We define $w$ by
		\begin{equation*}\label{4.50}
			w(y):=\frac{n(\xi(y))-\overline{n}(\xi(y))}{\overline{n}(\xi(y))}.
		\end{equation*}
		Using the  variable $y$,  we can rewrite the terms $Y_{1}$ and $Y_{2}$ as
		\begin{equation*}\label{4.51}
			\begin{aligned}
				Y_1 &
				= -\delta_S\int_{y_0}^{1} ab w(y) dy, \ \ \ \ \
				Y_2 &=  -\delta_S\int_{y_0}^{1} ab \frac{\varphi(n)}{s} dy.
			\end{aligned}
		\end{equation*}
		From the definition of $\varphi$ in \eqref{3.4} and the boundedness of the composite wave, we can get
		\begin{equation}\label{4.52}
			\begin{aligned}
				\left|Y_1 + \delta_S\int_{y_0}^{1}  w dy\right|&=\left|
				\delta_S \int_{y_0}^{1} (1-a)w\,dy
				-\delta_S \int_{y_0}^{1} a(b-1)w\,dy
				\right|\\[2mm]
				&
				\leq \delta_S^{\frac{3}{2}}\int_{y_0}^{1} |w| dy+C\delta_{S}\left(\delta_{R}+\delta_{BL}\right)\int_{y_0}^{1}\left|w\right|dy,
			\end{aligned}
		\end{equation}
		and
		\begin{equation}\label{4.521}
			\begin{aligned}
				&\left|Y_2
				+ \int_{y_0}^{1} \delta_S  \frac{n^*}{(s^*)^2} w dy \right|\\
				&= \Biggl|
				-\delta_S \int_{y_0}^{1} \frac{\varphi(n)}{s}dy
				+\delta_S \int_{y_0}^{1}
				\frac{n^*}{(s^*)^2}wdy
				-\int_{y_0}^{1}
				\delta_S(a-1)\frac{\varphi(n)}{s}dy
				-\int_{y_0}^{1}
				\delta_S(b-1)a\frac{\varphi(n)}{s}dy
				\Biggr| \\
				&= \Biggl|
				\delta_S \int_{y_0}^{1}
				\left(
				-\frac{\varphi(n)}{s}
				+\frac{\bar n}{s^2}w
				-\frac{\bar n}{s^2}w
				+\frac{n^*}{(s^*)^2}w
				\right)dy \\
				&\qquad
				-\int_{y_0}^{1}
				\delta_S(a-1)\frac{\varphi(n)}{s}dy
				-\int_{y_0}^{1}
				\delta_S(b-1)a\frac{\varphi(n)}{s}dy
				\Biggr| \\
				&\le
				\delta_S \int_{y_0}^{1}
				\left|
				\frac{\varphi(n)}{s}
				-\frac{\bar n}{s^2}w
				\right|dy
				+\delta_S \int_{y_0}^{1}
				\left|
				\left(
				\frac{n^*}{(s^*)^2}
				-\frac{\bar n}{s^2}
				\right)w
				\right|dy \\
				&\qquad
				+C\delta_S^{\frac{3}{2}}\int_{y_0}^{1}|w|\,dy
				+C\delta_S(\delta_{BL}+\delta_R)
				\int_{y_0}^{1}|w|dy\\
				&\leq C\int_{y_0}^{1}\delta_S \big(\varepsilon_{1} + \delta_S^{\frac12}\big)|w| dy
				+ C\int_{y_0}^{1} \delta_S \big(\delta_{BL} + \delta_R\big) |w| dy	,		
			\end{aligned}
		\end{equation}
		where  we have used the fact that
		\begin{equation*}\label{4.53}
			\left| \frac{n^*}{(s^*)^2} - \frac{\overline{n}}{s^2} \right|
			\leq C\left|\delta_{B L}+\delta_{R}+\delta_{S}\right|,\quad s^{*}=\frac{-q^*+\sqrt{(q^*)^2+4n^*}}{2}.
		\end{equation*}
		Therefore, one can obtain
		\begin{equation}\label{4.54}
			\begin{aligned}
				& \left| \dot{X}(t) - M\Big(1+\frac{n^*}{(s^*)^2}\Big)\int_{y_0}^{1}  w dy \right|
				&\leq C \delta_S^{\frac12}\int_{y_0}^{1} |w| dy + C\varepsilon_1\int_{y_0}^{1} |w| dy
				+ C\int_{y_0}^{1} (\delta_{BL}+\delta_R) |w| dy.
			\end{aligned}
		\end{equation}
		\eqref{4.54} and the  inequality $\frac{\gamma^2}{2}-\theta^2\le (\gamma-\theta)^2$ for all $\theta, \gamma\ge0$ give
		\begin{equation}\label{4.55}
			\begin{aligned}
				-\frac{\delta_S}{2M}|\dot{X}|^2
				&\leq -\frac{M\delta_S}{4(s^*)^4}\big(n^*+(s^*)^2\big)^2\left(\int_{y_0}^{1}  w dy\right)^2 \\
				&\quad + C\delta_S \big(\varepsilon_1+\delta_S^{\frac12}\big)^2 (1-y_0)\int_{y_0}^{1} |w|^2 dy
				+ C\delta_S (\delta_{BL}+\delta_R)^2\left(\int_{y_0}^{1} |w| dy\right)^2.
			\end{aligned}
		\end{equation}
		For $B_1$, we use the definition of $\varphi(n)$  to derive
		\begin{equation}\label{4.56}
			\begin{aligned}
				B_1 &= \frac{s}{2} \int_{y_0}^{1} \sqrt{\delta_S}\, b \big|\varphi(n)\big|^2 dy\\[2mm]
				&= \frac{1}{2s} \int_{y_0}^{1} \sqrt{\delta_S}\, b \left( \Pi(n|\overline n) + \left(1+\frac{\sqrt{\delta_S}}{\overline n}a\right)(n-\overline n) \right)^2 dy\\[2mm]
				&\leq \frac{\sqrt{\delta_S}(n^*)^2}{2s^*}\int_{y_0}^{1} b w^2 dy
				+\delta_S \frac{n^*}{s^*}\int_{y_0}^{1} b w^2 dy
				+\frac{(n^*)^2}{2s^*}\delta_S^{\frac12}\int_{y_0}^{1} bw^3 dy \\
				&\quad+ C\big(\delta_S^{\frac32}+\delta_S\varepsilon_1\big)\int_{y_0}^{1} b w^2 dy
				+ C\big(\delta_S^{\frac32}+\delta_S^{\frac12}\varepsilon_1\big)\int_{y_0}^{1} b|w|^3 dy
				\\
				&\quad+ C\delta_S^{\frac12}\int_{y_0}^{1} \big|n^{BL}-n_{*}+n^{R}-n^*\big|(b w^2 + b \left|w\right|^3)dy.
			\end{aligned}
		\end{equation}
		By using $\Pi(n|\overline{n}) = \frac{\overline{n}}{2}w^2 - \frac{\overline{n}}{6} w^3+ O(w^3)$ and $\left|O(w^3)\right|\leq C\varepsilon_{1}\left|w\right|^3$, $ B_2$ can be estimated as
		\begin{equation}\label{4.57}
			\begin{aligned}
				B_2
				&= -\int_{y_0}^{1} \frac{\overline{n}    \,\overline{q}}{2} b w^2 \sqrt{\delta_S}\, dy
				+\int_{y_0}^{1} \frac{\overline{n}\, \overline q}{6} b w^3 \sqrt{\delta_S}\, dy
				-\int_{y_0}^{1} \sqrt{\delta_S}\, b\overline q O(w^3) dy\\
				&\leq -\int_{y_0}^{1}\frac{n^*q^*}{2}\sqrt{\delta_S}\,b w^2 dy
				+\int_{y_0}^{1}\frac{n^*q^*}{6}\sqrt{\delta_S}\,bw^3 dy
				+C\delta_S^{\frac32}\int_{y_0}^{1} b w^2 dy
				+C\delta_S^{\frac32}\int_{y_0}^{1} b|w|^3 dy\\
				&
				+C\delta_S^{\frac12}\varepsilon_1\int_{y_0}^{1} b|w|^3 dy
				+C\delta_S^{\frac12}\int_{y_0}^{1}\big(\big|n^{BL}-n_{*}+n^R-n^*\big|+\big|q^{BL}-q_{*}+q^R-q^*\big|\big)\big(b w^2 +b|w|^3\big)dy,
			\end{aligned}				
		\end{equation}
		here  we have used the fact that
		\begin{equation*}\label{4.58}
			\begin{aligned}
				|n^* q^* - \overline{n}\,\overline{q}|
				\leq C \big|n^{BL}-n_{*}+n^R-n^*+n^S-n^*\big|
				+ C \big|q^{BL}-q_{*}+q^R-q^*+q^S-q^*\big|.
			\end{aligned}
		\end{equation*}
		Similarly,  $B_3$ can be estimated as
		\begin{equation}\label{4.59}
			\begin{aligned}
				B_3
				&\le C\delta_S^2 \int_{y_0}^{1} b w^2 dy + C\delta_S^2(1+\varepsilon_1) \int_{y_0}^{1} b |w|^3 dy.
			\end{aligned}
		\end{equation}
		For $G_1$, we can get
		\begin{equation}\label{4.60}
			\begin{aligned}
				G_1 &= \int_{y_0}^{1}\sqrt{\delta_S}\,bs\,\Pi(n|\overline{n}) dy
				\\
				&\geq \int_{y_0}^{1}\frac{\sqrt{\delta_S}s^* n^*}{2}b w^2 dy
				-C\int_{y_0}^{1}\delta_S^{\frac32}b w^2 dy
				-C\int_{y_0}^{1}\big|n^{BL}-n_{*}+n^R-n^*\big|\delta_S^{\frac12}b w^2 dy \\
				&\quad -\int_{y_0}^{1}\frac{\sqrt{\delta_S}s^* n^*}{6}bw^3 dy
				-C\int_{y_0}^{1}\delta_S^{\frac32}b|w|^3 dy
				-C\delta_S^{\frac12}\int_{y_0}^{1}\big|n^{BL}-n_{*}+n^R-n^*\big| b|w|^3 dy \\
				&\quad -C\int_{y_0}^{1}\delta_S^{\frac12}\varepsilon_1 b|w|^3 dy  .
			\end{aligned}
		\end{equation}
		Noticing 	$n^*-s^* q^*-(s^*)^2=0$ and combining \eqref{4.56}-\eqref{4.60} lead to
		\begin{equation}\label{4.61}
			\begin{aligned}
				&	B_1+B_2+B_3-G_1\\
				&\leq
				\frac{\delta_S n^*}{s^*}\int_{y_0}^{1}b w^2 dy  +\frac{\delta_S^{\frac12} n^*}{2s^*}
				\left(n^*+\frac{q^*s^*}{3}+\frac13(s^*)^2\right)\int_{y_0}^{1}bw^3 dy \\
				&\quad +C\left(\delta_S^{\frac32}+\delta_S\varepsilon_1\right)\int_{y_0}^{1}bw^2 dy
				+C\left(\delta_S^{\frac32}+\delta_S^{\frac12}\varepsilon_1\right)\int_{y_0}^{1}b|w|^3 dy \\
				&\quad +C\delta_S^{\frac12}\int_{y_0}^{1}
				\big(\big|n^{BL}-n_{*}+n^R-n^*\big|+\big|q^{BL}-q_{*}+q^R-q^*\big|\big)
				\big(bw^2+b|w|^3\big)dy.
			\end{aligned}
		\end{equation}

		For $D$, by using the variable $y$ and Poincar\'{e} type inequality, it follows that
		\begin{align}\label{4.62}
			D
			&=\int_{y_0}^{1}\frac{ab\overline{n}^2}{s n}y(1-y)|w_y|^2\delta_S dy\notag\\
			&\geq \int_{y_0}^{1}\frac{b}{s^*}\big(n^*-C(\delta_S+\varepsilon_1)\big)y(1-y)|w_y|^2\delta_S dy
			\notag\\
			&\quad
			+\int_{y_0}^{1}b\big(n^*-C(\delta_S+\varepsilon_1)\big)y(1-y)|w_y|^2\delta_S\left(\frac1s-\frac1{s^*}\right)dy \\
			&\geq \int_{y_0}^{1}\frac{b n^*}{s^*}\delta_S\big(1-C(\delta_S+\varepsilon_1)\big)(y-y_0)(1-y)|w_y|^2 dy\notag\\
			&\geq 2\frac{n^*}{s^*}\delta_S\big(1-C(\delta_S+\varepsilon_1)\big)(1-\frac{\delta_R}{n_*})
			\left(\int_{y_0}^{1}|w|^2 dy-\frac{1}{1-y_0}\left(\int_{y_0}^{1}w dy\right)^2\right)\notag.
		\end{align}
		Combining \eqref{4.61} and \eqref{4.62}, we obtain
		\begin{equation}\label{4.63}
			\begin{aligned}
				&B_1+B_2+B_3-G_1-\frac{3}{4}D\\
				&\leq-\frac{n^*}{2s^*}\delta_S\int_{y_0}^{1}w^2 dy
				+C\Big(\delta_S\delta_{BL}+\delta_S\delta_R+\delta_S\varepsilon_1
				+\delta_S^{\frac32}\Big)\int_{y_0}^{1}w^2 dy
				+C\delta_S^{\frac12}\int_{y_0}^{1}|w|^3 dy\\
				&
				+C\delta_S^{\frac12}\int_{y_0}^{1}\big(\big|n^{BL}-n_{*}+n^R-n^*\big|
				+\big|q^{BL}-q_{*}+q^R-q^*\big|\big)\big(w^2+|w|^3\big)dy\\
				&\quad+\frac{3n^*}{2s^*}\delta_S\big(1-C(\delta_S+\varepsilon_1)\big)
				\left(1-\frac{\delta_R}{n_*}\right)
				\frac{1}{1-y_0}\left(\int_{y_0}^{1}wdy\right)^2.
			\end{aligned}
		\end{equation}	
		Using \eqref{4.55} and \eqref{4.63}, we have		
		\begin{equation}\label{4.64}
			\begin{aligned}
				&-\frac{\delta_S}{2M}|\dot{X}|^2+B_1+B_2+B_3-G_1-\frac{3}{4}D \\
				&\leq -\frac{M\delta_S}{4(s^*)^4}\big(n^*+(s^*)^2\big)^2\left(\int_{y_0}^{1}w dy\right)^2
				+C\delta_S\left(\varepsilon_1+\delta_S^{\frac12}\right)^2(1-y_0)\int_{y_0}^{1}w^2 dy \\
				&\quad +C\delta_S(\delta_{BL}+\delta_R)^2\left(\int_{y_0}^{1}|w|dy\right)^2 \\
				&\quad +\frac{3n^*}{2s^*}\delta_S\big(1-C(\delta_S+\varepsilon_1)\big)\left(1-\frac{\delta_R}{n_*}\right)\frac{1}{1-y_0}\left(\int_{y_0}^{1}w dy\right)^2
				-\frac{n^*}{2s^*}\delta_S\int_{y_0}^{1}w^2 dy \\
				&\quad +C\delta_S^{\frac12}\int_{y_0}^{1}|w|^3 dy+C\big(\delta_S\delta_{BL}+\delta_S\delta_R+\delta_S^{\frac32}+\delta_S\varepsilon_1\big)\int_{y_0}^{1}w^2 dy\\
				&\quad+C\delta_S^{\frac12}\int_{y_0}^{1}\big(\big|n^{BL}-n_{*}+n^R-n^*\big|+\big|q^{BL}-q_{*}+q^R-q^*\big|\big)\big(w^2+|w|^3\big)dy. \\
			\end{aligned}
		\end{equation}
		By choosing $M=\frac{8(s^*)^3 n^*}{\big(n^*+(s^*)^2\big)^2}
		$ and taking $\beta$ sufficiently large so that $y_0 < \dfrac14$, we  derive that
		\begin{equation*}\label{4.67}
			\begin{aligned}
				&-\frac{\delta_S}{2M}|\dot{X}|^2+B_1+B_2+B_3-G_1-\frac{3}{4}D \\
				&\leq -C\int_{\mathbb{R}_+} |n^S_{\xi}| \left(\frac{n-\overline{n}}{\overline{n}}\right)^2 d\xi
				+C\int_{\mathbb{R}_+} a_\xi \left|\frac{n-\overline{n}}{\overline{n}}\right|^3 d\xi \\
				&\quad +C\int_{\mathbb{R}_+} a_\xi \Big(\big|n^{BL}-n_{*}+n^R-n^*\big|+\big|q^{BL}-q_{*}+q^R-q^*\big|\Big)
				\left(\frac{n-\overline{n}}{\overline{n}}\right)^2d\xi.
			\end{aligned}
		\end{equation*}
		The proof of  Lemma \ref{la:4.5} is completed.
	\end{proof}
	\subsection{Estimates on the remaining terms}
	For $\dot{X} \sum\limits_{i=3}^{7} Y_{i}$, we use Young's inequality to obtain
	\begin{equation*}\label{4.68}
		\left|	\dot{X} \sum_{i=3}^{7} Y_{i}\right|
		\leq \varepsilon\frac{\delta_{S}}{2 M}|\dot{X}|^{2}+\frac{C}{\delta_{S}} \sum_{i=3}^{7}\left|Y_{i}\right|^{2}.
	\end{equation*}
	The following lemma provides  estimates for each term in $\frac{C}{\delta_{S}} \sum\limits_{i=3}^{7}\left|Y_{i}\right|^{2}$.
	\begin{lemma}\label{la:4.6}
		Under the  assumptions of Proposition \ref{pr:3.2},  we have
		\begin{equation}\label{4.69}
			\begin{aligned}
				&\frac{C}{\delta_{S}}\left|Y_{3}\right|^{2} \leq C\varepsilon_{1}^2 G_6,
				\qquad
				&\frac{C}{\delta_{S}}&\left|Y_{4}\right|^{2} \leq  C \varepsilon_{1}^2 G_6,\\
				&	\frac{C}{\delta_{S}} \left|Y_{5}\right|^{2} \leq C\varepsilon_{1}^2\delta_{S}^{\frac{1}{2}}G_2,\qquad
				&	\frac{C}{\delta_{S}}& \left|Y_{6}\right|^{2} \leq C\varepsilon_{1}^2\delta_{S}^{\frac{1}{2}}G_2,\qquad
				&	\frac{C}{\delta_{S}} \left|Y_{7}\right|^{2} \leq C\delta_{S}^{\frac{1}{2}}G_2.\\
			\end{aligned}
		\end{equation}
	\end{lemma}
	\begin{proof}
		It follows from \eqref{3.4} that
		\begin{equation}\label{4.70}
			\begin{aligned}
				\frac{C}{\delta_S}|Y_3|^2
				&\le \frac{C}{\delta_S}\left(\int_{\mathbb R_+} a_{\xi} b \varphi^2(n)\,d\xi\right)^2 \\
				&\le \frac{C}{\delta_S^2} \int_{\mathbb R_+} |n_{\xi}^S| (n-\overline n)^2 d\xi \int_{\mathbb R_+} |n_{\xi}^S| (n-\overline n)^2 d\xi \\
				&\le C \varepsilon_1^2 G_6.
			\end{aligned}
		\end{equation}
		For $\frac{C}{\delta_{S}}\left|Y_{4}\right|^{2}$, we have
		\begin{equation}\label{4.71}
			\begin{aligned}
				\frac{C}{\delta_S}|Y_4|^2
				&\le \frac{C}{\delta_S} \left(\int_{\mathbb R_+} a_{\xi} b \Pi(n|\overline n)\,d\xi\right)^2 \\
				&\le \frac{C}{\delta_S} \int_{\mathbb R_+}\frac{|n_{\xi }^S|}{\sqrt{\delta_S}}(n-\overline n)^2 d\xi \int_{\mathbb R_+}\frac{|n_{\xi}^S|}{\sqrt{\delta_S}}(n-\overline n)^2 d\xi \\
				& \le C \varepsilon_1^2 G_6.
			\end{aligned}
		\end{equation}
		For $\frac{C}{\delta_S}|Y_5|^2$, we can obtain
		\begin{equation}\label{4.72}
			\begin{aligned}
				\frac{C}{\delta_S}|Y_5|^2
				&\le \frac{C}{\delta_S} \int_{\mathbb R_+} a_{\xi} b |(q-\overline q)+\varphi(n)|^2 d\xi \int_{\mathbb R_+} a_{\xi} b |q-\overline q+\varphi(n)|^2 d\xi \\
				&\le C \delta_S^{\frac{1}{2}}G_2 \int_{\mathbb R_+}\big(|q-\overline q|^2+|n-\overline n|^2\big)d\xi \\
				&
				\le C \delta_S^{\frac12} \varepsilon_1^2 G_2.
			\end{aligned}
		\end{equation}
		By H\"older's inequality, one has
		\begin{equation}\label{4.73}
			\begin{aligned}
				\frac{C}{\delta_S}|Y_6|^2
				&\le \frac{C}{\delta_S}\left(\int_{\mathbb R_+} a_{\xi}b \varphi(n)\big((q-\overline q)+\varphi(n)\big)d\xi\right)^2 \\
				&\le \frac{C}{\delta_S} \int_{\mathbb R_+} a_{\xi } b \varphi^2(n)\,d\xi \int_{\mathbb R_+} a_{\xi} b \big(q-\overline q+\varphi(n)\big)^2 d\xi \\
				&\le \frac{C}{\delta_S}G_2 \int_{\mathbb R_+}\frac{|n_{\xi}^S|}{\sqrt{\delta_S}}  b(n-\overline n)^2 d\xi  \le C \delta_S^{\frac12} \varepsilon_1^2 G_2.
			\end{aligned}
		\end{equation}
		Finally,  $\frac{C}{\delta_{S}}\left|Y_{7}\right|^{2}$ can be estimated as
		\begin{equation}\label{4.74}
			\begin{aligned}
				\frac{C}{\delta_S}|Y_7|^2
				&\le \frac{C}{\delta_S}\left(\int_{\mathbb R_+} ab \frac{\sqrt{\delta_S}}{s} a_{\xi} \big(q-\overline q+\varphi(n)\big)d\xi\right)^2 \\
				&\le \frac{C}{\delta_S} G_2 \int_{\mathbb R_+}\frac{|n_{\xi}^S|}{\sqrt{\delta_S}} \frac{\delta_S}{s^2} d\xi \\
				&
				\le C \delta_S^{\frac12} G_2.
			\end{aligned}
		\end{equation}	
		The proof of   Lemma \ref{la:4.6} is completed.
	\end{proof}
	
	\begin{lemma}\label{la:4.7}
		Under the  assumptions of Proposition \ref{pr:3.2}, we have
		\begin{equation}\label{4.75}
			\begin{aligned}
				\sum_{i=4}^{12} B_{i} \leq &\varepsilon D+C\left(\delta_{0}+\varepsilon_{1}+\varepsilon\right)\left(G_3+G_4+G_5+G_6\right)+C(\varepsilon_{1}+\varepsilon)\|(n-\overline{n})_{\xi}\|_{L^2}^2\\
				&+C\delta_S^{\frac{4}{3}} \left(\delta_{BL}^{\frac{4}{3}}+\delta_{R}^{\frac{4}{3}}\right) e^{-C\delta_{S}t}e^{-C\delta_{S}\beta}
				+ C\delta_{BL}^{\frac{4}{3}} \frac{\delta_S^{\frac{4}{3}}+\delta_{R}^{\frac{4}{3}}}{(1+\delta_{BL}t)^{\frac{4}{3}}}+C\delta_{R}^{\frac{4}{3}} \delta_{S}^{\frac{4}{3}} e^{-C t}\\
				&+C \varepsilon_{1}^{\frac{2}{3}}\left(\delta_{R}^{\frac{1}{6}}(1+t)^{-\frac{7}{6}} \left(\ln \bigl(1+\delta_{BL} t\bigr)\right)^{\frac{4}{3}}+ \left\|n^R_{\xi\xi}\right\|_{L^1}^{\frac{4}{3}}\right).
			\end{aligned}
		\end{equation}
	\end{lemma}
	\begin{proof}
		Employing Young's inequality with $\varepsilon$ and the definitions of
		$a,b$, we  estimate  $B_4,...,B_{12}$ one by one.
		\begin{align*}\label{4.76}
			B_4 &\leq \varepsilon \int_{\mathbb{R}_+} n\left|\left(\ln\frac{n}{\overline{n}}\right)_{\xi}\right|^2 d\xi + C\int_{\mathbb{R}_+} (n^S_{\xi} - a_{\xi})^2 (n-\overline{n})^2 d\xi
			\leq \varepsilon D + C\delta_S G_6. \\[2mm]
			B_5 &\leq \varepsilon D + C\delta_{BL}^2 G_5 + C\delta_R G_3. \\[2mm]
			B_6 &\leq C\int_{\mathbb{R}_+} |n_{\xi\xi}^R| (n-\overline{n})^2 d\xi + C\int_{\mathbb{R}_+} |n_{\xi\xi}^{BL}| (n-\overline{n})^2 d\xi \\
			&\leq C\|(n-\overline{n})_{\xi}\|_{L^2} \|(n-\overline{n})\|_{L^2} \int_{\mathbb{R}_+} |n_{\xi\xi}^R| d\xi + C\delta_{BL}\int_{\mathbb{R}_+} |n_{\xi}^{BL}| (n-\overline{n})^2 d\xi \\
			&\leq \varepsilon \|(n-\overline{n})_{\xi}\|_{L^2}^2 + C\varepsilon_1^2\left(\int_{\mathbb{R}_+} |n_{\xi\xi}^R |d\xi\right)^2 + C\delta_{BL} G_5.\\
			B_7 &\leq \varepsilon \int_{\mathbb{R}_+} \left|\left(\ln\frac{n}{\overline{n}}\right)_{\xi}\right|^2 d\xi + C\int_{\mathbb{R}_+} (n_\xi^R + n_\xi^{BL})^2 (n-\overline{n})^2 d\xi\leq\varepsilon D+C\delta_{B L}^2G_5+C\delta_{R}G_3. \\		
			B_8 &\le C\int_{\mathbb{R}_+} |n_{\xi}^R|\,|n^*-n^S||n-\overline{n}||q-\overline{q}|\,d\xi
			+ C\int_{\mathbb{R}_+} |n_{\xi}^{BL}|\,|n^*-n^S||n-\overline{n}||q-\overline{q}|\,d\xi \\
			&\le \varepsilon \int_{\mathbb{R}_+} |n_{\xi}^R|(n-\overline{n})^2 d\xi
			+ C\int_{\mathbb{R}_+} |n_{\xi}^R|\delta_S^2 (q-\overline{q})^2 d\xi \\
			&\quad + \varepsilon \int_{\mathbb{R}_+} |n_\xi^{BL}|(n-\overline{n})^2 d\xi
			+ C\int_{\mathbb{R}_+} |n_\xi^{BL}|\delta_S^2 (q-\overline{ q})^2 d\xi \\
			&\le \varepsilon G_3 + C\delta_S^2 G_4 + (\varepsilon + C\delta_S^2)G_5.\\
			B_9 &\leq C\int_{\mathbb{R}_+} |n_\xi^R| \big|q-q^R\big| (n-\overline{n})^2 d\xi \leq  C(\varepsilon_1+\delta_{BL}+\delta_S) G_{3}.
		\end{align*}
		For $B_{10}$, we have
		\begin{equation*}\label{4.85}
			B_{10}=-\int_{\mathbb{R}_{+}}ab\frac{(n-\overline{n})}{\overline{n}}S_{1}d\xi-\int_{\mathbb{R}_{+}}ab\frac{(n-\overline{n})}{\overline{n}}S_{2}d\xi=:F_{1}+F_{2}.
		\end{equation*}
		By the definition of $S_{1}$ in \eqref{4.9}, we  estimate $F_{1}$ as
		\begin{equation}\label{4.86}
			\begin{aligned}
				F_{1}
				=&\int_{\mathbb{R}_{+}}ab\frac{(n-\overline{n})}{\overline{n}}\Big(n^{BL}_{\xi}\left(q^{R}+q^{S}-q_{*}-q^{*}\right)+n^{R}_{\xi}\left(q^{BL}+q^{S}-q_{*}-q^{*}\right)\\
				&\quad+n^{S}_{\xi}\left(q^{BL}+q^{R}-q_{*}-q^{*}\right)+q^{BL}_{\xi }\left(n^{R}+n^{S}-n_{*}-n^{*}\right)\\
				&\quad+q^{R}_{\xi }\left(n^{BL}+n^{S}-n_{*}-n^{*}\right)+q^{S}_{\xi }\left(n^{BL}+n^{R}-n_{*}-n^{*}\right)\Big)d\xi\\
				\leq& C	\int_{\mathbb{R}_{+}} |n-\overline{n}| \left(\left|R_1\right|+\left|R_2\right|+\left|R_3\right|+\left|R_4\right|+\left|R_5\right|+\left|R_6\right|\right) \,d\xi,
			\end{aligned}
		\end{equation}
		where $R_1,...,R_6$ are
		\begin{equation*}\label{4.87}
			\begin{aligned}
				&R_1:=n^{BL}_{\xi}\left(q^{R}-q_{*}\right)+q^{R}_{\xi}\left(n^{BL}-n_*\right),\qquad R_2:=n^{BL}_{\xi}\left(q^{S}-q^{*}\right)+q^{S}_{\xi}\left(n^{BL}-n_*\right),\\
				&	R_3:=n^{R}_{\xi}\Big(q^{BL}-q_{*}\Big)+q^{BL}_{\xi}\left(n^R-n_*\right),\qquad R_4:=n^{R}_{\xi }\left(q^{S}-q^{*}\right)+q^{S}_{\xi}\left(n^R-n^*\right),\\
				&R_5:=n^{S}_{\xi }\left(q^{BL}-q_{*}\right)+q^{BL}_{\xi}\left(n^S-n^*\right),\qquad R_6:=n^{S}_{\xi }\left(q^{R}-q^{*}\right)+q^{R}_{\xi}\left(n^S-n^*\right).
			\end{aligned}
		\end{equation*}
		Applying  Lemma \ref{la:4.2}, the Sobolev inequality and Young's inequality, we obtain
		\begin{equation*}\label{4.88}
			\begin{aligned}
				\int_{\mathbb{R}_{+}} |n-\overline{n}|\left| R_{1}\right| \,d\xi
				&\leq C\|n-\overline{n}\|_{L^{\infty}} \int_{\mathbb{R}_{+}}\left|n^{BL}_{\xi}\left(q^{R}-q_{*}\right)+q^{R}_{\xi}\left(n^{BL}-n_*\right)\right| d\xi \\
				&\leq \varepsilon \left\|(n-\overline{n})_{\xi}\right\|_{L^{2}}^{2}+C \varepsilon_{1}^{\frac{2}{3}}\left(\delta_{R}^{\frac{1}{6}}\frac{\left(\ln\left(1+\delta_{BL}t\right)\right)^{\frac{4}{3}}}{(1+t)^{\frac{7}{6}}}+\frac{\delta_{BL}^{\frac{4}{3}}\delta_{R}^{\frac{4}{3}}}{\left(1+\delta_{BL}t\right)^{\frac{4}{3}}}\right).
			\end{aligned}
		\end{equation*}
		Similarly, we have
		\begin{align*}\label{4.89}
			\int_{\mathbb{R}_{+}} |n-\overline{n}| \left|R_{2}\right| \,d\xi
			& \leq C\| n-\overline{n}\| _{L^{\infty}}\left(\delta_{BL} \delta_{S} e^{-C\delta_{S} t}e^{-C\delta_{S}\beta}+\frac{\delta_{BL} \delta_{S}}{1+\delta_{BL} t}\right) \\
			& \leq \varepsilon \left\|(n-\overline{n})_{\xi}\right\|_{L^{2}}^{2}+C \varepsilon_{1}^{\frac{2}{3}}\left(\delta_{BL}^{\frac{4}{3}} \delta_{S}^{\frac{4}{3}} e^{-C\delta_{S} t}e^{-C\delta_{S}\beta}+\frac{\delta_{BL}^{\frac{4}{3}} \delta_{S}^{\frac{4}{3}}}{\left(1+\delta_{BL} t\right)^{\frac{4}{3}}}\right),\\
			\int_{\mathbb{R}_{+}} |n-\overline{n}| \left|R_{3}\right| \,d\xi &\leq C\|n-\overline{n}\|_{L^{\infty}} \left(\delta_{R}^{\frac{1}{8}}(1+t)^{-\frac{7}{8}}\ln\big(1+\delta_{BL}t\big)+\frac{\delta_{BL}\delta_{R}}{1+\delta_{BL}t}\right) \\
			&\leq \varepsilon \left\|(n-\overline{n})_{\xi}\right\|_{L^{2}}^{2}+C \varepsilon_{1}^{\frac{2}{3}}\left(\delta_{R}^{\frac{1}{6}}\frac{\left(\ln\left(1+\delta_{BL}t\right)\right)^{\frac{4}{3}}}{(1+t)^{\frac{7}{6}}}+\frac{\delta_{BL}^{\frac{4}{3}}\delta_{R}^{\frac{4}{3}}}{\big(1+\delta_{BL}t\big)^{\frac{4}{3}}}\right),\\
			\int_{\mathbb{R}_{+}} |n-\overline{n}|\left| R_{4}\right| \,d\xi
			& \leq C\| n-\overline{n}\| _{L^{\infty}}\left(\delta_{R} \delta_{S} e^{-C\delta_{S} t}e^{-C\delta_{S}\beta}+\delta_{R} \delta_{S} e^{-C t}\right) \\
			& \leq \varepsilon \left\|(n-\overline{n})_{\xi}\right\|_{L^{2}}^{2}+C \varepsilon_{1}^{\frac{2}{3}}\left(\delta_{R}^{\frac{4}{3}} \delta_{S}^{\frac{4}{3}} e^{-C\delta_{S} t}e^{-C\delta_{S}\beta}+\delta_{R}^{\frac{4}{3}} \delta_{S}^{\frac{4}{3}} e^{-C t}\right),\\
			\int_{\mathbb{R}_{+}} |n-\overline{n}|\left| R_{5}\right| \,d\xi
			& \leq C\| n-\overline{n}\| _{L^{\infty}}\left(\delta_{BL} \delta_{S} e^{-C\delta_{S} t}e^{-C\delta_{S}\beta}+\frac{\delta_{BL} \delta_{S}}{1+\delta_{BL} t}\right) \\
			& \leq \varepsilon \left\|(n-\overline{n})_{\xi}\right\|_{L^{2}}^{2}+C \varepsilon_{1}^{\frac{2}{3}}\left(\delta_{BL}^{\frac{4}{3}} \delta_{S}^{\frac{4}{3}} e^{-C\delta_{S} t}e^{-C\delta_{S}\beta}+\frac{\delta_{BL}^{\frac{4}{3}} \delta_{S}^{\frac{4}{3}}}{\left(1+\delta_{BL} t\right)^{\frac{4}{3}}}\right),\\
			\int_{\mathbb{R}_{+}} |n-\overline{n}|\left| R_{6}\right| \,d\xi
			& \leq C\| n-\overline{n}\| _{L^{\infty}}\left(\delta_{R} \delta_{S} e^{-C\delta_{S} t}e^{-C\delta_{S}\beta}+\delta_{R} \delta_{S} e^{-C t}\right) \\
			& \leq \varepsilon \left\|(n-\overline{n})_{\xi}\right\|_{L^{2}}^{2}+C \varepsilon_{1}^{\frac{2}{3}}\left(\delta_{R}^{\frac{4}{3}} \delta_{S}^{\frac{4}{3}} e^{-C\delta_{S} t}e^{-C\delta_{S}\beta}+\delta_{R}^{\frac{4}{3}} \delta_{S}^{\frac{4}{3}} e^{-C t}\right).
		\end{align*}
		Collecting the estimates above, we obtain
		\begin{equation}\label{4.90}
			\begin{aligned}
				F_{1} \leq& \varepsilon \left\|(n-\overline{n})_{\xi}\right\|_{L^{2}}^{2}+C \varepsilon_{1}^{\frac{2}{3}}\Bigl(\delta_{R}^{\frac{1}{6}}(1+t)^{-\frac{7}{6}} \left(\ln \bigl(1+\delta_{BL} t\bigr)\right)^{\frac{4}{3}}+\frac{\delta_{BL}^{\frac{4}{3}} \delta_{R}^{\frac{4}{3}}}{\bigl(1+\delta_{BL} t\bigr)^{\frac{4}{3}}} \\
				&+\delta_{BL}^{\frac{4}{3}} \delta_{S}^{\frac{4}{3}} e^{-C\delta_{S} t}e^{-C\delta_{S}\beta}+\frac{\delta_{BL}^{\frac{4}{3}} \delta_{S}^{\frac{4}{3}}}{\bigl(1+\delta_{BL} t\bigr)^{\frac{4}{3}}}+\delta_{R}^{\frac{4}{3}} \delta_{S}^{\frac{4}{3}} e^{-C\delta_{S} t}e^{-C\delta_{S}\beta}+\delta_{R}^{\frac{4}{3}} \delta_{S}^{\frac{4}{3}} e^{-C t}\Bigr).
			\end{aligned}
		\end{equation}
		$F_{2}$ can be estimated as
		\begin{equation}\label{4.91}
			\begin{aligned}
				F_{2}\leq C\int_{\mathbb{R}_{+}}\left|n-\overline{n}\right|\left|n^{R}_{\xi\xi}\right|d\xi
				\leq \varepsilon\left\|(n-\overline{n})_{\xi}\right\|_{L^{2}}^{2}+C\varepsilon_{1}^{\frac{2}{3}}\left\|n^R_{\xi\xi}\right\|_{L^1}^{\frac{4}{3}}.
			\end{aligned}
		\end{equation}
		Combining the estimates \eqref{4.90} and \eqref{4.91}, we  derive that
		\begin{equation}\label{4.92}
			\begin{aligned}
				B_{10} &\leq \varepsilon \left\|(n-\overline{n})_{\xi}\right\|_{L^{2}}^{2}+C \varepsilon_{1}^{\frac{2}{3}}\Bigl(\delta_{R}^{\frac{1}{6}}(1+t)^{-\frac{7}{6}} \left(\ln \left(1+\delta_{BL} t\right)\right)^{\frac{4}{3}}+\frac{\delta_{BL}^{\frac{4}{3}} \delta_{R}^{\frac{4}{3}}}{\left(1+\delta_{BL} t\right)^{\frac{4}{3}}} \\
				&\quad+\delta_{BL}^{\frac{4}{3}} \delta_{S}^{\frac{4}{3}} e^{-C\delta_{S} t}e^{-C\delta_{S}\beta}+\frac{\delta_{BL}^{\frac{4}{3}} \delta_{S}^{\frac{4}{3}}}{\left(1+\delta_{BL} t\right)^{\frac{4}{3}}}+\delta_{R}^{\frac{4}{3}} \delta_{S}^{\frac{4}{3}} e^{-C\delta_{S} t}e^{-C\delta_{S}\beta}+\delta_{R}^{\frac{4}{3}} \delta_{S}^{\frac{4}{3}} e^{-C t}+\left\|n^R_{\xi\xi}\right\|_{L^1}^{\frac{4}{3}}\Bigr).
			\end{aligned}
		\end{equation}
		In addition, we have	
		\begin{align*}
			B_{11} &
			\leq C \|n-\overline{n}\|_{L^\infty}^2 \int_{\mathbb{R}_+} a_{\xi} |n-\overline{n}| d\xi \\
			&\leq C \|(n-\overline{n})_\xi\|_{L^2} \|n-\overline{n}\|_{L^2} \int_{\mathbb{R}_+} \frac{-n_\xi^S}{\sqrt{\delta_S}} |n-\overline{n}| d\xi \\
			&\leq C \|(n-\overline{n})_\xi\|_{L^2} \|n-\overline{n}\|_{L^2} \frac{1}{\sqrt{\delta_S}} \left(\int_{\mathbb{R}_+} |n_\xi^S|d\xi \right)^{\frac12} \left(\int_{\mathbb{R}_+} |n_\xi^S| |n-\overline{n}|^2 d\xi\right)^{\frac12} \\
			&\leq \varepsilon \|(n-\overline{n})_\xi\|_{L^2}^2 + C\varepsilon_1^2 G_6,
		\end{align*}
		\begin{align*}
			B_{12}
			&\leq C\int_{\mathbb{R}_+} a_\xi |n^{BL}-n_*|\left(\frac{n-\overline{n}}{\overline{n}}\right)^2 d\xi
			+ C\int_{\mathbb{R}_+} a_\xi |n^R-n^*|\left(\frac{n-\overline{n}}{\overline{n}}\right)^2 d\xi \\
			&\quad + C\int_{\mathbb{R}_+} a_\xi |q^{BL}-q_*|\left(\frac{n-\overline{n}}{\overline{n}}\right)^2 d\xi
			+ C\int_{\mathbb{R}_+} a_{\xi}|q^R-q^*|\left(\frac{n-\overline{n}}{\overline{n}}\right)^2 d\xi \\
			&=: E_{1}+E_{2}+E_{3}+E_{4}.
		\end{align*}
		For $E_1,...,E_4$, we	use Sobolev inequality and H\"older's inequality to get
		\begin{equation*}\label{4.77}
			\begin{aligned}
				E_{1} &\leq \frac{C}{\sqrt{\delta_{S}}}\left\||n^{S}_{\xi}|\left|n^{BL}-n_{*}\right|\right\|_{L^2}\left\|n-\overline{n}\right\|_{L^4}^2\\
				&\leq C\frac{1}{\sqrt{\delta_S}} \|n-\overline{n}\|_{L^\infty} \|n-\overline{n}\|_{L^2} \Big\|\big|n_\xi^S\big|\big|n^{BL}-n_*\big|\Big\|_{L^2} \\
				&\leq C\|n-\overline{n}\|_{L^2}^{6} \|(n-\overline{n})_\xi\|_{L^2}^2
				+ C\delta_S^{-\frac{2}{3}} \Big\|\big|n_\xi^S\big|\big|n^{BL}-n_*\big|\Big\|_{L^2}^{\frac43},\\
				E_{2} &\leq C\|n-\overline{n}\|_{L^2}^{6} \|(n-\overline{n})_\xi\|_{L^2}^2
				+ C\delta_S^{-\frac{2}{3}} \Big\|\big|n_\xi^S\big|\big|n^R-n^*\big|\Big\|_{L^2}^{\frac{4}{3}},\\
				E_{3} &\leq C\|n-\overline{n}\|_{L^2}^6 \|(n-\overline{n})_\xi\|_{L^2}^2
				+ C\delta_S^{-\frac{2}{3}} \Big\|\big|n_\xi^S\big|\big|q^{BL}-q_*\big|\Big\|_{L^2}^{\frac{4}{3}},
				\\
				E_{4} &\leq C\|n-\overline{n}\|_{L^2}^6 \|(n-\overline{n})_\xi\|_{L^2}^2
				+ C\delta_S^{-\frac{2}{3}} \Big\|\big|n_\xi^S\big|\big|q^R-q^*\big|\Big\|_{L^2}^{\frac{4}{3}}.
			\end{aligned}
		\end{equation*}
		For the interaction term $\|n_\xi^S\left(n^{BL}-n_*\right)\|_{L^2}^2$,  we have
		\begin{equation}\label{4.78}
			\begin{aligned}
				\int_{\mathbb{R}_+} |n_\xi^S|^2 |n^{BL}-n_*|^2 d\xi&= \left(\int_{0}^{\hat{b}t}+\int_{\hat{b}t}^{+\infty}\right)|n_\xi^S|^2|n^{BL}-n_*|^2 d\xi \\
				&\leq C \int_{0}^{\hat{b}t}\delta_S^4\delta_{BL}^2 e^{-C\delta_S|\xi-\left(s-\sigma \right) t-X(t)-\beta|}d\xi
				+C\int_{\hat{b}t}^{+\infty}|n_\xi^S|^2|n^{BL}-n_*|^2 d\xi \\
				&\leq C\delta_S^3\delta_{BL}^2 e^{-C\delta_S t}e^{-C\delta_{S}\beta}
				+\int_{\hat{b}t}^{+\infty}|n_\xi^S|^2|n^{BL}-n_*|^2 d\xi,
			\end{aligned}
		\end{equation}
		where $\hat{b}=\frac{s-\sigma}{2}$.
		The last term on the right-hand side  of \eqref{4.78} can be estimated as
		\begin{equation}\label{4.79}
			\begin{aligned}
				\int_{\hat{b}t}^{+\infty}|n_\xi^S|^2|n^{BL}-n_*|^2 d\xi
				&=-\int_{\hat{b}t}^{+\infty}|n_\xi^S|^2 \int_{\xi}^{+\infty}((n^{BL}-n_*)^2(z))_z\,dz d\xi \\[2mm]
				&\leq 2\left(\int_{-\infty}^{+\infty}|n_\xi^S|^2 d\xi\right)
				\left(\int_{\hat{b}t}^{+\infty}\big|(n^{BL})_z\big|\big|n^{BL}-n_*\big|\,dz\right) \\[2mm]
				&\leq \frac{C\delta_S^3\delta_{BL}^2}{(1+\delta_{BL}t)^2}.
			\end{aligned}
		\end{equation}
		Substituting \eqref{4.79} into \eqref{4.78} yields
		\begin{equation}\label{4.80}
			\int_{\mathbb{R}_+}|n_\xi^S|^2|n^{BL}-n_*|^2 d\xi
			\leq C \delta_S^3\delta_{BL}^2 e^{-C\delta_S t}e^{-C\delta_{S}\beta}
			+\frac{C\delta_S^3\delta_{BL}^2}{(1+\delta_{BL}t)^2}.
		\end{equation}
		By using \eqref{4.80}, we obtain
		\begin{equation*}\label{4.81}
			\begin{aligned}
				E_{1}
				\leq C\varepsilon_1^6 \|(n-\overline{n})_\xi\|_{L^2}^2
				+ C\delta_S^{\frac{4}{3}} \delta_{BL}^{\frac{4}{3}} e^{-C\delta_{S}t}e^{-C\delta_{S}\beta}
				+ C\delta_S^{\frac{4}{3}} \delta_{BL}^{\frac{4}{3}} \frac{1}{(1+\delta_{BL}t)^{\frac{4}{3}}}.
			\end{aligned}
		\end{equation*}
		In a similar way to $E_{1}$, the term $E_{3}$ can be estimated as
		\begin{equation*}\label{4.82}
			\begin{aligned}
				E_{3}
				&\leq C \varepsilon_1^6 \|(n-\overline{n})_\xi\|_{L^2}^2
				+ C\delta_S^{\frac{4}{3}}\delta_{BL}^{\frac{4}{3}} e^{-C\delta_{S}t}e^{-C\delta_{S}\beta}
				+C \delta_S^{\frac{4}{3}}\delta_{BL}^{\frac{4}{3}} \frac{1}{(1+\delta_{BL}t)^{\frac{4}{3}}}.
			\end{aligned}
		\end{equation*}
		Due to \begin{equation*}\label{4.83}
			\begin{aligned}
				&	\int_{\mathbb{R}_+} |n_\xi^S|^2 (n^R-n^*)^2 d\xi\\
				&\leq \delta_S^2\delta_R
				\left( \int_0^{-\sigma t} |n_\xi^S||n^R-n^*| d\xi
				+ \int_{-\sigma t}^{+\infty} |n_\xi^S||n^R-n^*| d\xi \right) \\
				&\leq C \delta_S^4\delta_R^2
				\int_0^{-\sigma t} e^{C\delta_S(\xi-(s-\sigma)t-X(t)-\beta)} d\xi
				+C \delta_S^4\delta_R^2
				\int_{-\sigma t}^{+\infty} e^{-C((\xi+\sigma t)+t)} d\xi \\
				&\leq C\delta_S^3 \delta_R^2  e^{-C\delta_S t}e^{-C\delta_S \beta}
				+C \delta_S^4\delta_R^2 e^{-Ct},
			\end{aligned}
		\end{equation*}
		for $E_{2}$ and $E_{4}$, we get
		\begin{equation*}\label{4.84}
			\begin{aligned}
				E_{2}&\leq C\varepsilon_1^6 \|(n-\overline{n})_\xi\|_{L^2}^2
				+ C\delta_S^{\frac{4}{3}}\delta_R^{\frac{4}{3}} e^{-C\delta_S t}e^{-C\delta_{S}\beta}
				+ C\delta_S^2 \delta_R^{\frac{4}{3}}  e^{-Ct},\\
				E_{4}&\leq C \varepsilon_{1}^6 \|(n-\overline{n})_\xi\|_{L^2}^2
				+ C\delta_S^{\frac{4}{3}}\delta_R^{\frac{4}{3}} e^{-C\delta_S t}e^{-C\delta_{S}\beta}
				+ C\delta_S^2 \delta_R^{\frac{4}{3}} e^{-Ct}.
			\end{aligned}
		\end{equation*}
		
		Collecting the estimates about $B_i(i=4,...,12)$, the proof of  Lemma \ref{la:4.7} is completed.
	\end{proof}
	\subsection{Proof of Lemma \ref{la:4.1}.}
	Now, we turn to prove Lemma \ref{la:4.1}. Combining  Lemmas  \ref{la:4.3}-\ref{la:4.7}, we have
	\begin{equation}\label{4.93}
		\begin{aligned}
			&\frac{d}{dt}\int_{\mathbb{R}_+} ab\eta(U|\overline{U})d\xi + G_2+G_3+G_4+G_5+G_6 + \frac{\delta_S}{2M}\left|\dot{X}\right|^2 + \frac14 D\\
			&\leq\varepsilon \frac{\delta_S}{2M}\left|\dot{X}\right|^2
			+ C \delta_S^{\frac12} G_{2} + \varepsilon D + C(\delta_0+\varepsilon_1+\varepsilon)\big(G_3+G_{4}+G_{5}+G_{6}\big)
			\\
			&\quad+ C\delta_S^{\frac{4}{3}} \left(\delta_{BL}^{\frac{4}{3}}+\delta_{R}^{\frac{4}{3}}\right) e^{-C\delta_{S}t}e^{-C\delta_{S}\beta}
			+ C\delta_{BL}^{\frac{4}{3}} \frac{\delta_S^{\frac{4}{3}}+\delta_R^{\frac{4}{3}}}{(1+\delta_{BL}t)^{\frac{4}{3}}}+C\delta_{R}^{\frac{4}{3}} \delta_{S}^{\frac{4}{3}} e^{-C t}\\
			&\quad+C \varepsilon_{1}^{\frac{2}{3}}\left(\delta_{R}^{\frac{1}{6}}(1+t)^{-\frac{7}{6}} \left(\ln \left(1+\delta_{BL} t\right)\right)^{\frac{4}{3}}+ \left\|n^R_{\xi\xi}\right\|_{L^1}^{\frac{4}{3}}\right)+ C(\varepsilon+\varepsilon_{1}) \|(n-\overline{n})_\xi\|_{L^2}^2 +\left|B^{bd}\right|.
		\end{aligned}
	\end{equation}
	Integrating \eqref{4.93}  with respect to $t$ and using
	\begin{equation*}\label{4.94}
		\int_{\mathbb{R}_{+}} \eta(U | \overline{U})\,d\xi \sim \|U-\overline{U}\|_{L^{2}}^{2},
	\end{equation*}	
	we obtain
	\begin{equation}\label{4.95}
		\begin{aligned}
			&\|U-\overline{U}\|_{L^{2}}^{2}+\int_{0}^{t}\big(\delta_{S}|\dot{X}|^{2}+G_2+G_3+G_4+G_5+G_6 \big)ds+\int_{0}^{t}\int_{\mathbb{R}_+}  (n-\overline{n})_\xi^2 d\xi ds\\
			&\leq C\|U(0,\cdot)-\overline{U}(0,\cdot)\|_{L^{2}}^{2}  +C\delta_{S}^{\frac{1}{3}}\left(\delta_{BL}^{\frac{1}{3}}+\delta_{R}^{\frac{4}{3}}\right) +	C\delta_{B L}^{\frac{1}{3}} \delta_{R}^{\frac{4}{3}}+C\delta_{S}^{\frac{1}{3}} e^{-C \delta_{S} \beta}\\
			&\quad+ C\varepsilon_{1}^{\frac{2}{3}}\delta_{R}^{\frac{1}{6}}+C \varepsilon_{1}^{\frac{2}{3}}\int_{0}^{t}\left\|n_{\xi \xi}^{R}\right\|_{L^{1}}^{\frac{4}{3}} d s+C\varepsilon_1^2\int_{0}^{t}\left\|\left(n-\overline{n}\right)_{\xi\xi}\right\|_{L^2}^2ds,
		\end{aligned}
	\end{equation}
	where we have used the fact that
	\begin{equation*}\label{5.24}
		\begin{aligned}
			&\int_{0}^{t}\int_{\mathbb{R}_+} abn \left| \left(\ln\frac{n}{\overline{n}}\right)_\xi \right|^2 d\xi ds\\
			&=\int_{0}^{t} \int_{\mathbb{R}_+} ab \frac{1}{n} (n-\overline{n})_\xi^2 d\xi ds
			+ \int_{0}^{t}\int_{\mathbb{R}_+} ab \frac{\overline{n}_\xi^2 (n-\overline{n})^2}{n\overline{n}^2} d\xi ds
			\\
			&\quad	-2\int_{0}^{t}\int_{\mathbb{R}_+} ab \frac{\overline{n}_\xi (n-\overline{n})(n-\overline{n})_\xi}{n\overline{n}} d\xi ds,
		\end{aligned}
	\end{equation*}
	and
	\begin{equation*}
		\begin{aligned}
			&	-\int_{0}^{t}\int_{\mathbb{R}_+} ab \frac{\overline{n}_\xi^2 (n-\overline{n})^2}{n\overline{n}^2} d\xi ds
			+2\int_{0}^{t}\int_{\mathbb{R}_+} ab \frac{\overline{n}_\xi (n-\overline{n})(n-\overline{n})_\xi}{n\overline{n}} d\xi ds\\
			&\le C\left(\delta_{B L}^2+\delta_{R}+\delta_{S}^2\right)\int_{0}^{t}(G_3+G_5+G_6)ds+\varepsilon\int_{0}^{t}\int_{\mathbb{R}_+}  (n-\overline{n})_\xi^2 d\xi ds.
		\end{aligned}
	\end{equation*}
	In addition,  from \eqref{1.62}, we have
	\begin{equation*}\label{4.97}
		\left\|n_{\xi \xi}^{R}\right\|_{L^{1}} \leq
		\begin{cases}
			C \delta_{R}, & \text{if } 1+t \leq \delta_{R}^{-1}, \\
			\dfrac{C}{1+t}, & \text{if } 1+t \geq \delta_{R}^{-1},
		\end{cases}
	\end{equation*}
	which gives
	\begin{equation}\label{4.98}
		\int_{0}^{t}\left\|n_{\xi \xi}^{R}\right\|_{L^{1}}^{\frac{4}{3}} d s \leq C \delta_{R}^{\frac{1}{3}}.
	\end{equation}
	Thus, by \eqref{4.95} and \eqref{4.98}, it holds that
	\begin{equation}\label{4.99}
		\begin{aligned}
			&\|U-\overline{U}\|_{L^{2}}^{2}+\int_{0}^{t}\big(\delta_{S}|\dot{X}|^{2}+G_2+G_3+G_4+G_5+G_6\big)ds+\int_{0}^{t}\int_{\mathbb{R}_+}  (n-\overline{n})_\xi^2 d\xi ds\\
			&\leq C\|U(0,\cdot)-\overline{U}(0,\cdot)\|_{L^{2}}^{2}  +C\delta_{S}^{\frac{1}{3}}\left(\delta_{BL}^{\frac{1}{3}}+\delta_{R}^{\frac{4}{3}}\right) +	C\delta_{B L}^{\frac{1}{3}} \delta_{R}^{\frac{4}{3}}\\
			&\quad +C\varepsilon_{1}^{\frac{2}{3}}\delta_{R}^{\frac{1}{6}}  +C\delta_{S}^{\frac{1}{3}} e^{-C \delta_{S} \beta}+C\varepsilon_1^2\int_{0}^{t}\left\|\left(n-\overline{n}\right)_{\xi\xi}\right\|_{L^2}^2ds.
		\end{aligned}
	\end{equation}
	Then we  complete the proof of Lemma \ref{la:4.1}.
	\section{Estimate for $\|U-\overline{U}\|_{H^1}$}
	In this section, we present the $H^1$ estimate for the perturbation $U-\overline{U}$. We first derive the estimates for the wave interactions  $S_1$ in \eqref{4.9}.

	\begin{lemma}\label{la:5.1}
		Let $S_{1}:=\sum_{i=1}^{6}P_{i} $, where $P_1,...,P_6$ are defined as
		\begin{equation}\label{5.1}
			\begin{aligned}
				P_1&:=-n_{\xi}^{BL}(q^R - q_*)-q_{\xi}^{BL}(n^R - n_*),&P_2&:=-q_{\xi}^R(n^{BL}-n_*)-n_{\xi}^{R}(q^{BL}-q_*),\\
				P_3&:=-n_{\xi}^{BL}(q^S - q^*)-q_{\xi}^{BL}(n^{S}-n^*),&P_4&:=-q_{\xi}^S(n^{BL}-n_*)-n_{\xi}^{S}(q^{BL}-q_*),\\
				P_5&:=-q_{\xi}^S(n^{R}-n^*)-n_{\xi}^{S}(q^{R}-q^*),&P_6&:=-n_{\xi}^{R}(q^S - q^*)-q_{\xi}^{R}(n^{S}-n^*).
			\end{aligned}
		\end{equation} Then, it holds that
		\begin{equation}\label{5.2}
			\begin{aligned}
				\int_{\mathbb{R}_+} S_{1}^2 \,d\xi\leq & C \frac{\delta_R^{\frac{2}{3}} \delta_{BL}^{\frac{5}{3}}}{(1+t)^{\frac{4}{3}}}+C\frac{\delta_{BL}}{(1+t)^2}+ C\delta_{BL}^2 \delta_S^2 e^{-C\delta_S t}e^{-C\delta_S \beta} + \frac{C \delta_S^2 \delta_{BL}^2}{(1+\delta_{BL}t)^2}\\
				&+ C\delta_R^2\delta_S e^{-C\delta_S t} e^{-C\delta_S \beta} + C\delta_R^2\delta_S^2 e^{-Ct}.
			\end{aligned}
		\end{equation}
	\end{lemma}
	The proof of Lemma \ref{la:5.1} is shown in Appendix \ref{ad}.
	
	Then we compute  the $H^1$ estimate for $U-\overline{U}$.	
	By \eqref{1.9} and \eqref{4.8}, we get
	\begin{equation}\label{5.11}
		\left\{\begin{aligned}
			&(q-\overline{q})_t - \sigma(q - \overline{ q})_{\xi} - ( n - \overline n)_{\xi} = \dot{X}(t)\,q_{\xi}^S ,\\
			&(n-\overline n)_t - \sigma( n - \overline n)_{\xi} - ( n q - \overline n \, \overline q)_{\xi} =\dot{X}(t)\,n_{\xi}^S + ( n - \overline n)_{\xi\xi} - S .
		\end{aligned}\right.
	\end{equation}
	\begin{lemma}\label{la:5.2}
		Under the assumptions of Proposition \ref{pr:3.2}, we obtain		
		\begin{equation}\label{5.12}
			\begin{aligned}
				& \frac{d}{dt}\int_{\mathbb{R}_+}\left( \frac{(n-\overline{n})_{\xi}^2}{\overline{n}} + (q-\overline{q})_{\xi}^2\right) d\xi + \int_{\mathbb{R}_+}\frac{(n-\overline{n})_{\xi\xi}^2}{\overline{n}}d\xi+\left(q-\overline{q}\right)_{\xi}^2\Big|_{\xi=0}\\
				&\le \varepsilon\delta_{S}|\dot{X}|^2 + C\big(\delta_S^2+\varepsilon+C+\delta_{BL}^2+\delta_{R}\big)\int_{\mathbb{R}_+}(n-\overline{n})_{\xi}^2 d\xi \\
				&\quad + C\big(\delta_S^2+\delta_{R}+\delta_{BL}^2+\varepsilon\big)\int_{\mathbb{R}_+}(n-\overline{n})_{\xi\xi}^2 d\xi + C\big(\delta_{BL}^2+\delta_{R}+\delta_S^2+\varepsilon_1^2\big)\int_{\mathbb{R}_+}(q-\overline{q})_{\xi}^2 d\xi \\
				&\quad + C\big(\delta_{BL}^2+\delta_R+\delta_S^2\big)\int_{\mathbb{R}_+}\big(|n_{\xi}^{BL}|+|n_{\xi}^R|+|n_{\xi}^S|\big)(n-\overline{n})^2 d\xi
				\\&\quad+ C\big(\delta_{BL}^2+\delta_R+\delta_S^2\big)\int_{\mathbb{R}_+}\big(|n_{\xi}^{BL}|+|n_{\xi}^R|\big)(q-\overline{q})^2 d\xi+C\left(n-\overline{n}\right)_{\xi}^2\Big|_{\xi=0} \\
				&\quad + C\big(\delta_{BL}^2+\delta_R+\delta_S^2\big)\delta_S^{\frac12}G_2 + C\delta_S^4 e^{-C\delta_S t}e^{-C\delta_S \beta} + C\int_{\mathbb{R}_+}S^2 d\xi.
			\end{aligned}
		\end{equation}
	\end{lemma}
	\begin{proof}
		Multiplying $\eqref{5.11}_1$ by $-\left(q-\overline{ q}\right)_{\xi\xi}$, then integrating the result with respect to  $\xi$ over the interval $[0,+\infty)$, we obtain
		\begin{equation}\label{5.13}
			\begin{aligned}
				\frac12\frac{d}{dt}\int_{\mathbb{R}_+}(q-\overline{q})_{\xi}^2 d\xi
				&=	- \dot{X}(t)\int_{\mathbb{R}_+} q_{\xi}^S (q-\overline{q})_{\xi\xi} d\xi
				+\int_{\mathbb{R}_+}(n-\overline{n})_{\xi\xi}(q-\overline{q})_{\xi }d\xi
				+\frac{\sigma}{2}(q-\overline{q})_{\xi}^2\Big|_{\xi=0} \\
				&\quad +(n-\overline{n})_{\xi} (q-\overline{q})_{\xi}\Big|_{\xi=0}- (q-\overline{q})_t (q-\overline{q})_{\xi}\Big|_{\xi=0}
				. 			\end{aligned}
		\end{equation}
		Multiplying  $\eqref{5.11}_2$ by $-\frac{\left(n-\overline{n}\right)_{\xi\xi}}{\overline{n}}$, then taking the integral with respect to  $\xi$  over  the interval $ [0,+\infty)$, we have
		\begin{align}\label{5.14}
			& \frac12\frac{d}{dt}\int_{\mathbb{R}_+}\frac{(n-\overline{n})_{\xi}^2}{\overline{n}}d\xi
			+\int_{\mathbb{R}_+}\frac{(n-\overline{n})_{\xi\xi}^2}{\overline{n}}d\xi \notag \\
			&=\dot{X}(t)\left(
			\frac12\int_{\mathbb{R}_+}(n-\overline{n})_{\xi}^2\frac{n_{\xi}^S}{\overline{n}^2}d\xi
			+\int_{\mathbb{R}_+}\frac{n_{\xi}^S\overline{n}_{\xi}}{\overline{n}^2}(n-\overline{n})_{\xi} d\xi
			-\int_{\mathbb{R}_+}n_{\xi}^S\frac{(n-\overline{n})_{\xi\xi}}{\overline{n}}d\xi
			\right) \notag\\
			&\quad+\int_{\mathbb{R}_+}\left(
			\frac{-\sigma n_{\xi}^R}{2\overline{n}^2}-\frac{(n^R q^R)_{\xi}}{2\overline{n}^2}
			+\frac{(s-\sigma)n_{\xi}^S}{2\overline{n}^2}
			+\sigma\frac{\overline{n}_{\xi}}{2\overline{n}^2}+\frac{\overline{n}_{\xi}}{\overline{n}^2}q
			\right)(n-\overline{n})_{\xi}^2d\xi \notag\\
			&\quad+\int_{\mathbb{R}_+}\frac{\overline{n}_{\xi}}{\overline{n}^2}(n-\overline{n})_{\xi\xi}(n-\overline{n})_{\xi} d\xi
			-\int_{\mathbb{R}_+}q(n-\overline{n})_{\xi}\frac{(n-\overline{n})_{\xi\xi}}{\overline{n}}d\xi +\int_{\mathbb{R}_+}(n-\overline{n})(n-\overline{n})_{\xi} q_{\xi}\frac{\overline{n}_{\xi}}{\overline{n}^2}d\xi
			\\	&\quad+\int_{\mathbb{R}_+}(q-\overline{q})\frac{\overline{n}^2_{\xi}}{\overline{n}^2}(n-\overline{n})_{\xi} d\xi
			+\int_{\mathbb{R}_+}(q-\overline{q})_{\xi}\frac{\overline{n}_{\xi}}{\overline{n}}(n-\overline{n})_{\xi}d\xi\notag\\
			&\quad-\int_{\mathbb{R}_+}(n-\overline{n})q_{\xi}\frac{(n-\overline{n})_{\xi\xi}}{\overline{n}}d\xi
			-\int_{\mathbb{R}_+}\frac{\overline{n}_{\xi}}{\overline{n}}(q-\overline{q})(n-\overline{n})_{\xi\xi}d\xi+ \int_{\mathbb{R}_+}S\frac{(n-\overline{n})_{\xi\xi}}{\overline{n}}d\xi
			\notag\\
			&\quad-\int_{\mathbb{R}_+}\frac{\overline{n}_{\xi}}{\overline{n}^2}(n-\overline{n})_{\xi} S d\xi
			-\int_{\mathbb{R}_+}(q-\overline{q})_{\xi}(n-\overline{n})_{\xi\xi}d\xi\notag\\
			&\quad
			+\frac{\sigma}{2}\frac{(n-\overline{n})_{\xi}^2}{\overline{n}}\bigg|_{\xi=0}
			-(n-\overline{n})_t\frac{(n-\overline{n})_{\xi}}{\overline{n}}\bigg|_{\xi=0}\notag.
		\end{align}
		Adding \eqref{5.13} and \eqref{5.14} gives
		\begin{equation}\label{5.15}
			\begin{aligned}
				&\frac12\frac{d}{dt}\int_{\mathbb{R}_+}\frac{(n-\overline{n})_\xi^2}{\overline{n}}d\xi
				+\frac12\frac{d}{dt}\int_{\mathbb{R}_+}(q-\overline{q})_\xi^2 d\xi
				+\int_{\mathbb{R}_+}\frac{(n-\overline{n})^2_{\xi\xi}}{\overline{n}}d\xi\\
				&=\dot{X}(t)\big(\mathcal{Z}_1+\mathcal{Z}_2+\mathcal{Z}_3+\mathcal{Z}_{4}\big)
				+\sum_{i=5}^{15}\mathcal{Z}_i,
			\end{aligned}
		\end{equation}
		where $\mathcal{Z}_1,...,\mathcal{Z}_{15}$ are
		\begin{align*}\label{5.16}
			&\mathcal{Z}_1:=\frac12\int_{\mathbb{R}_+}(n-\overline{n})_{\xi}^2\frac{n_{\xi}^S}{\overline{n}^2}d\xi ,\qquad\qquad\mathcal{Z}_2:=\int_{\mathbb{R}_+}\frac{n_{\xi}^S\overline{n}_{\xi}}{\overline{n}^2}(n-\overline{n})_{\xi} d\xi,&\\
			&\mathcal{Z}_3:=-\int_{\mathbb{R}_+}n_{\xi}^S\frac{(n-\overline{n})_{\xi\xi}}{\overline{n}}d\xi,\qquad\quad	\mathcal{Z}_{4}:=-\int_{\mathbb{R}_+} q_{\xi}^S (q-\overline{q})_{\xi\xi} d\xi,&
			\\&\mathcal{Z}_5:=\int_{\mathbb{R}_+}\left(
			\frac{-\sigma n_{\xi}^R}{2\overline{n}^2}-\frac{(n^R q^R)_{\xi}}{2\overline{n}^2}
			+\frac{(s-\sigma)n_{\xi}^S}{2\overline{n}^2}
			+\sigma\frac{\overline{n}_{\xi}}{2\overline{n}^2}+\frac{\overline{n}_{\xi}}{\overline{n}^2}q
			\right)(n-\overline{n})_{\xi}^2d\xi,\\
			&\mathcal{Z}_6:=\int_{\mathbb{R}_+}\frac{\overline{n}_{\xi}}{\overline{n}^2}(n-\overline{n})_{\xi\xi}(n-\overline{n})_{\xi} d\xi,\qquad\mathcal{Z}_7:=	-\int_{\mathbb{R}_+}q(n-\overline{n})_{\xi}\frac{(n-\overline{n})_{\xi\xi}}{\overline{n}}d\xi,\\
			&\mathcal{Z}_8:=\int_{\mathbb{R}_+}(n-\overline{n})(n-\overline{n})_{\xi} q_{\xi}\frac{\overline{n}_{\xi}}{\overline{n}^2}d\xi,\qquad\mathcal{Z}_9:=\int_{\mathbb{R}_+}(q-\overline{q})\frac{\overline{n}^2_{\xi}}{\overline{n}^2}(n-\overline{n})_{\xi} d\xi,\\
			&\mathcal{Z}_{10}:=\int_{\mathbb{R}_+}(q-\overline{q})_{\xi}\frac{\overline{n}_{\xi}}{\overline{n}}(n-\overline{n})_{\xi}d\xi,\qquad\mathcal{Z}_{11}:=-\int_{\mathbb{R}_+}(n-\overline{n})q_{\xi}\frac{(n-\overline{n})_{\xi\xi}}{\overline{n}}d\xi,\\
			&\mathcal{Z}_{12}:=-\int_{\mathbb{R}_+}\frac{\overline{n}_{\xi}}{\overline{n}}(q-\overline{q})(n-\overline{n})_{\xi\xi}d\xi,\qquad\mathcal{Z}_{13}:=\int_{\mathbb{R}_+}S\frac{(n-\overline{n})_{\xi\xi}}{\overline{n}}d\xi,\\
			&\mathcal{Z}_{14}:=-\int_{\mathbb{R}_+}\frac{\overline{n}_{\xi}}{\overline{n}^2}(n-\overline{n})_{\xi} S d\xi,\\
			&\mathcal{Z}_{15}:=\frac{\sigma}{2}\frac{(n-\overline{n})_{\xi}^2}{\overline{n}}\bigg|_{\xi=0}-(n-\overline{n})_t\frac{(n-\overline{n})_{\xi}}{\overline{n}}\bigg|_{\xi=0} +(n-\overline{n})_{\xi} (q-\overline{q})_{\xi}\Big|_{\xi=0} \\
			&\quad\qquad+\frac{\sigma}{2}(q-\overline{q})_{\xi}^2\Big|_{\xi=0} -(q-\overline{q})_t (q-\overline{q})_{\xi}\Big|_{\xi=0} .
		\end{align*}
		Next, we  estimate the terms on the right-hand side of $\eqref{5.15}$ as follows.
		\begin{align*}
			\dot{X}(t)\mathcal{Z}_1
			&\leq \varepsilon \delta_{S}\big|\dot{X}(t)\big|^2 + C\frac{1}{\delta_S}\left(\int_{\mathbb{R}_+}(n-\overline{n})_\xi^2\frac{n_\xi^S}{\overline{n}^2}d\xi\right)^2 \\
			&\leq \varepsilon \delta_{S}\big|\dot{X}(t)\big|^2 + C\delta_S^3\varepsilon_1^2 \int_{\mathbb{R}_+}(n-\overline{n})_\xi^2 d\xi, \\
			\dot{X}(t)\mathcal{Z}_2
			&\leq \varepsilon \delta_{S}\big|\dot{X}(t)\big|^2 + C\frac{1}{\delta_S}\left(\int_{\mathbb{R}_+}\frac{n_\xi^S\overline{n}_\xi}{\overline{n}^2}(n-\overline{n})_\xi d\xi\right)^2 \\
			&\leq \varepsilon \delta_{S}|\dot{X}|^2 + C\delta_S^2(\delta_{BL}^2+\delta_R+\delta_S^2)^2\int_{\mathbb{R}_+}(n-\overline{n})_\xi^2 d\xi \\
			&\leq \varepsilon \delta_{S}|\dot{X}|^2 + C\delta_S^2\int_{\mathbb{R}_+}(n-\overline{n})_\xi^2 d\xi,\\
			\dot{X}(t)\mathcal{Z}_3
			&\leq \varepsilon \delta_{S}|\dot{X}|^2 + C\frac{1}{\delta_S}\left(\int_{\mathbb{R}_+} \left|n_\xi^S (n-\overline{n})_{\xi\xi}\right| d\xi\right)^2 \\
			&\leq \varepsilon \delta_{S}|\dot{X}|^2 + C\delta_S^2 \int_{\mathbb{R}_+}(n-\overline{n})_{\xi\xi}^2 d\xi,\\
			\dot{X}(t)\mathcal{Z}_{4}
			&= \dot{X}(t)q_\xi^S (q-\overline{q})_{\xi}\Big|_{\xi=0}
			+\dot{X}(t)\int_{\mathbb{R}_+} q_{\xi\xi}^S (q-\overline{q})_{\xi} d\xi \\
			&\leq \varepsilon\delta_{S}\big|\dot{X}(t)\big|^2
			+C\delta_S^3 (q-\overline{q})_{\xi}^2\Big|_{\xi=0}
			+C\delta_S^4\int_{\mathbb{R}_+}(q-\overline{q})_\xi^2 d\xi,\\
			\mathcal{Z}_5
			&\leq C\int_{\mathbb{R}_+}\big|n_{\xi}^R+n_{\xi}^S+n_{\xi}^{BL}\big|(n-\overline{n})_{\xi}^2 d\xi \\
			&\leq C\big(\delta_R+\delta_S^2+\delta_{BL}^2\big)\int_{\mathbb{R}_+}(n-\overline{n})_{\xi}^2 d\xi, \\
			\mathcal{Z}_6
			&\leq \varepsilon\int_{\mathbb{R}_+}(n-\overline{n})_{\xi}^2 d\xi
			+C\int_{\mathbb{R}_+}\overline{n}_{\xi}^2(n-\overline{n})_{\xi\xi}^2 d\xi \\
			&\leq \varepsilon\int_{\mathbb{R}_+}(n-\overline{n})_{\xi}^2 d\xi
			+C\big(\delta_{BL}^2+\delta_R+\delta_S^2\big)^2\int_{\mathbb{R}_+}(n-\overline{n})_{\xi\xi}^2 d\xi, \\
			\mathcal{Z}_7
			&\leq C\int_{\mathbb{R}_+}(n-\overline{n})_{\xi}^2 d\xi
			+\varepsilon\int_{\mathbb{R}_+}(n-\overline{n})_{\xi\xi}^2 d\xi, \\
			\mathcal{Z}_8
			&= \int_{\mathbb{R}_+}(n-\overline{n})(n-\overline{n})_{\xi}(q-\overline{q})_{\xi}\frac{\overline{n}_{\xi}}{\overline{n}^2}d\xi
			+\int_{\mathbb{R}_+}(n-\overline{n})(n-\overline{n})_{\xi}\overline{q}_{\xi}\frac{\overline{n}_{\xi}}{\overline{n}^2}d\xi\\
			&\leq \varepsilon\int_{\mathbb{R}_+}(n-\overline{n})_{\xi}^2 d\xi
			+C \varepsilon_{1}^2\big(\delta_{BL}^2+\delta_R+\delta_S^2\big)^2\int_{\mathbb{R}_+}(q-\overline{q})_{\xi}^2 d\xi \\
			&\quad + C\big(\delta_{BL}^2+\delta_R+\delta_S^2\big)^3\int_{\mathbb{R}_+}\Big(\big|n_{\xi}^{BL}\big|+\big|n_{\xi}^R\big|+\big|n_{\xi}^S\big|\Big)(n-\overline{n})^2 d\xi,\\
			\mathcal{Z}_9 &\leq \varepsilon\int_{\mathbb{R}_+}(n-\overline{n})_{\xi}^2 d\xi + C\int_{\mathbb{R}_+}\overline{n}_{\xi}^4(q-\overline{q})^2 d\xi\\
			&\leq \varepsilon\int_{\mathbb{R}_+}(n-\overline{n})_{\xi}^2 d\xi
			+C\big(\delta_S^2+\delta_{BL}^2+\delta_R\big)^3\int_{\mathbb{R}_+}\big(\big|n_{\xi}^{BL}\big|\big|q-\overline{q}\big|^2+\big|n_{\xi}^R\big|\big(q-\overline{q}\big)^2\big)d\xi \\
			&\quad +C\sqrt{\delta_S}\big(\delta_S^2+\delta_{BL}^2+\delta_R\big)^3\int_{\mathbb{R}_+}a_{\xi}\big(q-\overline{q}+\varphi(n)\big)^2 d\xi \\
			&\quad +C\sqrt{\delta_S}\big(\delta_S^2+\delta_{BL}^2+\delta_R\big)^3\int_{\mathbb{R}_+}a_{\xi}\varphi(n)^2 d\xi
			\\	
			&\leq \varepsilon\int_{\mathbb{R}_+}(n-\overline{n})_{\xi}^2 d\xi
			+C\big(\delta_S^2+\delta_{BL}^2+\delta_R\big)\int_{\mathbb{R}_+}\big(\big|n_{\xi}^{BL}\big|+\big|n_{\xi}^R\big|\big)(q-\overline{q})^2 d\xi \\
			&\quad +C\sqrt{\delta_S}\big(\delta_S^2+\delta_{BL}^2+\delta_R\big)\int_{\mathbb{R}_+}a_{\xi}\big(q-\overline{q}+\varphi(n)\big)^2 d\xi\\
			&\quad+C\big(\delta_S^2+\delta_{BL}^2+\delta_R\big)\int_{\mathbb{R}_+}\big|n_{\xi}^S\big|(n-\overline{n})^2 d\xi,\\	
			\mathcal{Z}_{10} &\leq \varepsilon\int_{\mathbb{R}_+}(n-\overline{n})_{\xi}^2 d\xi + C\int_{\mathbb{R}_+}\overline{n}_{\xi}^2(q-\overline{q})_{\xi}^2 d\xi \\
			&\leq \varepsilon\int_{\mathbb{R}_+}(n-\overline{n})_{\xi}^2 d\xi + C\int_{\mathbb{R}_+}\big(\delta_{BL}^2+\delta_R+\delta_S^2\big)^2(q-\overline{q})_{\xi}^2 d\xi,\\
			\mathcal{Z}_{11} &=- \int_{\mathbb{R}_+} (n-\overline{n})(q-\overline{q})_{\xi} \frac{(n-\overline{n})_{\xi\xi}}{\overline{n}} d\xi - \int_{\mathbb{R}_+} (n-\overline{n})\overline{q}_{\xi} \frac{(n-\overline{n})_{\xi\xi
			}}{\overline{n}} d\xi \\
			&\leq \varepsilon\int_{\mathbb{R}_+} (n-\overline{n})_{\xi\xi}^2 d\xi + C\varepsilon_1^2\int_{\mathbb{R}_+} (q-\overline{q})_{\xi}^2 d\xi\\&\quad + C\big(\delta_{BL}^2+\delta_R+\delta_S^2\big)\int_{\mathbb{R}_+}\big(\big|n_{\xi}^{BL}\big|+\big|n_{\xi}^R\big|+\big|n_{\xi}^S\big|\big)(n-\overline{n})^2 d\xi,\\	
			\mathcal{Z}_{12} &\leq \varepsilon\int_{\mathbb{R}_+}(n-\overline{n})_{\xi\xi}^2 d\xi + C\int_{\mathbb{R}_+}\overline{n}_{\xi}^2(q-\overline{q})^2 d\xi \\
			&\leq \varepsilon\int_{\mathbb{R}_+}(n-\overline{n})_{\xi\xi}^2 d\xi + C\big(\delta_{BL}^2+\delta_R+\delta_S^2\big)\int_{\mathbb{R}_+}\big(\big|n_{\xi}^{BL}\big|+\big|n_{\xi}^R\big|\big)(q-\overline{q})^2 d\xi \\
			&\quad + C\big(\delta_{BL}^2+\delta_R+\delta_S^2\big)\int_{\mathbb{R}_+}\big|n_{\xi}^S\big|\big|q-\overline{q}\big|^2 d\xi\\
			&\leq \varepsilon\int_{\mathbb{R}_+}(n-\overline{n})_{\xi\xi}^2 d\xi + C\big(\delta_{BL}^2+\delta_R+\delta_S^2\big)\int_{\mathbb{R}_+}\big(\big|n_{\xi}^{BL}\big|+\big|n_{\xi}^R\big|\big)(q-\overline{q})^2 d\xi \\
			&\quad + C\big(\delta_{BL}^2+\delta_R+\delta_S^2\big)\int_{\mathbb{R}_+}\sqrt{\delta_S}\,a_{\xi}\big(q-\overline{q}+\varphi(n)\big)^2 d\xi \\
			&\quad + C\big(\delta_{BL}^2+\delta_R+\delta_S^2\big)\int_{\mathbb{R}_+}\big|n_{\xi}^S\big|(n-\overline{n})^2 d\xi,\\
			\mathcal{Z}_{13} &\leq \varepsilon\int_{\mathbb{R}_+}(n-\overline{n})_{\xi\xi}^2 d\xi + C\int_{\mathbb{R}_+} S^2 d\xi, \\
			\mathcal{Z}_{14} &\leq \varepsilon\int_{\mathbb{R}_+}(n-\overline{n})_{\xi}^2 d\xi + C\big(\delta_{BL}^2+\delta_R+\delta_S^2\big)^2\int_{\mathbb{R}_+} S^2 d\xi,\\
			\mathcal{Z}_{15} &\leq C\left(n-\overline{n}\right)_{\xi}^2\Big|_{\xi=0}+\left(\frac{\sigma}{2}+C\varepsilon\right)\left(q-\overline{q}\right)_{\xi}^2\Big|_{\xi=0}+C\delta_{S}^4e^{-C\delta_{S}t}e^{-C\delta_{S}\beta}.
		\end{align*}
		Noticing  $\sigma<0$ and $ \frac{\sigma}{2}+C\varepsilon+C\delta_{S}^3<\frac{\sigma}{4}<0$ for small $\varepsilon$,  $\delta_{S}$, we  observe  $\left(\frac{\sigma}{2}+C\varepsilon+C\delta_{S}^3\right)\left(q-\overline{q}\right)_{\xi}^2|_{\xi=0}$ is a good term in the right-hand side of $\dot{X}(t)\mathcal{Z}_{4}$ and $	\mathcal{Z}_{15}$. The proof of  Lemma \ref{la:5.2} is completed.	
	\end{proof}
	In what follows, we  estimate  $\int_{\mathbb{R}_+}\left(q-\overline{ q}\right)_{\xi}^2d\xi$.
	\begin{lemma}\label{la:5.3}
		Under the assumptions of Proposition \ref{pr:3.2}, we have
		\begin{equation}
			\begin{aligned}\label{5.20}
				& \int_{\mathbb{R}_+}\overline{n}(q-\overline{q})_{\xi}^2 d\xi- \frac{d}{dt}\int_{\mathbb{R}_+}(n-\overline{n})(q-\overline{q})_{\xi} d\xi\\
				&\leq
				C\int_{\mathbb{R}_+}(n-\overline{n})_{\xi}^2 d\xi+ C(\delta_{R}+\delta_{B L}^2+\varepsilon_1+\varepsilon+\delta_S^2)\int_{\mathbb{R}_+}(q-\overline{q})_{\xi}^2 d\xi\\
				&\quad+ C\big(\delta_S^2+\varepsilon+C+\delta_{BL}^2+\delta_{R}\big)\int_{\mathbb{R}_+}(n-\overline{n})_{\xi}^2 d\xi+C\big(\delta_S^2+\delta_{R}+\delta_{BL}^2+\varepsilon\big)\int_{\mathbb{R}_+}(n-\overline{n})_{\xi\xi}^2 d\xi \\
				&\quad + C(\delta_{BL}^2+\delta_R+\delta_S^2)\int_{\mathbb{R}_+}\big(\big|n_{\xi}^{BL}\big|+\big|n_{\xi}^R\big|+\big|n_{\xi}^S\big|\big)(n-\overline{n})^2 d\xi
				\\
				&\quad + C(\delta_{BL}^2+\delta_R+\delta_S^2)\int_{\mathbb{R}_+}\big(\big|n_{\xi}^{BL}\big|+\big|n_{\xi}^R\big|\big)(q-\overline{q})^2 d\xi \\
				&\quad + \varepsilon\delta_{S}|\dot{X}|^2
				+ C(\delta_{BL}^2+\delta_R+\delta_S^2)\delta_S^{\frac12}G_2
				+\varepsilon\delta_S^2 e^{-C\delta_{S} t}e^{-C\delta_{S}\beta}
				+ C\int_{\mathbb{R}_+}S^2 d\xi\\
				&	\quad+C\left(n-\overline{n}\right)_{\xi}^2\Big|_{\xi=0}+\varepsilon\left(q-\overline{q}\right)_{\xi}^2\Big|_{\xi=0}+C\delta_S^4 e^{-C\delta_{S} t}e^{-C\delta_{S}\beta}.
			\end{aligned}
		\end{equation}
	\end{lemma}
	\begin{proof}
		Multiplying $\eqref{5.11}_2$ by $-\left(q-\overline{ q}\right)_{\xi}$, then taking the integral with respect to $\xi$  over  the interval $ [0,+\infty)$ yields
		\begin{equation}\label{5.21}
			\begin{aligned}
				&\int_{\mathbb{R}_+}\overline{n}(q-\overline{q})_{\xi}^2 d\xi - \frac{d}{dt}\int_{\mathbb{R}_+}(n-\overline{n})(q-\overline{q})_{\xi} d\xi
				\\
				&= \underbrace{-\int_{\mathbb{R}_+}(n-\overline{n})(q-\overline{q})_{t\xi} d\xi}_{K_1}
				\underbrace{-\sigma\int_{\mathbb{R}_+}(n-\overline{n})_{\xi}(q-\overline{q})_{\xi} d\xi}_{K_2}  \underbrace{-\int_{\mathbb{R}_+}(n-\overline{n})_{\xi} q(q-\overline{q})_{\xi} d\xi}_{K_3}\\
				&\quad
				\underbrace{-\int_{\mathbb{R}_+}(n-\overline{n}) q_{\xi} (q-\overline{q})_{\xi} d\xi}_{K_4}  \underbrace{-\int_{\mathbb{R}_+}\overline{n}_{\xi} (q-\overline{q})(q-\overline{q})_{\xi} d\xi}_{K_5}
				\underbrace{-\dot{X}(t)\int_{\mathbb{R}_+}n_{\xi}^S (q-\overline{q})_{\xi} d\xi}_{K_6} \\
				&\quad\underbrace{-\int_{\mathbb{R}_+}\left(n-\overline{n}\right)_{\xi\xi}\left(q-\overline{ q}\right)_{\xi}d\xi}_{K_7} + \underbrace{\int_{\mathbb{R}_+}S(q-\overline{q})_{\xi} d\xi}_{K_8}.
			\end{aligned}
		\end{equation}
		Using Young's inequality and $(q-\overline{q})_{t\xi} = \sigma (q-\overline{q})_{\xi\xi} + (n-\overline{n})_{\xi\xi} + \dot{X}(t) q_{\xi\xi}^S$, we have
		\begin{equation*}\label{5.22}
			\begin{aligned}
				K_1 &= -\int_{\mathbb{R}_+}\sigma (n-\overline{n})(q-\overline{q})_{\xi\xi} d\xi - \int_{\mathbb{R}_+}(n-\overline{n})(n-\overline{n})_{\xi\xi} d\xi - \dot{X}(t)\int_{\mathbb{R}_+}(n-\overline{n}) q_{\xi\xi}^S d\xi \\
				&\leq \int_{\mathbb{R}_+}\varepsilon (q-\overline{q})_{\xi}^2 d\xi + C\int_{\mathbb{R}_+}(n-\overline{n})_{\xi}^2 d\xi +  \varepsilon\delta_S^2 e^{-C\delta_{S} t}e^{-C\delta_{S}\beta}
				\\
				&	\quad+C\left(n-\overline{n}\right)_{\xi}^2\Big|_{\xi=0}+\varepsilon\left(q-\overline{q}\right)_{\xi}^2\Big|_{\xi=0}+ \varepsilon\delta_{S}|\dot{X}(t)|^2 + \frac{C}{\delta_S}\Big(\int_{\mathbb{R}_+} q_{\xi\xi}^S(n-\overline{n}) d\xi\Big)^2 \\	
				&\leq \varepsilon\int_{\mathbb{R}_+}(q-\overline{q})_{\xi}^2 d\xi + C\int_{\mathbb{R}_+}(n-\overline{n})_{\xi}^2 d\xi + \varepsilon\delta_S^2 e^{-C\delta_{S} t}e^{-C\delta_{S}\beta}
				\\
				&	\quad+C\left(n-\overline{n}\right)_{\xi}^2\Big|_{\xi=0}+\varepsilon\left(q-\overline{q}\right)_{\xi}^2\Big|_{\xi=0} + \varepsilon\delta_{S}|\dot{X}(t)|^2 + C\delta_S^2\int_{\mathbb{R}_+}|n_{\xi}^S|(n-\overline{n})^2 d\xi .
			\end{aligned}
		\end{equation*}
		The remaining terms in the right-hand side of \eqref{5.21} are estimated as follows:
		\begin{align*}\label{5.23}
			K_2 &\leq \varepsilon\int_{\mathbb{R}_+}(q-\overline{q})_{\xi}^2 d\xi + C\int_{\mathbb{R}_+}(n-\overline{n})_{\xi}^2 d\xi, \\
			K_3 &\leq \varepsilon\int_{\mathbb{R}_+}(q-\overline{q})_{\xi}^2 d\xi + C\int_{\mathbb{R}_+}(n-\overline{n})_{\xi}^2 d\xi,\\
			K_4 &= -\int_{\mathbb{R}_+}(n-\overline{n})(q-\overline{q})_{\xi}^2d\xi -\int_{\mathbb{R}_+}(n-\overline{n})\overline{q}_{\xi}(q-\overline{q})_{\xi} d\xi \\
			&\leq C(\varepsilon_1+\varepsilon)\int_{\mathbb{R}_+}(q-\overline{q})_{\xi}^2 d\xi
			+ C\big(\delta_{BL}^2+\delta_R+\delta_S^2\big)\int_{\mathbb{R}_+}\big(|n_{\xi}^{BL}|+|n_{\xi}^R|+|n_{\xi}^S|\big)(n-\overline{n})^2 d\xi,\\
			K_5 &\leq \varepsilon\int_{\mathbb{R}_+}(q-\overline{q})_{\xi}^2 d\xi + C\int_{\mathbb{R}_+}|\overline{n}_{\xi}|^2(q-\overline{q})^2 d\xi\\
			&\leq \varepsilon\int_{\mathbb{R}_+}(q-\overline{q})_{\xi}^2 d\xi+ C\big(\delta_{BL}^2+\delta_R+\delta_S^2\big)\int_{\mathbb{R}_+}\big(|n_{\xi}^{BL}|+|n_{\xi}^R|\big)(q-\overline{q})^2 d\xi \\
			&\quad + C\big(\delta_{BL}^2+\delta_R+\delta_S^2\big)\delta_S^{\frac12}\int_{\mathbb{R}_+}a_{\xi}\big(q-\overline{q}+\varphi (n)\big)^2 d\xi + C\big(\delta_{BL}^2+\delta_R+\delta_S^2\big)\int_{\mathbb{R}_+}|n_{\xi}^S|(n-\overline{n})^2 d\xi, \\ 	
			K_6 &\leq \varepsilon\delta_{S}|\dot{X}|^2 + \frac{C}{\delta_S}\left(\int_{\mathbb{R}_+}|n_{\xi}^S|(q-\overline{q})_{\xi} d\xi\right)^2 \leq \varepsilon\delta_{S}|\dot{X}|^2 + C\delta_S^2\int_{\mathbb{R}_+}(q-\overline{q})_{\xi}^2 d\xi, \\
			K_7 &\leq \varepsilon\int_{\mathbb{R}_+}(q-\overline{q})_{\xi}^2 d\xi + C\int_{\mathbb{R}_+}\left(n-\overline{n}\right)_{\xi\xi}^2 d\xi,\\
			K_8 &\leq \varepsilon\int_{\mathbb{R}_+}(q-\overline{q})_{\xi}^2 d\xi + C\int_{\mathbb{R}_+}S^2 d\xi.
		\end{align*}
		Collecting these inequalities above and Lemma \ref{la:5.2}, we can complete the proof of  Lemma \ref{la:5.3}.
	\end{proof}
	Next we focus on the  deriving of \eqref{3.11} in Proposition \ref{pr:3.2}.
	Combining Lemmas \ref{la:5.2}-\ref{la:5.3}, we deduce that
	\begin{equation}\label{5.010}
		\begin{aligned}
			&\frac{d}{dt}\int_{\mathbb{R}_+}\left( \dfrac{(n-\overline{n})_{\xi}^2}{\overline{n}} + (q-\overline{q})_{\xi}^2\right) d\xi + \int_{\mathbb{R}_+}(n-\overline{n})_{\xi\xi}^2d\xi+C\left(q-\overline{q}\right)_{\xi}^2\Big|_{\xi=0}\\
			&\quad+\int_{\mathbb{R}_+}(q-\overline{q})_{\xi}^2 d\xi- \frac{d}{dt}\int_{\mathbb{R}_+}(n-\overline{n})(q-\overline{q})_{\xi} d\xi\\
			&\le \varepsilon\delta_{S}|\dot{X}|^2 + C\big(\delta_S^2+\varepsilon+C+\delta_{BL}^2+\delta_{R}\big)\int_{\mathbb{R}_+}(n-\overline{n})_{\xi}^2 d\xi \\
			&\quad+ C\left(\delta_{BL}^2+\delta_R+\delta_S^2\right)(G_3+G_4+G_5+G_6)+C\left(n-\overline{n}\right)_{\xi}^2\Big|_{\xi=0} \\
			&\quad + C\big(\delta_{BL}^2+\delta_R+\delta_S^2\big)\delta_S^{\frac12}G_2 + C\delta_S^2 e^{-C\delta_S t}e^{-C\delta_S \beta} + C\int_{\mathbb{R}_+}S^2 d\xi.
		\end{aligned}
	\end{equation}

	Integrating \eqref{5.010} with respect to $t$ and applying Lemmas \ref{la:4.1} and \ref{la:5.1}  yield
	\begin{equation}\label{5.25}
		\begin{aligned}
			&\|U-\overline{U}\|_{H^1}^{2}+\int_{0}^{t}\left(\delta_{S}|\dot{X}|^{2}+G_2+G_3+G_4+G_5+G_6 \right)ds\\
			&\quad+\int_{0}^{t}\left(q-\overline{q}\right)_{\xi}^2\Big|_{\xi=0}ds+\int_{0}^{t}\int_{\mathbb{R}_+}\left(n-\overline{n}\right)_{\xi}^2d\xi ds
			\\
			&\quad	+\int_{0}^{t}\int_{\mathbb{R}_+}\left(q-\overline{q}\right)_{\xi}^2d\xi ds+\int_{0}^{t}\int_{\mathbb{R}_+}\left(n-\overline{n}\right)_{\xi\xi}^2d\xi ds\\
			&\leq C\|U(0,\cdot)-\overline{U}(0,\cdot)\|_{H^1}^{2}  +C\delta_{S}^{\frac{1}{3}}+	  C\delta_{R}^{\frac{1}{6}}+C\delta_{R}^{\frac{2}{3}}\delta_{B L}^{\frac{1}{3}}+C\delta_{B L}+C\delta_{S}e^{-C \delta_{S} \beta},
		\end{aligned}
	\end{equation}	
	where we have used the fact that
	\begin{equation*}
		\begin{aligned}
			C\int_{0}^{t}\left(n-\overline{n}\right)_{\xi}^2\Big|_{\xi=0}ds&\leq C\int_{0}^{t}\left\|(n-\overline{n})_{\xi}\right\|_{L^2}
			\left\|(n-\overline{n})_{\xi\xi}\right\|_{L^2}ds\\
			&\leq C\int_{0}^{t}\left\|(n-\overline{n})_{\xi}\right\|^2_{L^2}ds+\varepsilon \int_{0}^{t}\left\|(n-\overline{n})_{\xi\xi}\right\|^2_{L^2}ds.\\
		\end{aligned}
	\end{equation*}
	Combining $\delta_{BL}+\delta_{R} +\delta_{S}\leq\delta_{0}$ and \eqref{5.25} gives  \eqref{3.11}.
	In addition, from \eqref{3.11}, we can get
	\begin{equation}\label{5.26}
		\begin{aligned}
			\sup_{0 \leq t \leq T}	\|(q-\overline q,	n-\overline n)\|_{L^2}\leq C(\varepsilon_0+\delta_0^{\frac{1}{12}}),
		\end{aligned}
	\end{equation}
	and
	\begin{equation}
		\begin{aligned}
			\sup_{0 \leq t \leq T}	\|((q-\overline q)_{\xi},(n-\overline n)_{\xi})\|_{L^2}\leq C(\varepsilon_0+\delta_0^{\frac{1}{12}}).
		\end{aligned}
	\end{equation}
	Thus, the {\it a priori assumption} \eqref{3.10} is closed  if  $C(\varepsilon_0+\delta_0^{\frac{1}{12}})\leq \frac{\varepsilon_{1}}{2}$.
	Therefore, we complete  the proof of Proposition \ref{pr:3.2}.
	\section{The proof of Theorem \ref{th:1.1}}
	In this section, we prove the  time asymptotic behavior of the solutions in  Theorem \ref{th:1.1}.
	
	Denote $g$ by
	\begin{equation}\label{E.3}
		g(t):= \|(n-\overline{n})_\xi\|_{L^2}^2 + \|(q-\overline{q})_\xi\|_{L^2}^2.
	\end{equation}
	From \eqref{3.11}, we have
	\begin{equation}\label{E.6}
		\int_{0}^{+\infty}|g(t)|dt <+\infty.
	\end{equation}
	Furthermore,  note that
	\begin{equation}\label{E.7}
		\int_{0}^{+\infty}|g'(t)|dt = \int_{0}^{+\infty}\left| 2\int_{\mathbb{R}_+}(q-\overline{q})_{\xi } (q-\overline{q})_{\xi t} d\xi  +2\int_{\mathbb{R}_+}(n-\overline{n})_{\xi t} (n-\overline{n})_\xi d\xi \right|dt.	
	\end{equation}
	By $\eqref{5.11}_1$, \eqref{3.11} and Young’s inequality, we have
	\begin{equation}\label{E.8}
		\begin{aligned}
			& 2\int_{0}^{+\infty}\left| \int_{\mathbb{R}_+}(q-\overline{q})_{\xi}(q-\overline{q})_ {\xi t}\,d\xi \right|dt \\
			&\le \varepsilon\int_{0}^{+\infty}\int_{\mathbb{R}_+}(q-\overline{q})^2_\xi\,d\xi dt
			+ C\int_{0}^{+\infty}\int_{\mathbb{R}_+}(n-\overline{n})^2_{\xi\xi}\,d\xi dt+C\int_{0}^{+\infty}\left(q-\overline{ q}\right)^2_{\xi}\Big|_{\xi=0}dt
			\\
			&\quad	+ \varepsilon\int_{0}^{+\infty}\delta_{S}\left|\dot{X}\right|^2 dt
			+ C\int_{0}^{+\infty}\delta_{S}^4\int_{\mathbb{R}_+}\left(q-\overline{ q}\right)_{\xi}^2d\xi dt \\
			&<+\infty.
		\end{aligned}
	\end{equation}
	On the other hand, we deduce that
	\begin{equation}\label{E.11}
		\begin{aligned}
			&\left| \int_{\mathbb{R}_+} (n-\overline{n})_{\xi t}(n-\overline{n})_{\xi}\,d\xi \right| \\
			&\le C\int_{\mathbb{R}_+} (n-\overline{n})_{\xi}^2 d\xi
			+ C\int_{\mathbb{R}_+} (n-\overline{n})_{\xi\xi}^2 d\xi \\
			&\quad +C \int_{\mathbb{R}_+} (q-\overline{q})_{\xi}^2 d\xi
			+ \varepsilon \big(\delta_{BL}^2+\delta_R+\delta_S^2\big)\int_{\mathbb{R}_+} \big|n_{\xi}^{BL}+n_{\xi}^R+n_{\xi}^S\big|(n-\overline{n})^2 d\xi \\
			&\quad + \varepsilon \big(\delta_{BL}^2+\delta_S^2+\delta_R\big)\int_{\mathbb{R}_+} \big(|n_{\xi}^{BL}|+|n_{\xi}^R|\big)(q-\overline{q})^2 d\xi  \\
			&\quad + \varepsilon \big(\delta_{BL}^2+\delta_S^2+\delta_R\big)\int_{\mathbb{R}_+} |n_{\xi}^S|(q-\overline{q})^2 d\xi +C\delta_S^4 \int_{\mathbb{R}_+} (n-\overline{n})_{\xi}^2 d\xi  \\
			&\quad + \varepsilon  (q-\overline{q})_{\xi}^2\Big|_{\xi=0}
			+ \varepsilon \big(\delta_{BL}^2+\delta_S^2+\delta_R\big) \delta_S^2e^{-C\delta_St} e^{-C\delta_S\beta} + \varepsilon  \delta_{S} |\dot{X}(t)|^2  \\
			&\quad+C \int_{\mathbb{R}_+} S^2 d\xi
			+ \varepsilon  S^2 \Big|_{\xi=0} +\varepsilon \left| (n-\overline{n})_{\xi\xi} \right|^2_{\xi=0}.				
		\end{aligned}
	\end{equation}
	For $ \left| (n-\overline{n})_{\xi\xi} \right|_{\xi=0}$, it follows from \eqref{1.9} that
	\begin{equation}
		\begin{aligned}
			n_{\xi\xi}\Big|_{\xi=0}
			=(n_t - \sigma n_\xi - (nq)_\xi )\Big|_{\xi=0}
			= \left( - \sigma-2q_- \right) n_\xi \Big|_{\xi=0}.
		\end{aligned}
	\end{equation}
	Then we can derive that
	\begin{equation}
		\begin{aligned}
			(n-\overline{n})_{\xi\xi}\Big|_{\xi=0}
			&	= \left( - \sigma-2q_- \right) (n-\overline{n})_\xi\Big|_{\xi=0} + \left(\left( - \sigma-2q_- \right) \overline{n}_\xi - \overline{n}_{\xi\xi} \right)\Big|_{\xi=0}\\[2mm]
			&	=\left( - \sigma-2q_- \right) (n-\overline{n})_{\xi }\Big|_{\xi=0} +\left( \left( - \sigma-2q_- \right) (n^R_{\xi}+n^{S}_{\xi}) -n ^{R}_{\xi\xi}-n^{S}_{\xi\xi} \right)\Big|_{\xi=0},
		\end{aligned}
	\end{equation}
	here we have used  the fact that $ \left( - \sigma-2q_- \right)n_\xi^{BL}(0) - n_{\xi\xi}^{BL}(0) = 0$.
	Thus, we have
	\begin{equation}\label{E.11-01}
		\begin{aligned}
			&\left| \int_{\mathbb{R}_+} (n-\overline{n})_{\xi t}(n-\overline{n})_{\xi}\,d\xi \right| \\
			&\le C\int_{\mathbb{R}_+} (n-\overline{n})_{\xi}^2 d\xi
			+ C\int_{\mathbb{R}_+} (n-\overline{n})_{\xi\xi}^2 d\xi \\
			&\quad +C \int_{\mathbb{R}_+} (q-\overline{q})_{\xi}^2 d\xi
			+ \varepsilon \big(\delta_{BL}^2+\delta_R+\delta_S^2\big)\int_{\mathbb{R}_+} \big|n_{\xi}^{BL}+n_{\xi}^R+n_{\xi}^S\big|(n-\overline{n})^2 d\xi \\
			&\quad + \varepsilon \big(\delta_{BL}^2+\delta_S^2+\delta_R\big)\int_{\mathbb{R}_+} \big(|n_{\xi}^{BL}|+|n_{\xi}^R|\big)(q-\overline{q})^2 d\xi  \\
			&\quad + \varepsilon \big(\delta_{BL}^2+\delta_S^2+\delta_R\big)\int_{\mathbb{R}_+} |n_{\xi}^S|(q-\overline{q})^2 d\xi +C\delta_S^4 \int_{\mathbb{R}_+} (n-\overline{n})_{\xi}^2 d\xi  \\
			&\quad + \varepsilon  (q-\overline{q})_{\xi}^2\Big|_{\xi=0}
			+ \varepsilon \big(\delta_{BL}^2+\delta_S^2+\delta_R\big) \delta_S^2e^{-C\delta_St} e^{-C\delta_S\beta} + \varepsilon  \delta_{S} |\dot{X}(t)|^2  \\
			&\quad+C \int_{\mathbb{R}_+} S^2 d\xi
			+ \varepsilon  S^2 \Big|_{\xi=0} +\varepsilon \left| (n-\overline{n})_{\xi} \right|^2_{\xi=0}+\varepsilon\left(|n^R_\xi|^2 + |n^S_\xi|^2 + |n^R_{\xi\xi}|^2 + |n^S_{\xi\xi}|^2\right)\Big|_{\xi=0}.				
		\end{aligned}
	\end{equation}
	Integrating \eqref{E.11-01}  with respect to $t$, we obtain
	\begin{equation}\label{E.11-02}
		\begin{aligned}
			\int_{0}^{+\infty}\left| \int_{\mathbb{R}_+} (n-\overline{n})_{\xi t}(n-\overline{n})_{\xi}\,d\xi \right| dt<+\infty,
		\end{aligned}
	\end{equation}
	where we have used \eqref{3.11}, Lemma \ref{la:5.1} and the following estimates:
	\begin{equation}\label{E.09}
		\begin{aligned}
			&	\int_{0}^{+\infty} S^2 \Big|_{\xi=0} dt\\
			&\le C\int_0^{+\infty} \left( |n^{BL}_{\xi}|^2 |q^S - q^*|^2
			+ |n^R_{\xi}|^2 (\delta_{BL}+\delta_S)^2
			+ |n^S_{\xi}|^2 |\delta_{BL}+\delta_R|^2 \right)\Big|_{\xi=0} dt +C\delta_{R}\\
			&\le C\delta_{BL}^4 \delta_S \,e^{-C\delta_{S}  \beta}
			+ C\delta_S^3 (\delta_{BL}+\delta_R)^2 e^{-C\delta_{S}  \beta}
			+ C (\delta_{BL}+\delta_S)^2  +C\delta_{R}\\
			&	<+\infty,
		\end{aligned}
	\end{equation}
	and
	\begin{equation}\label{E.011}
		\begin{aligned}
			& \int_0^{+\infty}  \left| (n-\overline{n})_{\xi} \right|^2_{\xi=0}dt+\int_0^{+\infty}\left(|n^R_\xi|^2 + |n^S_\xi|^2 + |n^R_{\xi\xi}|^2 + |n^S_{\xi\xi}|^2\right)\Big|_{\xi=0} dt\\
			&\le C\int_0^{+\infty} \left\|(n-\overline{n})_\xi\right\|_{L^2}^2 dt
			+ \varepsilon \int_0^{+\infty} \left\|(n-\overline{n})_{\xi\xi}\right\|_{L^2}^2 dt
			+ C(1 + \delta_R + \delta_S^3 e^{-C\delta_S \beta}\big).
		\end{aligned}
	\end{equation}
	Combining \eqref{E.6}, \eqref{E.8} and \eqref{E.11-02}, we conclude that $g \in W^{1,1}(\mathbb{R}_+)$, which implies $\lim\limits_{t\to+\infty}g(t)=0$. Since $\|(n-\overline{n},q-\overline{q})\|_{L^2}$ is bounded, we obtain $	\lim\limits_{t\to+\infty}\|(n-\overline{n},q-\overline{q})\|_{L^\infty}=0$.
	
	In addition, by  Lemma \ref{la:1.5}, we can derive
	\begin{equation}
		\begin{aligned}
			&	\sup_{x\in(\sigma t,+\infty)}
			\left|
			(q,n)(t,x)-
			\left(
			q^{BL}(x-\sigma t)+q^r\left(\frac{x}{t}\right)+q^S(x-s t-X(t)-\beta)-q_*-q^*,
			\right.\right.\\
			&\quad	\left.\left.
			n^{BL}(x-\sigma t)+n^r\left(\frac{x}{t}\right)+n^S(x-s t-X(t)-\beta)-n_*-n^*
			\right)
			\right|
			\\[2mm]
			&	=	\sup_{x\in(\sigma t,+\infty)}
			\Big|
			(q,n)(t,x)-
			\Big(
			q^{BL}(x-\sigma t)+\tilde{q}^R(t,x)+(q^r\left(\frac{x}{t}\right)-\tilde{q}^R(t,x))\\
			&\quad+q^S(x-s t-X(t)-\beta)-q_*-q^*,
			n^{BL}(x-\sigma t)+\tilde{n}^R(t,x)+(n^r\left(\frac{x}{t}\right)-\tilde{n}^R(t,x))\\
			&\quad+n^S(x-s t-X(t)-\beta)-n_*-n^*
			\Big)
			\Big|\to 0,\quad \text{as}\quad t\to +\infty.
		\end{aligned}
	\end{equation}
	Moreover, for $t>0$, the definition of $\dot{X}(t)$ gives 	
	\begin{equation}\label{E.2}
		|\dot{X}(t)| \leq C  \|(n-\overline{n})(t,\cdot)\|_{L^\infty}.
	\end{equation}
	Thus, it holds that
	\begin{equation}
		\lim_{t\to+\infty} |\dot{X}(t)| \leq C \lim_{t\to+\infty} \|(n-\overline{n})(t,\cdot)\|_{L^\infty(\mathbb{R}_+)} = 0.
	\end{equation}
	Therefore, we complete the proof of the asymptotic behavior of solutions in Theorem \ref{th:1.1}.

	\begin{appendices}
		\section{The proof of Lemma \ref{la:1.1}}\label{aa}

		(1) If $U_-\in\Omega_{1}$ and $n_*<n_+<n_-$,
		we obtain
		$
		\tilde{n}<n_*<n_+<n_-.
		$
		Then  it holds that
		$\left.\frac{dB(n_1^{BL})}{dn_1^{BL}}\right|_{n_1^{BL}=\tilde{n}}>0,\left.\frac{dB(n_1^{BL})}{dn_1^{BL}}\right|_{n_1^{BL}=n_+}<0$. Thus, we  deduce that  $B(n_1^{BL})<0$ when $n_+<n_1^{BL}< n_-$. Therefore, as studied in \cite{ca}, there exists a unique global smooth solution $n_1^{BL}(\tilde{x})$ for \eqref{1.15}.
		Moreover, we have
		\begin{equation}\label{a3}
			0<
			\frac{n_+-\tilde n}{n_-}
			\le
			\frac{n_1^{BL}-\tilde n}{n_1^{BL}}
			\le
			\frac{n_--\tilde n}{n_+}.
		\end{equation}
		Substituting \eqref{a3} into $\eqref{1.15}_1$, we can get that there exist positive constants $C_1$ and $C_2$ such that
		\begin{equation}\label{A.3}
			C_1\left(n_1^{BL}-n_+\right)\leq (n_+-n_1^{BL})_{\tilde{x}}	\leq C_2\left(n_1^{BL}-n_+\right),
		\end{equation}
		which leads to
		\begin{equation*}
			(n_--n_+)e^{-C_2\tilde{x}}\leq\left|n_1^{BL}-n_+\right|\leq(n_--n_+)e^{-C_1\tilde{x}}.
		\end{equation*}
		Since $\left( q_1^{BL}(\tilde{x})-q_{+}\right) =-\frac{1}{\sigma}\left( n_1^{BL}(\tilde{x})-n_{+}\right) $, there exist positive constants $C$ and $\delta$  such that $|U_1^{BL}(\tilde{x})-U_{+}|\le C\delta\exp(-C \tilde{x})$.

		(2) If $U_-\in \Omega_{1}\cup\Gamma$ and $n_-<n_+$, then one can deduce that $\left.\frac{dB(n_1^{BL})}{dn_1^{BL}}\right|_{n_1^{BL}=\tilde{n}}>0$ and $\left.\frac{dB(n_1^{BL})}{dn_1^{BL}}\right|_{n_1^{BL}=n_+}<0$.  This yields $B(n_1^{BL})>0$ when   $n_-< n^{BL}_1<n_+$. Thus, there exists a unique global smooth solution $n_1^{BL}(\tilde{x})$ for \eqref{1.15},\cite{ca}.
		Arguing as in \eqref{A.3}, we get that  there exist positive constants $C_3$ and $C_4$ such that
		\begin{equation}\label{A.03}
			C_3\left(n_1^{BL}-n_+\right)\leq (n_+-n_1^{BL})_{\tilde{x}}	\leq C_4\left(n_1^{BL}-n_+\right),
		\end{equation}
		which  implies that there exist constants $C$ and $\delta$ such that $|n_1^{BL}(\tilde{x})-n_{+}| \le C\delta\exp(-C \tilde{x})$. Since $\left( q_1^{BL}(\tilde{x})-q_{+}\right) =-\frac{1}{\sigma}\left( n_1^{BL}(\tilde{x})-n_{+}\right) $, one can get $|U_1^{BL}(\tilde{x})-U_{+}|\le C\delta\exp(-C \tilde{x})$.

		(3) If $U_-\in\Omega_{1}$ and $ n_+=n_*$, then we have  $n_+=\tilde{n}$, which implies
		\begin{equation}\label{A.6}
			\dfrac{dn_1^{BL}}{d\tilde{x}}=-\frac{(n^{BL}_1-n_+)^2}{n^{BL}_1}.
		\end{equation}
		Since the right-hand side of \eqref{A.6} is continuously
		differentiable, there exists a unique  smooth solution $n_1^{BL}(\tilde{x})$ for \eqref{A.6} with $n^{BL}_1(0)=n_-$.
		Next, for the equilibrium solution $n_+$ of \eqref{A.6}, if there exists $\tilde{x}_0>0$ such that $n^{BL}_1(\tilde{x}_0)=n_+$, then both
		$n^{BL}_1(\tilde{x})$ and $n_+$ solve the initial value problem
		\begin{equation}\label{A.8}
			\left\{
			\begin{aligned}
				&\dfrac{dn_1^{BL}}{d\tilde{x}}=-\frac{(n^{BL}_1-n_+)^2}{n^{BL}_1},\\
				&n^{BL}_1(\tilde{x}_0)=n_+.
			\end{aligned}\right.
		\end{equation}
		By uniqueness, the two solutions coincide on $[0,\widetilde x_0]$,  which contradicts $n^{BL}_1(0)=n_-> n_+$. Then, for $0\le\tilde{x}<+\infty$,  we can derive that $n_+< n^{BL}_1(\tilde{x})\le  n_-$.
		Thus, together with $\frac{dn_1^{BL}}{d\tilde{x}}<0$, we can conclude that  there exists a unique global smooth solution $n_1^{BL}(\tilde{x})$ for \eqref{1.15}.
		In addition, due to \eqref{A.6}, we have
		\begin{equation}
			-\frac{1}{n_+}\left(n_1^{BL}-n_+\right)^2\le
			\dfrac{dn_1^{BL}}{d\tilde{x}}
			\le -\frac{1}{n_-}\left(n_1^{BL}-n_+\right)^2.
		\end{equation}
		Hence, $|U_1^{BL}(\tilde{x})-U_{+}| \le \frac{C}{\tilde{x}}$ can be obtained.
		
		(4)	If $U_{+} \in \Omega_{2} $, then $n_+<n_*<\tilde{n}$. We assume that there is an inflow boundary layer  $n_1^{BL}(\tilde{x})$ of \eqref{1.15}. Since $B(n_+)=0$, $n_+$ is an  equilibrium solution of $\eqref{1.15}_1$. Suppose that there exists $\tilde{x}_0(0<\tilde{x}_0<+\infty)$ such that $n^{BL}_1(\tilde{x}_0)=n_+$, then  $n^{BL}_1(\tilde{x})$ and $n_+$ solve the initial value problem
		\begin{equation}\label{A.7}
			\left\{\
			\begin{aligned}
				&\dfrac{dn_1^{BL}}{d\tilde{x}}=-\frac{(n^{BL}_1-n_+)(n^{BL}_1-\tilde{n})}{n^{BL}_1}, \\[3mm]
				&n_1^{BL}(\tilde{x}_0)=n_+.
			\end{aligned}\right.
		\end{equation}
		By existence and uniqueness of the solution to \eqref{A.7}, we obtain $n^{BL}_1(\tilde{x})\equiv n_+$ for any $\tilde{x}\ge 0$, which contradicts   $n^{BL}_1(0)=n_-\neq n_+$. Hence it holds  that $n^{BL}_1(\tilde{x})\neq  n_+$ on $0<\tilde{x}<+\infty$. Moreover, if the inflow boundary layer  exists, then we have
		$n_1^{BL}(+\infty)=n_+ <\tilde{n}$. Thus, there exists a constant $K>0$ such that $n^{BL}_1<\tilde{n}$ for  $\tilde{x}\ge K$.
		Since
		\begin{equation*}
			\begin{aligned}
				\frac{d}{d\tilde{x}}\left|n^{BL}_1-n_+\right|	=\frac{\tilde{n}-n^{BL}_1}{n^{BL}_1}\left|n^{BL}_1-n_+\right|
				>0,
			\end{aligned}
		\end{equation*}
		for  $\tilde{x}\ge K$, one can get
		\begin{equation*}
			|n_1^{BL}(\widetilde x)-n_+|
			\ge |n_1^{BL}(K)-n_+|>0,
		\end{equation*}
		which contradicts  $\lim\limits_{\tilde{x}\to+\infty}n_1^{BL}(\tilde{x})=n_+$. Therefore, there is no inflow boundary layer.
		
		(5) If $U_-\in \Omega_{2}$ and $n_{-} < \tilde{n}\le n_*\le n_+$, we assume that there exists an inflow boundary layer  $n^{BL}_1(\tilde{x})$ for \eqref{1.15}. By a similar argument  to case (4), we obtain $n^{BL}_1(\tilde{x})\neq \tilde{n}$ for all $0<\tilde{x}<+\infty$. Thus, for any $0<\tilde{x}<+\infty$, we can deduce that  $	\frac{dn_1^{BL}}{d\tilde{x}}<0$ and $0<n^{BL}_1(\tilde{x})<n_-<\tilde{n}\le n_+$.
		This shows that $\lim\limits_{\widetilde {x}\to+\infty}n^{BL}_1(\tilde{x}) <n_+$, which means that there is no inflow boundary layer.
		If $U_-\in \Omega_{2}$ and $n_-=\tilde{n}$, we assume that \eqref{1.15} admits an inflow boundary layer  $n^{BL}_1(\tilde{x})$. Then, the uniqueness of the initial value problem implies that $n_1^{BL}(\tilde{x})\equiv n_-$ for any $\tilde{x}\ge 0$, which contradicts the  condition $n_+\neq n_-$.
		Thus there is no inflow boundary layer.

		(6) The proof of this case is similar to that in case (2) and is therefore omitted.
		
		The proof of Lemma \ref{la:1.1} is  completed.
		
	\end{appendices}
	
	\begin{appendices}
		\section{The proof of Lemma \ref{la:1.3}}\label{ab}
		
		By \eqref{1.28} and $(q_{*}, n_{*}) \in \Gamma$, we obtain
		\begin{equation}\label{B.1}
			\begin{cases}
				n^{BL}_{\xi}=\frac{1}{\sigma}\left(n^{BL}-n_*\right)^2=:L(n^{BL}),\\
				n^{BL}(0)=n_-,\quad n^{BL}(+\infty)=n_*.
			\end{cases}
		\end{equation}
		The proof of  existence and uniqueness   for  $n^{BL}(\xi)$ of \eqref{B.1} is analogous to that in case (3) of Lemma \ref{la:1.1}, thus the details are omitted for simplicity.
		
		From $\eqref{1.28}_1$ and $\eqref{B.1}_1$, we can obtain
		\begin{equation*}
			n_{\xi}^{BL},\, q_{\xi}^{BL}<0,\quad \text{for} \quad\xi >0,
		\end{equation*}
		and
		\begin{equation*}
			\left|\left(q^{BL}(\xi), n^{BL}(\xi)\right)-\left(q_{*}, n_{*}\right)\right| \leq \frac{C \delta_{BL}}{1+\delta_{BL}\xi}.
		\end{equation*}
		Furthermore, it follows from $\eqref{B.1}_1$ that
		\begin{equation}\label{B,3}
			\left|n^{BL}_{\xi}\right| \leq \frac{C \delta_{BL}^2}{\left(1+\delta_{BL}\xi\right)^{2}},\quad 		\left|n^{BL}_{\xi\xi}\right|\leq C\left|n^{BL}_{\xi}\left(n^{BL}-n_*\right)\right|.
		\end{equation}
		Then we have
		\begin{equation}\label{B,4}
			\left| n_{\xi\xi}^{BL}\right| \leq \frac{C \delta_{BL}}{1+\delta_{BL}\xi}\left| n_{\xi}^{BL}\right|,\quad
			\left| n_{\xi\xi}^{BL}\right| \leq \frac{C \delta_{BL}^{3}}{\left(1+\delta_{BL}\xi\right)^{3}}.
		\end{equation}
		The proof of this lemma is completed.
	\end{appendices}
	
	\begin{appendices}
		\section{The proof of Lemma \ref{la:4.2}}\label{ac}

		(1) By Lemma \ref{la:1.3} and \eqref{1.62}, it holds that
		\begin{equation}\label{C.1}
			n_{\xi}^{BL},\,q_{\xi}^{R}<0,\quad q^{R}-q_{*}<0,\quad n_{*}-n^{BL}<0.
		\end{equation}
		Thus we can obtain that $(n^{BL}(\xi)-n_{*})(q^{R}(t,\xi)-q_{*})<0$ for all $t,\xi>0$.
		Noting that
		$q^{R}(t,0)=q_{*}=q^{BL}(+\infty)$ and $n^{R}(t,0)=n_{*}=n^{BL}(+\infty)$, we have
		\begin{equation}\label{C.2}
			\begin{aligned}
				&	\int_{\mathbb{R}_{+}} \big(n_{\xi}^{BL}(q^{R}-q_{*})+q_{\xi}^{R}(n_{*}-n^{BL})\big) d\xi \\[2mm]
				&=\left(\int_{0}^{t}+\int_{t}^{+\infty}\right)\big(n_{\xi}^{BL}(q^{R}-q_{*})+q_{\xi}^{R}(n_{*}-n^{BL})\big) d\xi \\[2mm]
				&\le -2\int_{0}^{t}\left(n^{BL}-n_{*}\right)q^{R}_{\xi}d\xi+2\int_{t}^{+\infty}\left(q^{R}-q_{*}\right)n^{BL}_{\xi}d\xi.
			\end{aligned}
		\end{equation}
		Applying  Lemma \ref{la:1.3} and \eqref{1.62} to \eqref{C.2}, we obtain
		\begin{equation}\label{C.4}
			\begin{aligned}
				&-2\int_{0}^{t}\left(n^{BL}-n_{*}\right)q^{R}_{\xi}d\xi+2\int_{t}^{+\infty}\left(q^{R}-q_{*}\right)n^{BL}_{\xi}d\xi\\[2mm]
				& \quad\leq C\left(\frac{\delta_{R}^{1/8}\ln(1+\delta_{BL}t)}{(1+t)^{7/8}}+\frac{\delta_{BL}\delta_{R}}{1+\delta_{BL}t}\right).
			\end{aligned}
		\end{equation}
		Then, combining \eqref{C.2} and \eqref{C.4}, we can get
		\begin{equation*}
			\int_{\mathbb{R}_{+}} \big(n_{\xi}^{BL}(q^{R}-q_{*})+q_{\xi}^{R}(n_{*}-n^{BL})\big) d\xi \leq C\left(\frac{\delta_{R}^{1/8}\ln(1+\delta_{BL}t)}{(1+t)^{7/8}}+\frac{\delta_{BL}\delta_{R}}{1+\delta_{BL}t}\right).
		\end{equation*}
		
		(2) From Lemmas \ref{la:1.3} and \ref{la:1.8}, we have
		\begin{equation}\label{C.5}
			n_{\xi}^{BL}<0,\quad q_{\xi}^{S}>0,\quad q^{*}-q^{S}<0,\quad n^{BL}-n_{*}>0,
		\end{equation}
		which implies $(n^{BL}-n_{*})(q^{*}-q^{S})<0$. Due to  $n^{BL}(+\infty)=n_{*}$, we can show that
		\begin{equation}\label{C.6}
			\begin{aligned}
				&\int_{\mathbb{R}_{+}} \big(n_{\xi}^{BL}(q^{*}-q^{S})+q_{\xi}^{S}(n^{BL}-n_{*})\big) d\xi \\[2mm]
				&=\left(\int_{0}^{\hat{b}t}+\int_{\hat{b}t}^{+\infty}\right)\big(n_{\xi}^{BL}(q^{*}-q^{S})+q_{\xi}^{S}(n^{BL}-n_{*})\big) d\xi \\[2mm]
				&\leq \left(n^{BL}-n_{*}\right)\left(q^{S}-q^{*}\right)\bigg|_{\xi=0}+2\int_{0}^{\hat{b}t}\left(n^{BL}-n_{*}\right)q^{S}_{\xi}d\xi-2\int_{\hat{b}t}^{+\infty}\left(q^{S}-q^{*}\right)n^{BL}_{\xi}d\xi,
			\end{aligned}
		\end{equation}	
		where  $\hat{b}=(s-\sigma)/2$.
		Since $\left|X(t)\right|\leq C\varepsilon_1 t$, we deduce that
		\begin{equation}\label{C.7}
			-(s-\sigma)t - X(t)-\beta \leq -\frac{s-\sigma}{2}t-\beta = -\hat{b}t-\beta \leq -\hat{b}t <0,
		\end{equation}
		which yields
		\begin{equation}\label{C.8}
			\left|q^{S}\big(-(s-\sigma)t - X(t)-\beta\big)-q^{*}\right| \leq C\delta_S e^{-C\delta_S t}e^{-C\delta_{S}\beta}.
		\end{equation}
		According to Lemmas \ref{la:1.3} and \ref{la:1.8}, it holds that
		\begin{equation}\label{C.10}
			\begin{aligned}
				&2\int_{0}^{\hat{b}t}\left(n^{BL}-n_{*}\right)q^{S}_{\xi}d\xi-2\int_{\hat{b}t}^{+\infty}\left(q^{S}-q^{*}\right)n^{BL}_{\xi}d\xi\\
				&\le C\int_{0}^{\hat{b}t}\delta_{S}^2\delta_{B L}e^{-C \delta_{S}\left|\xi-\left(s-\sigma \right) t-X(t)-\beta\right|} d \xi +C \int_{\hat{b}t}^{+\infty}\delta_{S}\frac{\delta_{B L}^2}{(1+\delta_{BL}\xi)^2}d\xi \\
				&\leq C\left(\delta_{BL}\delta_{S}e^{-C\delta_{S} t}e^{-C\delta_{S}\beta}+\frac{\delta_{BL}\delta_{S}}{1+\delta_{BL}t}\right).
			\end{aligned}
		\end{equation}
		Collecting \eqref{C.6}, \eqref{C.8} and \eqref{C.10}, we have
		\begin{equation*}
			\int_{\mathbb{R}_{+}} \big(n_{\xi}^{BL}(q^{*}-q^{S})+q_{\xi}^{S}(n^{BL}-n_{*})\big) d\xi \leq C\left(\delta_{BL}\delta_{S}e^{-C\delta_{S} t}e^{-C\delta_{S}\beta}+\frac{\delta_{BL}\delta_{S}}{1+\delta_{BL}t}\right).
		\end{equation*}
		
		(3) Since  $n^{R}(t, +\infty)=n^{*}$ and $(n^{R}-n^{*})(q^{*}-q^{S})<0$, we obtain
		\begin{equation}\label{C.13}
			\begin{aligned}
				&\int_{\mathbb{R}_{+}} \big(n_{\xi}^{R}(q^{*}-q^{S})+q_{\xi}^{S}(n^{R}-n^{*})\big) d\xi\\
				&=\left(\int_{0}^{-\sigma t}+\int_{-\sigma t}^{+\infty}\right)\big(n_{\xi}^{R}(q^{*}-q^{S})+q_{\xi}^{S}(n^{R}-n^{*})\big) d\xi\\
				&\leq \left(n^{R}-n^{*}\right)\left(q^{S}-q^{*}\right)\Big|_{\xi=0}+2\int_{0}^{-\sigma t}\left(n^{R}-n^{*}\right)q^{S}_{\xi }d\xi-2\int_{-\sigma t}^{+\infty}\left(q^{S}-q^{*}\right)n^{R}_{\xi }d\xi .
			\end{aligned}
		\end{equation}
		With \eqref{C.8} at hand, $\left.\left(n^{R}-n^{*}\right)\left(q^{S}-q^{*}\right)\right|_{\xi=0}$ can be estimated as
		\begin{equation}\label{C.14}
			\begin{aligned}
				\delta_R \left|q^{S}\big(-(s-\sigma)t - X(t)-\beta\big)-q^{*}\right| \leq C\delta_R\delta_S e^{-C\delta_S t}e^{-C\delta_{S}\beta}.
			\end{aligned}
		\end{equation}
		Employing \eqref{1.62} and Lemma \ref{la:1.8}, we obtain
		\begin{equation}\label{C.15}
			\begin{aligned}
				&2\int_{0}^{-\sigma t}\left(n^{R}-n^{*}\right)q^{S}_{\xi }d\xi-2\int_{-\sigma t}^{+\infty}\left(q^{S}-q^{*}\right)n^{R}_{\xi }d\xi \leq C\left(\delta_{R}\delta_{S}e^{-C\delta_{S} t}e^{-C\delta_{S}\beta}+\delta_{R}\delta_{S}e^{-Ct}\right).
			\end{aligned}
		\end{equation}
		Combining \eqref{C.13}-\eqref{C.15}, we derive that
		\begin{equation*}
			\int_{\mathbb{R}_{+}} \big(n_{\xi}^{R}(q^{*}-q^{S})+q_{\xi}^{S}(n^{R}-n^{*})\big) d\xi \leq C\left(\delta_{R}\delta_{S}e^{-C\delta_{S} t}e^{-C\delta_{S}\beta}+\delta_{R}\delta_{S}e^{-Ct}\right).
		\end{equation*}

		(4) Using Lemma \ref{la:1.3} and \eqref{1.62}, we have $(q^{BL}(\xi)-q_{*})(n^{R}(t,\xi)-n_{*})<0$ for all $t,\xi>0$.
		Then by
		$n^{R}(t,0)=n_{*}$ and $q_*=q^{BL}(+\infty)$, we can obtain
		\begin{equation}
			\begin{aligned}
				& \int_{\mathbb{R}_+} \left(q_{\xi}^{BL} (n^R - n_*) + n_{\xi}^R (q_* - q^{BL}) \right)\, d\xi \\
				& = \left( \int_0^t + \int_t^{+\infty} \right) \left( q_{\xi}^{BL} (n^R - n_*) + n_{\xi}^R (q_* - q^{BL}) \right) d\xi \\
				& \leq C \int_0^t \left| q^{BL} - q_* \right| \left| n_{\xi}^R \right| \, d\xi
				+ C \int_t^{+\infty} \left| q_{\xi }^{BL} \right| \left| n^R - n_* \right| \, d\xi \\
				& \leq C \frac{\delta_R^{\frac{1}{8}}}{(1 + t)^{\frac{7}{8}}}\ln\left(1+\delta_{BL} t\right)
				+ C \frac{\delta_{BL} \delta_R}{1+ \delta_{BL} t}.
			\end{aligned}
		\end{equation}
		
		(5) Noticing $(q^{BL}-q_{*})(n^{S}-n^{*})<0$ and $q^{BL}(+\infty)=q_{*}$, one can check that
		\begin{equation}
			\begin{aligned}
				& \int_{\mathbb{R}_+} \big(q_{\xi}^{BL} (n^S - n^*) + n_{\xi}^S (q_* - q^{BL}) \big) d\xi \\
				& = \left( \int_0^{\hat{b} t} + \int_{\hat{b}t}^{+\infty} \right) \big( q_{\xi}^{BL} (n^S - n^*) + n_{\xi}^S (q_* - q^{BL}) \big) d\xi \\
				&\le
				- \big(q^{BL} - q_*\big)\big(n^S - n^*\big)\Big|_{\xi=0}
				- 2\int_0^{\hat{b} t} n_{\xi}^S \big(q^{BL} - q_*\big) d\xi  + 2\int_{\hat{b} t}^{+\infty} q_{\xi}^{BL} (n^S - n^*) d\xi\\
				&\leq C \delta_{BL} \delta_S e^{-C\delta_{S} t} e^{-C\delta_S \beta}
				+ C \frac{\delta_{BL} \delta_S}{1+ \delta_{BL} t},
			\end{aligned}
		\end{equation}
		where we have used  \eqref{C.7} and  $\hat{b}=(s-\sigma)/2$.
		
		(6) By   $q^{R}(t, +\infty)=q^{*}$ and $(q^{R}-q^{*})(n^{S}-n^{*})<0$, we can derive that
		\begin{equation}
			\begin{aligned}
				&  \int_{\mathbb{R}_+} \big( q_\xi^R (n^S - n^*) + n_\xi^S (q^* - q^R) \big) d\xi \\
				& = \left( \int_0^{-\sigma t} + \int_{-\sigma t}^{+\infty} \right) \big( q_\xi^R (n^S - n^*) + n_\xi^S (q^* - q^R) \big) d\xi \\
				& \leq
				- \big(q^R - q^*\big)\big(n^S - n^*\big)\Big|_{\xi=0}
				- 2\int_0^{-\sigma t} n_\xi^S \big(q^R - q^*\big) d\xi+ 2\int_{-\sigma t}^{+\infty} q_\xi^R (n^S - n^*) d\xi \\
				& \leq C\delta_R\delta_S e^{-C\delta_S t}e^{-C\delta_S\beta} + C\delta_S\delta_R e^{-Ct}.
			\end{aligned}
		\end{equation}
		Collecting the above estimates, we can complete the proof of Lemma \ref{la:4.2}.
	\end{appendices}	
	
	\begin{appendices}
		\section{The proof of Lemma \ref{la:5.1}}\label{ad}

		By the definition of $S_{1}$, we have
		\begin{equation}\label{D.1}
			\int_{\mathbb{R}_+} S_{1}^2 \,d\xi \leq C\sum_{i=1}^{6}\int_{\mathbb{R}_+} P_i^2 \,d\xi.
		\end{equation}
		Next we estimate each term on the right-hand side of \eqref{D.1}.
		
		By using H\"older's inequality,  we can estimate $\int_{\mathbb{R}_+}P_1^2d\xi$  as
		\begin{equation}\label{D.2}
			\begin{aligned}
				\int_{\mathbb{R}_+}P_1^2d\xi
				&\le C\int_{\mathbb{R}_{+}}\left|n^{BL}_{\xi}\right|^2\left(\int_{0}^{\xi}\left(q^R-q_*\right)_{z}(z)dz\right)^2d\xi+ C\int_{\mathbb{R}_{+}}\left|q^{BL}_{\xi}\right|^2\left(\int_{0}^{\xi}\left(n^R-n_*\right)_{z}(z)dz\right)^2d\xi\\
				&\le C\big\|q_{\xi}^R\big\|_{L^3}^2  \int_{\mathbb{R}_+} \xi^{\frac{4}{3}} \big|n_{\xi}^{BL}\big|^2 d\xi+C\big\|n_{\xi}^R\big\|_{L^3}^2  \int_{\mathbb{R}_+} \xi^{\frac{4}{3}} \big|q_{\xi}^{BL}\big|^2 d\xi \\
				&\le C \frac{\delta_R^{\frac{2}{3}}}{(1+t)^{\frac{4}{3}}} \int_{\mathbb{R}_+} \xi^{\frac{4}{3}} \frac{\delta_{BL}^4}{(1+\delta_{BL}\xi)^4} d\xi\\
				&\le C \frac{\delta_R^{\frac{2}{3}} \delta_{BL}^{\frac{5}{3}}}{(1+t)^{\frac{4}{3}}}.
			\end{aligned}
		\end{equation}
		For  $\int_{\mathbb{R}_+}P_2^2d\xi$, it follows from Lemma \ref{la:1.3} and \eqref{1.62} that
		\begin{equation}\label{D.3}
			\begin{aligned}
				\int_{\mathbb{R}_+}P_2^2d\xi
				&\leq C\int_{\mathbb{R}_+} \big| q_{\xi}^R \big|^2 \big| n^{BL} - n_* \big|^2 d\xi+C\int_{\mathbb{R}_+} \big| n_{\xi}^R \big|^2 \big| q^{BL} - q_* \big|^2 d\xi\\
				&\le C \frac{1}{(1+t)^2} \int_{\mathbb{R}_+} \frac{\delta_{BL}^2}{(1+\delta_{BL}\xi)^2} d\xi \\
				&\le C \frac{\delta_{BL}}{(1+t)^2}.
			\end{aligned}
		\end{equation}
		Making use of  Lemmas \ref{la:1.3} and \ref{la:1.8}, one can estimate $\int_{\mathbb{R}_+}P_3^2d\xi$  as
		\begin{equation}\label{D.4}
			\begin{aligned}
				\int_{\mathbb{R}_+}P_3^2d\xi
				&\le C 	\int_{\mathbb{R}_+} |n_{\xi}^{BL}|^2 |q^S - q^*|^2 d\xi+C 	\int_{\mathbb{R}_+} |q_{\xi}^{BL}|^2 |n^S - n^*|^2 d\xi
				\\
				&\le C \int_{0}^{\hat{b}t} |n_{\xi}^{BL}|^2 |q^S - q^*|^2 d\xi + C\int_{\hat{b}t}^{+\infty} |n_{\xi}^{BL}|^2 |q^S - q^*|^2 d\xi \\
				&\le C \int_{0}^{\hat{b}t} |n_{\xi}^{BL}|^2 |q^S - q^*|^2 d\xi + C\delta_S^2 \delta_{BL}^3 \frac{1}{(1+\delta_{BL}t)^3},
			\end{aligned}
		\end{equation}
		where
		$	\hat{b} = (s - \sigma)/2$.
		For the first term on the right-hand side of \eqref{D.4}, we have
		\begin{equation}\label{D.5}
			\begin{aligned}
				\int_{0}^{\hat{b}t} |n_\xi^{BL}|^2 |q^S - q^*|^2 d\xi
				&= \int_{0}^{\hat{b}t} |n_\xi^{BL}|^2 \int_{-\infty}^{\xi} ((q^S - q^*)^2)_z(z) dz\,d\xi \\
				&\le C\int_{-\infty}^{\hat{b}t}\int_{0}^{\hat{b}t} |(q^S - q^*)(z)| \,|q_z^S|\, |n_\xi^{BL}|^2 d\xi\,dz \\
				&\le C \delta_{BL}^3 \delta_S^2 e^{-C\delta_S t}e^{-C\delta_{S}\beta}.
			\end{aligned}
		\end{equation}
		Thus, we combine \eqref{D.4} with \eqref{D.5} to obtain
		\begin{equation}\label{D.6}
			\int_{\mathbb{R}_+}P_3^2d\xi \le C \delta_{BL}^3 \delta_S^2 e^{-C\delta_S t} e^{-C\delta_{S}\beta}+ \frac{C \delta_S^2 \delta_{BL}^3}{(1+\delta_{BL}t)^3}.
		\end{equation}
		Moreover,
		\begin{equation}\label{D.7}
			\begin{aligned}
				&\int_{\mathbb{R}_+}P_4^2d\xi\leq C\delta_S^3\delta_{BL}^2 e^{-C\delta_S t}e^{-C\delta_{S}\beta}+\frac{C\delta_S^3\delta_{BL}^2}{(1+\delta_{BL}t)^2},\\[2mm]
				&	\int_{\mathbb{R}_+}P_5^2d\xi\leq C \delta_S^3\delta_R^2 e^{-C\delta_S t}e^{-C\delta_{S}\beta}+C\delta_S^4\delta_R^2 e^{-Ct}.
			\end{aligned}
		\end{equation}
		Finally, by employing \eqref{1.62} and Lemma \ref{la:1.8}, we can deduce that
		\begin{equation}\label{D.8}
			\begin{aligned}
				&\int_{\mathbb{R}_+}P_6^2d\xi\\
				&\leq C\int_{\mathbb{R}_+} \big| n_\xi^R \big|^2 \big| q^S - q^* \big|^2 \,d\xi+C\int_{\mathbb{R}_+} \big| q_\xi^R \big|^2 \big| n^S - n^* \big|^2 \,d\xi\\
				&\le C \big\| \big| n_\xi^R \big| |q^S - q^*| \big\|_{L^\infty} \int_{\mathbb{R}_+} \big| n_\xi^R \big| \big| q^S - q^* \big| \,d\xi+C \big\| \big| q_\xi^R \big| |n^S - n^*| \big\|_{L^\infty} \int_{\mathbb{R}_+} \big| q_\xi^R \big| \big| n^S - n^* \big| \,d\xi \\
				&\le C \delta_R\delta_S  \left( \int_0^{-\sigma t} \delta_R\delta_S e^{-C\delta_S |\xi - (s-\sigma)t - X(t)-\beta|} d\xi + \int_{-\sigma t}^{+\infty} \delta_S\delta_R e^{-C\left((\xi+\sigma t)+t\right)} d\xi \right) \\
				&\le C\delta_R^2\delta_S e^{-C\delta_S t} e^{-C\delta_S \beta} +C \delta_R^2\delta_S^2 e^{-Ct}.
			\end{aligned}
		\end{equation}	
		Combining \eqref{D.2}-\eqref{D.8}, we complete the proof of Lemma \ref{la:5.1}.
	\end{appendices}	
	
	\medskip
	
	\noindent {\bf Acknowledgements.} J. Liu was  supported by National Natural Science Foundation of China grant 12261099.  Z.-A. Wang was partially supported by the Hong Kong RGC general research fund (No.15304326).  L. Yao was supported by National Natural Science Foundation of China
	grant 12571250.
	
	\medskip
	
	\noindent {\bf Confict of interest.} There is no confict of interest.
	
	\medskip
	
	\noindent {\bf Data availability.} No datasets were generated or analyzed during the current study.
\medskip 

\section*{Use of Generative-AI tools declaration}
We declare that no AI tools were used to generate any ideas, analysis, scientific content, or for language editing of this manuscript.


\begin{thebibliography}{xx}
		
		
		\addtolength{\itemsep}{-1.5ex}
		
		
		
		
		\bibitem{bhrz} B. Barker, J. Humpherys, K. Rudd, K. Zumbrun, Stability of viscous shocks in isentropic gas dynamics. Commun. Math. Phys., 281(2008), 231-249.
		
		
		
		\bibitem{ca} R. Caflisch, Navier-Stokes and Boltzmann shock profiles for a model of gas dynamics, Commun. Pure Appl. Math.,
		32(1979), 521–554.
		
		\bibitem{clw} J. Carrillo, J. Li, Z.A. Wang, Boundary spike-layer solutions of the singular Keller–Segel system: Existence and stability, Proc. Lond. Math. Soc. 122 (2021), 42-68.
		
		\bibitem{ckkv}K. Choi, M. Kang, Y. Kwon, A. Vasseur, Contraction for large perturbations of traveling waves in a hyperbolic–parabolic system arising from a chemotaxis model, Math. Models  Methods  Appl. Sci., 30(2020), 387-437.
		
		\bibitem{cdh}
		O. Cochet-Escartin, M. Demircigil, S. Hirose, B. Allais, P. Gonzalo,
		I. Mikaelian, K. Funamoto, C. Anjard, V. Calvez, J.  Rieu,
		Hypoxia triggers collective aerotactic migration in
		\textit{Dictyostelium discoideum},
		eLife, 10 (2021), e64731.
		
		
		
		\bibitem{hkkko} S. Han, M. Kang, J. Kim, N. Kim, H. Oh,
		Convergence to superposition of boundary layer,
		rarefaction and shock for the inflow problem of the 1D
		Navier-Stokes equations. Commun. Math. Phys., vol. 407, 79(2026).
		
		\bibitem{hpk}
		A.  Hillesdon, T.  Pedley, J.  Kessler,
		The development of concentration gradients in a suspension of chemotactic bacteria,
		Bull. Math. Biol., 57 (1995), 299-344.
		
		\bibitem{hlww} Q. Hou, C. Liu, Y. Wang, Z.A. Wang, Stability of boundary layers for a viscous hyperbolic system arising from chemotaxis: One-dimensional case, SIAM J. Math. Anal. 50 (2018), 3058-3091.
		\bibitem{hwz} Q. Hou, Z.A. Wang, K. Zhao, Boundary layer problem on a hyperbolic system arising from chemotaxis, J. Differ. Equ., 261 (2016), 5035-5070.
		
		
		
		\bibitem{hms}	F. Huang, A. Matsumura, X. Shi, Viscous shock wave and boundary layer solution to an
		inflow problem for compressible viscous gas, Commun. Math. Phys., 239 (2003), 261-285.
		
		\bibitem{hxy} F. Huang, Z. Xin, T. Yang, Contact discontinuity with general perturbations for gas motions. Adv. Math., 219(2008), 1246-1297.
		
		\bibitem{kl} M. Kang, H. Lee, Long-time behavior toward composite wave of shocks for 3D barotropic Navier–Stokes system. Commun. Math. Sci. 23 (2025), 1459–1518.
		
		
		\bibitem{hlz1} J. Humpherys, G. Lyng, K. Zumbrun, Multidimensional stability of large-amplitude Navier-Stokes shocks. Arch. Ration. Mech. Anal., 226 (2017), 923-973.
		
		\bibitem{kv0} M. Kang, A. Vasseur, Criteria on contractions for entropic discontinuities of systems of conservation laws, Arch. Ration. Mech. Anal. 222 (1) (2016) 343–391.
		
		\bibitem{kv1} M.  Kang, A. Vasseur, Contraction property for large perturbations of shocks of the barotropic Navier-Stokes system, J. Eur. Math. Soc., 23(2) (2021) 585-638.
		
		
		
		\bibitem{kvw0} M. Kang, A. Vasseur, Y. Wang, $L^2$-contraction of large planar shock waves for multi-dimensional scalar viscous conservation laws, J. Differ. Equ. 267(5) (2019) 2737–2791.
		
		\bibitem{kvw1} M. Kang, A. Vasseur, Y. Wang, Time-asymptotic stability of composite waves of viscous shock and rarefaction for barotropic Navier-Stokes equations. Adv. Math., 419(2023)108963.
		
		\bibitem{kvw2} M. Kang, A. Vasseur, Y. Wang, Time-asymptotic stability of generic Riemann
		solutions for compressible
		Navier-Stokes-Fourier equations. Arch. Ration. Mech. Anal., Vol. 249,  42(2025).
		
		\bibitem{km} S. Kawashima, A. Matsumura, Asymptotic stability of traveling wave solutions of systems for one-dimensional gas motion. Commun. Math. Phys., 101(1985), 97-127.
		
		
		
		
		
		\bibitem{lev} N. Leger, A. Vasseur, Relative entropy and the stability of shocks and contact discontinuities for
		systems of conservation laws with non-BV perturbations, Arch. Ration. Mech. Anal. 201 (1) (2011)
		271–302.
		
		\bibitem{Levine1} H.A. Levine, B.D. Sleeman, M. Nilsen-Hamilton, A mathematical model for the roles of pericytes and macrophages
in the initiation of angiogenesis. I. The role of protease inhibitors in preventing angiogenesis, Math. Biosci. 168 (2000) 71–115.
		
		\bibitem{llw} J. Li, T. Li , Z.A. Wang, Stability of traveling waves of the Keller-Segel system with logarithmic sensitivity, Math. Models Methods Appl. Sci., 24 (2014), 2819-2849.
		
		\bibitem{ltw} T. Li,  Z.A. Wang, Nonlinear stability of traveling waves to a hyperbolic-parabolic system modeling chemotaxis, SIAM J. Appl. Math., 70 (2009), 1522-1541.
		
		\bibitem{lw2} J. Li, Z.A. Wang, Convergence to traveling waves of a singular PDE-ODE hybrid chemotaxis system in the half space,  J. Differ. Equ., 268 (2020), 6940-6970.
		
		
		
		\bibitem{lg} J. Liu, Z. Guo, Nonlinear stability of large amplitude viscous
		shock waves to the one-dimensional system of viscoelasticity. SIAM J. Math. Anal.,
		53(2021), 1818-1830.
		
		\bibitem{lh} J. Liu, M. Hou, Stability of contact discontinuity for an isentropic viscosity system with Chaplygin gas.
		Commun. Math. Sci., 21(2023), 1609-1623.
		
		\bibitem{lpy} J. Liu, R. Pan, L.Yao, Vanishing viscosity limit to rarefaction wave with vacuum for an ionized plasma. Math. Models Methods Appl. Sci., 33 (2023),  2935-2962.		
		
		
		
		\bibitem{ly} J. Liu, L. Yao, Nonlinear stability of travelling wave solution of the Navier-Stokes-Poisson system for ions with $\gamma$-law pressure.  Indiana Univ. Math. J., 73 (2024), 149-188.
		
		\bibitem{l} T. Liu, Nonlinear stability of shock waves for viscous conservation laws. Mem. Amer. Math. Soc., No. 328
		(1985), 1-108.
		
		\bibitem{lz1} T. Liu, Y. Zeng, Shock waves in conservation laws with physical viscosity. Mem. Amer. Math. Soc., 234(2015), no. 1105.
		
		
		
		\bibitem{mz1} C. Mascia, K. Zumbrun, Stability of large-amplitude viscous shock profiles of hyperbolic-parabolic systems. Arch. Rational Mech. Anal., 172 (2004), 93-131.
		
		\bibitem{m1} A. Matsumura, Inflow and outflow problems in the half space for a one-dimensional isentropic model
		system of compressible viscous gas. Methods Appl. Anal., 8(4),  (2001), 645–666.
		
		\bibitem{mn} A. Matsumura, K. Nishihara, On the stability of the traveling wave solutions of a one-dimensional model system for compressible viscous gas. Japan J. Appl. Math., 2(1985), 17-25.
		
		\bibitem{mm} A. Matsumura, M. Mei, Convergence to travelling fronts of solutions of the $p$-system with viscosity in the presence of a boundary. Arch. Ration. Mech. Anal., 146(1999), 1-22.
		
		\bibitem{mn2} A. Matsumura, K. Nishihara, Asymptotics toward the rarefaction waves of the solutions of a one-dimensional model system for compressible viscous gas. Japan J. Appl. Math., 3(1986),  1-13.
		
		\bibitem{mn3} A. Matsumura, K. Nishihara, Global stability of the rarefaction wave of a one-dimensional model system for compressible viscous gas. Commun. Math. Phys., 144(1992),  325-335.
		
		\bibitem{mn4} A. Matsumura, K. Nishihara,
		Large-time behaviors of solutions to an inflow problem
		in the half space for a one-dimensional system
		of compressible viscous gas. Commun. Math. Phys., 222(2001),  449-474.
		
		\bibitem{mpw} M. Mei, H. Peng, Z.A. Wang, Asymptotic profile of a parabolic-hyperbolic system with boundary effect arising from tumor angiogenesis,  J. Differ. Equ., 259 (2015), 5168-5191.
		
		\bibitem{pwzz} H. Peng, Z.A. Wang, K. Zhao, C. Zhu, Boundary layers and stabilization of the singular Keller-Segel system, Kinet. Relat. Models, 11 (2018), 1085-1123.
		
		
		
		
		
		\bibitem{vy} A. Vasseur, L. Yao, Nonlinear stability of viscous shock wave to one-dimensional compressible
		isentropic Navier-Stokes equations with density dependent viscous coefficient. Commun. Math. Sci.,
		14(2016), 2215-2228.
		
		
		
		
		
		\bibitem{ww1} T. Wang, Y. Wang, Nonlinear stability of planar viscous shock wave to three-dimensional compressible Navier-Stokes equations. J. Eur. Math. Soc., 28 (2026), 505-557.
		
		
		
	\end{thebibliography}
\end{document}